\documentclass[10pt]{amsart}

\usepackage{amsmath,amsfonts,amssymb,amsthm,epsfig,color}

\usepackage{esint}
\usepackage{color}
\usepackage{enumitem}
\usepackage{mathtools}
\mathtoolsset{showonlyrefs} 
\usepackage{import}

\usepackage{appendix}
\usepackage{cancel}
\usepackage{mathrsfs}
\usepackage{dsfont}
\usepackage{bbm}
\usepackage{bm}
\usepackage{graphicx}
\usepackage{subfig}
\usepackage{xcolor}
\usepackage{tikz}
\usetikzlibrary{patterns}
\usepackage{pdfsync}

\usepackage[final,allcolors=blue,colorlinks=true]{hyperref}
\usepackage[leqno]{amsmath}

\theoremstyle{plain}
\newtheorem{theorem}{Theorem}[section]
\newtheorem{lemma}[theorem]{Lemma}
\newtheorem{proposition}[theorem]{Proposition}

\newtheorem{definition}[theorem]{Definition}
\theoremstyle{definition}
\newtheorem{example}[theorem]{Example}
\newtheorem{remark}[theorem]{Remark}

\numberwithin{equation}{section}

\newcommand{\R}{\mathbb{R}}
\newcommand{\N}{\mathbb{N}}

\newcommand{\medint}{-\kern  -,395cm\int}
\newcommand{\medintdue}{-\kern  -,31cm\int}
\renewcommand{\div}{\mathrm{div}}

\newcommand{\eps}{\varepsilon}

\newcommand{\la}{\langle}
\newcommand{\ra}{\rangle}
\newcommand{\pa}{\partial}

\newcommand{\D}{{\mathcal{D}}}

\renewcommand{\MR}[1]{\null}
 \newcommand{\fr}{\penalty-20\null\hfill\(\blacksquare\)}

\definecolor{ddorange}{rgb}{1,0.5,0}
\definecolor{ddcyan}{rgb}{0,0.2,1.0}

\newcommand{\mrestr}{%
	\,\raisebox{-.127ex}{\reflectbox{\rotatebox[origin=br]{-90}{$\lnot$}}}\,%
}
\newcommand{\medintinrigo}{-\kern -,34cm\int}

\newcommand{\weakly}{\rightharpoonup}

\title[Flat flow for Surface diffusion ]{Global existence of flat flows for surface diffusion in three dimensions}

\author[V. Julin]
{Vesa Julin}
\address[Vesa Julin]{
Jyv\"askyl\"an Yliopisto, Matematiikan ja Tilastotieteen Laitos, Jyv\"askyl\"a, Finland}
\email[V. Julin]{vesa.julin@jyu.fi
}

\author[A. Kubin]{Andrea Kubin}
\address[Andrea Kubin]{Institut de Recherche en Math\'ematique et Physique (IRMP),
	Universit\'e catholique de Louvain, Chemin du Cyclotron 2, Box L7.01.05,
	1348 Louvain-la-Neuve, Belgium}
\email{andrea.kubin@uclouvain.be}

\begin{document}
	
	\begin{abstract} 
We study the implicit time discretization scheme proposed by Cahn and Taylor for the surface diffusion equation, with an additional higher-order $L^2$-regularization term. 
We prove that, in three dimensions, the regularized scheme yields a global-in-time flat flow starting from any bounded, sufficiently regular initial set. 
The resulting flow is H\"older continuous in time with respect to both the Monge-Kantorovich distance and the $L^1$-distance. Moreover, for sufficiently smooth initial sets, every flat flow coincides with the classical solution for as long as the latter exists.
         
	\end{abstract}
	
	\maketitle

	\section{Introduction}
We study the evolution of sets in  $\R^3$ governed by the surface diffusion equation. A family of sets $\{E_t\}_{t \in {[0,T)}}$ is a classical solution of the surface diffusion equation starting from $E_0$ if there exists 
a family of diffeomorphisms $\{ \Phi_t\}_{t \in {[0,T)}}$ such that $\Phi_0 = id$, $\Phi_t(E_0) = E_t$ and 
	\begin{equation}\label{eq:surf-diff}
	 V_t=\Delta_{\pa E_t} H_{E_t} \qquad \text{on } \, \partial E_t,
	\end{equation}
	where $V_t$ denotes the normal velocity, $H_{E_t}$ is the mean curvature and  $ \Delta_{\pa E_t}$ the Laplace-Beltrami operator.  Surface diffusion flow preserves the volume of each connected component and decreases the perimeter. The equation was originally proposed by Mullins \cite{Mu} and its derivation was later revisited by 
	Dav\`\i\, and Gurtin \cite{DaGu}  and by Cahn and Taylor \cite{CaTa}. It can also be obtained, at least formally, as a sharp-interface limit of the Cahn-Hilliard equation \cite{CaElNC}. 

The short-time existence of classical solutions of  \eqref{eq:surf-diff} for sufficiently regular initial sets in arbitrary dimensions was established by Escher, Mayer and Simonett  \cite{EMS}.  Their result applies also to immersed hypersurfaces, but here we restrict our attention to the evolution of embedded surfaces. In general, solutions of \eqref{eq:surf-diff}  may develop singularities in finite time. We refer to the recent work by Wheeler \cite{Whe}, who rigorously establishes the formation of a pinch-off singularity previously observed numerically by Wong, Miksis, Voorhees and Davis  \cite{WMVD}. 

This motivates the problem of finding a notion of weak solution of  \eqref{eq:surf-diff}  that exists globally in time and is consistent with the classical solution.  Kroemer and Laux \cite{KL} introduced a notion of weak solution in their study of weak-strong uniqueness and stability. In this paper we study flat flow solutions obtained via a minimizing movement scheme.

Surface diffusion can be interpreted as the $H^{-1}$-gradient flow of the perimeter. Based on this observation, Cahn and Taylor \cite{CaTa} proposed the following implicit time discretization scheme. We denote the perimeter of a set $E \subset \R^3$  by  $P(E)$ and define a proxy for the  $H^{-1}$-distance between two bounded sets $F,E \subset \R^3$ as 
\[
d_{H^{-1}}(F;E)=\sup_{\|\nabla_{\pa E} f\|_{L^2(\pa E)}\leq1}\int_{\R^3}   f( \pi_{\pa E}(x))(\chi_F(x)-\chi_E(x))\,dx,
	\] 
where $\nabla_{\pa E}$ denotes the tangential gradient, $\pi_{\partial E}$ the nearest-point projection onto $\partial E$ and $\chi_E$ the characteristic function.
Starting from an initial set $E_0$ and fixing a time step $h>0$, one defines the discrete evolution inductively by choosing $E_k^{(h)}$ as a minimizer of the functional
\[
P(E)+\frac{1}{2h}d_{H^{-1}}^2(E;E_{k-1}^{(h)}).
\]
Note that the scheme automatically preserves volume, since the $H^{-1}$-distance is infinite whenever the two sets have different volumes.

We stress that $d_{H^{-1}}$ is not a real distance. Indeed, it is neither symmetric nor nondegenerate, as one can easily  construct sets $E \neq F$ such that $d_{H^{-1}}(F;E) = 0$.  Moreover, as we show in Example \ref{ex:F_unbounded}, if $F$ is unbounded, the quantity  $d_{H^{-1}}(F;E)$ may fail to be well-defined even when $E$ is a ball. We therefore formulate the discrete scheme in the class of bounded sets.

In our previous work with Cicalese and Fusco  \cite{CFJKsd}, we studied a constrained version of the above scheme, in which consecutive sets $E_{k-1}^{(h)}$ and $E_k^{(h)}$ are a priori required to be close to each other. We proved that, for sufficiently regular initial sets, the resulting flat flow coincides with the classical solution for as long as the latter exists.

Here our aim is to construct a scheme that is well-defined globally in time while still keeping the consistency with the classical evolution. To our knowledge, the only previous work addressing global existence via a minimizing movement scheme is due to Chung  \cite{Chung1997}, who regularizes the $H^{-1}$-distance but does not establish consistency with classical solutions.

 Our idea is to introduce an additional regularization term based on the proxy for the $L^2$-distance used  in \cite{AlmTayWang1993, LuckSturz1995}, 
\[
d_{L^2}(F;E) := \left( 2 \int_{F \Delta E} \text{dist}_{\partial E}(x) \, dx   \right)^{\frac12} 
\]
and to consider the functional
\begin{equation} \label{def-reg-energy}
P(E) + \frac{1}{2h}d_{H^{-1}}^2(E;E_{k-1}^{(h)}) + \frac{1}{4h} d_{L^2}^4(E;E_{k-1}^{(h)}). 
\end{equation}
The additional term provides sufficient control to establish the existence of minimizers without imposing any a priori closeness constraint. On the other hand, its scaling is chosen so that, at least formally, it does not affect the limiting evolution as $h\to 0$. We construct flat flow solutions as limits of the minimizing movement scheme associated with \eqref{def-reg-energy}, following the approach of \cite{AlmTayWang1993, LuckSturz1995}. The precise definition is given in Definition \ref{12092023def1}.  

Since neither $d_{H^{-1}}$ nor $d_{L^2}$ defines a genuine distance, we measure the time continuity of the flat flow in terms of the Monge-Kantorovich distance
\[
d_{MK}(F,E) = \sup_{\text{Lip}(f) \leq 1} \int_{\R^3} f(x)\big( \chi_F - \chi_E\big)\, dx. 
\]
Our main result reads as follows. 
\begin{theorem}
\label{mainthm}
Let $E_0 \subset \R^3$ be a bounded $C^1$-regular set with $\|H_{E_0}\|_{L^\infty} < \infty$. Then, up to a subsequence $h_n \to 0$,  
the minimizing movement scheme associated with \eqref{def-reg-energy} converges locally uniformly in time with respect to the $L^1$-distance to a global-in-time flat flow $\{E_t\}_{t\geq 0}$
 for the surface diffusion equation in the sense of  Definition \ref{12092023def1}. Moreover, there exists a constant $C>0$, depending only on $P(E_0)$, such that
\[
d_{MK}(E_s,E_t) \leq C \sqrt{t-s} \qquad \text{and}  \qquad |E_s \Delta E_t| \leq C (t-s)^{\frac14} 
\] 
for all $0\leq s <t$. 

If, in addition, the initial set $E_0$ is $C^5$-regular, then every flat flow coincides with the classical solution of \eqref{eq:surf-diff}  as long as the latter exists.
\end{theorem}

Theorem \ref{mainthm}  is a combination of two results, global existence and consistency. The existence result is stated in greater detail and proved in Theorem \ref{thm:esistenza_flat_flow}, where we also establish the local absolute continuity of the flat flow with respect to the Monge-Kantorovich distance. The assumption of bounded mean curvature on the initial set is needed to control the $H^{-1}$-distance along the discrete evolution.

The key observation behind our construction is that the $H^{-1}$- and $L^2$-distance proxies together control the Monge-Kantorovich distance as follows (see Lemma  \ref{lem-crucial})
\[
	d_{MK} (F,E) \leq \frac{1}{2}d_{L^2}^2(F;E)+ C d_{H^{-1}}(F;E). 
\]
This estimate is crucial, as $d_{MK}$, unlike the two distance proxies, satisfies the triangle inequality. Moreover, the quadratic dependence on $d_{L^2}$ in the above estimate explains our choice of the quartic regularization term in \eqref{def-reg-energy}.

The consistency result is stated more precisely in  Theorem \ref{thm:thm1}. Its proof is based on the regularity estimates developed in  \cite{CFJKsd}. The main difficulty is to establish the corresponding a priori estimates in the absence of the constraint used in  \cite{CFJKsd}.  Once these estimates are established, the additional $L^2$-regularization term can be treated as a lower-order error in the discrete Euler-Lagrange equation, which vanishes as $h\to 0$.

\subsection*{AI declaration}

The idea underlying the variational scheme is due to the authors.
During the preparation of this article, the authors used Claude 
Opus 5.5 to assist with both the writing and the development of 
the mathematical arguments. ChatGPT was also used to improve the language and presentation 
of the article. In particular, the construction and proof of Example 
\ref{ex:F_unbounded} are entirely due to Claude. This example 
plays an important role in the article, as it shows that the 
minimizing movement scheme may fail to be well-defined for  
unbounded sets.

	\section{Preliminaries}
	\subsection{Notation and conventions of the paper}\label{sezioneprel}
	Throughout the paper we work in the three-dimensional Euclidean space $\R^3$, endowed with the standard inner product $x \cdot y$ and the associated Euclidean norm $\lvert \cdot \rvert$. For $x \in \R^3$ and $r > 0$ we set
	\[
	B_r(x) := \{ y \in \R^3 : \lvert x - y \rvert < r \},
	\]
	and we simply write $B_r := B_r(0)$. Similarly, for $y \in \R^2$ we set $ B'_r(y):= \{z \in \R^2: | z- y | <r\}$ and we simply write $B'_r:= B'_r(0)$. If $r=+ \infty$, we use the convention $B_{+ \infty}(x)=\R^3$. For a set $E \subset \R^3$, we denote by $\mathrm{cl}(E)$ and $\mathrm{int}(E)$ its closure and its interior, respectively, with respect to the Euclidean topology. If $E$ is Lebesgue measurable, $\lvert E \rvert$ denotes its Lebesgue measure. For $s \in [0,3]$, $\mathcal{H}^s$ denotes the $s$-dimensional Hausdorff measure. We write $\overline{\R} := [-\infty, +\infty]$ for the extended real line. For $a \in \R$, we set $a^+:= \max \{ a, 0\}$ and $a^{-}:= \max \{ -a,0\}$. If $\Sigma \subset \R^3$ is an embedded manifold we denote by $\nabla_\Sigma$ the Levi-Civita connection. Finally, $C(\star, \dots, \star)$ denotes a positive constant depending only on the parameters $\star, \dots, \star$, whose value may change from line to line.

	\subsection{Distance function and regular sets}
	\subsubsection{Distance function}\label{subsec:distance_function}
	Given a set $E\subset\R^3$ and a point $x\in\R^3$, we denote by $\mathrm{dist}_E(x)$ the distance from $x$ to $E$, namely
	\[
	\mathrm{dist}_E(x):=\inf_{y\in E}\lvert x-y\rvert .
	\]
	Since $\mathrm{dist}_E=\mathrm{dist}_{\mathrm{cl}(E)}$ (in particular, $\mathrm{dist}_E(x)=0$ if and only if $x\in\mathrm{cl}(E)$), there is no loss of generality in assuming that $E$ is open, and we shall do so throughout. The \emph{signed distance function} to $E$ is defined by
	\begin{equation}\label{distsd}
		d_E(x):=
		\begin{cases}
			\mathrm{dist}_E(x) & \text{if } x\in\R^3\setminus E,\\[2pt]
			-\mathrm{dist}_{\R^3\setminus E}(x) & \text{if } x\in E.
		\end{cases}
	\end{equation}
	Observe that $\lvert d_E(x)\rvert=d_{\pa E}(x)=\mathrm{dist}_{\pa E}(x)$ for every $x\in\R^3$. We begin by recalling some well-known definitions and properties of the signed distance function.
	\begin{itemize}
		\item Like $\mathrm{dist}_E$, the function $d_E$ is $1$-Lipschitz.
		\item By Rademacher's theorem, $d_E$ is differentiable almost everywhere in $\R^3$ and $\nabla d_E \in L^\infty(\R^3,\R^3)$. We denote by
		\begin{equation}
			\mathcal{M}(E) := \left\{ x \in \R^3 :\, d_E \text{ is differentiable at } x \right\}
		\end{equation}
		the set of differentiability points of $d_E$, so that $\vert\R^3 \setminus \mathcal{M}(E)\vert = 0$.
		\item For every $x \in \mathcal{M}(E) \setminus \pa E$, we have $|\nabla d_E(x)| = 1$.
		\item We define the projection $\pi_{\pa E} \colon \mathcal{M}(E) \to \R^3$ by
		\begin{equation}\label{11102026mattina1}
			\pi_{\pa E}(x) := x - d_E(x)\, \nabla d_E(x).
		\end{equation}
		Since $\mathcal{M}(E)$ has full measure, $\pi_{\pa E}$ is defined almost everywhere; moreover, it is measurable and $\pi_{\pa E} \in L^\infty_{\mathrm{loc}}(\R^3,\R^3)$.
		\item Let $x \in \R^3 \setminus \pa E$. Then $x \in \mathcal{M}(E) \setminus \pa E$ if and only if there exists a unique point $y \in \pa E$ such that $\mathrm{dist}_{\pa E}(x) = |x-y|$. In this case, $y = \pi_{\pa E}(x)$ and
		\begin{equation}
			\nabla d_E(x) = \mathrm{sgn}\big(d_E(x)\big)\, \frac{x-y}{|x-y|}.
		\end{equation}
		\item If $ x \in \mathcal{M}(E) \cap E^c$, then the set $ \{ \pi_{\pa E}(x)+ t \frac{x-\pi_{\pa E}(x)}{| x-\pi_{\pa E}(x)|}: \, t \in (0,d_{E}(x)] \}$ is contained in $\mathcal{M}(E) \cap E^c$.
		\item If $ x \in \mathcal{M}(E) \cap \mathrm{int}(E)$, then the set $ \{ \pi_{\pa E}(x)+ t \frac{x-\pi_{\pa E}(x)}{| x-\pi_{\pa E}(x)|}: \, t \in (0,\vert d_{E}(x)\vert] \}$ is contained in $\mathcal{M}(E) \cap \mathrm{int}(E)$.
	\end{itemize}
	
	Given $\delta > 0$, we define the $\delta$-neighborhood of $E \subset \R^3$ by
	\begin{equation}\label{def_neighbourhood}
		\mathcal{I}_{\delta}(E) := \left\{ x \in \R^3 :\, \mathrm{dist}_E(x) < \delta \right\}.
	\end{equation}
	\subsubsection{Regular sets}
	We begin by recalling the definitions of the uniform ball condition and of $C^{k,\alpha}$-regular sets.
	\begin{definition}
		We say that a set $E \subset \mathbb{R}^3$ satisfies the \emph{uniform ball condition}, and we write \textsc{UBC}, with radius $r_0>0$ if, for every $x \in \partial E$, there exist balls $B_{r_0}(x_{+})$ and $B_{r_0}(x_{-})$ such that
		\begin{equation}
			B_{r_0}(x_{+}) \subset \R^3 \setminus E, \quad B_{r_0}(x_{-}) \subset E \text{ and } x \in \pa B_{r_0}(x_{+}) \cap \pa B_{r_0}(x_{-}).
		\end{equation}
		
		A set $E \subset \R^3$ is said to be $C^{k,\alpha}$-regular (resp. $W^{k,p}$-regular), for some integer $k \geq 1$ and $ \alpha \in [0,1]$ (resp. $p \in[1,+\infty]$), if for every $x \in \pa E$ there exist $r>0$ and a function $f \in C^{k,\alpha}(\R^2)$ (resp. $W^{k,p}(\R^2)$) such that, up to an isometry of $\R^3$, 
		\begin{equation}
			B_r(x) \cap  E = B_r(x) \cap \left\{ (y,t) \in \R^3 : \, t < f(y),\, y \in \R^2  \right\}.
		\end{equation}
	\end{definition}
	If $E$ satisfies the \textsc{UBC} with radius $r_0$, then, for every $x \in \pa E$, up to an isometry of $\R^3$, one has
	\begin{equation}\label{24112025form1}
		B_{\frac{r_0}{2}}(x) \cap E = B_{\frac{r_0}{2}}(x) \cap \left\{ (y,t) \in \R^3 : \, t < f(y),\, y \in \R^2  \right\}, 
	\end{equation}
	where the isometry maps $x$ to $0$ and $\nu_E(x)$ to $e_3$, and $f \in C^{1,1}(\R^2)$ satisfies $f(0)=0$, $\nabla f(0)=0$, $\|\nabla f\|_{L^\infty(B'_{r_0/2})} \leq \frac{C}{r_0}$ for a universal constant $C>0$ (see, for instance,~\cite[Theorem 2.6]{Da2018},~\cite[Proposition 2.7]{JN},~\cite[Proposition 2.1]{MM2000}).  We now recall the definition of uniform $C^{k,\alpha}$-regularity.
	\begin{definition}
		Let $k \geq 1$ and $ \alpha \in [0,1]$. A set $E \subset \R^3$ is said to be uniformly $C^{k,\alpha}$-regular with constants $r_0>0,\,C_0>0$ if it satisfies the \textsc{UBC} with radius $r_0$ and the function $f $ appearing in~\eqref{24112025form1} satisfies $ \| f \|_{C^{k,\alpha}(B'_{\frac{r_0}{2}}) } \leq C_0$.
	\end{definition}
	Below we introduce some objects that will be used repeatedly throughout the paper. Let $E \subset \R^3$ be a bounded $C^1$-regular set.
	\begin{itemize}\label{26082026itemize}
		\item For every $x \in \partial E$ we denote by $\nu_E(x)$ the outward unit normal vector.
		\item For every $x \in \pa E$ we denote by $T_{x} \pa E := \langle \nu_E(x) \rangle^{\bot}$ the tangent plane to $\pa E$ at $x$.
		\item We define the matrix-valued map
		\begin{equation}
			P_{\pa E}: \pa E \rightarrow \R^{3 \times 3}, \quad  P_{\pa E}(x):= I- \nu_{E}(x) \otimes \nu_E(x).
		\end{equation}
		For every $x \in \pa E$, the matrix $P_{\pa E}(x)$ is the orthogonal projection onto the tangent plane $T_x \pa E$.
		\item Given $n \geq 1$ and $X \in C^1(\R^3, \R^n)$, we define the tangential differential of $X$ as the map $ \nabla_{\pa E} X : \pa E \rightarrow \R^{n \times 3}$ given by
		\begin{equation}
			\nabla_{\pa E} X= \nabla X P_{\pa E}= \nabla X- \nabla X \nu_E \otimes \nu_E.
		\end{equation} 
		\item For $X \in C^1(\R^3, \R^3)$, we define the tangential divergence of $X$ by $\div_{\pa E} X= {\rm tr} (\nabla_{\pa E} X)$.
		\item For every $x\in \partial E$, we denote by $I_x$ the natural inclusion of $T_x \pa E$ into $\R^3$, namely the linear map $I_x : T_x \pa E \rightarrow \R^3$, $ I_x \tau := \tau$.
		\item The tangential Jacobian of $X \in C^1(\R^3,\R^3)$ at $x\in \partial E$ is then defined as
		\begin{equation}\label{26082026Jaco}
			J_{\pa E} X(x):= \sqrt{ \det \left( \left( \nabla_{\pa E} X(x)I_x \right)^T \left( \nabla_{\pa E} X(x)I_x \right)  \right)  }.
		\end{equation}
		\item  We set
		\begin{equation}\label{Set_L_E}
			\mathcal{L}(E):=\left\{  (x,t) \in \pa E \times \R : d_E(x+t \nu_E(x))=t  \right\}.
		\end{equation}
		Since $\nu_E$ is continuous on the closed set $\pa E$ and $d_E$ is $1$-Lipschitz, $ \mathcal{L}(E)$ is a closed subset of $\R^{4}$.
		\item  We set
		\begin{equation}\label{Set_N_E}
			\mathcal{N}(E):= \left\{  x+t \nu_E(x) \in \R^3 : (x,t) \in \mathcal{L}(E) \right\}.
		\end{equation}
		We have $\mathcal{M}(E)\subset  \mathcal{N}(E)$. Since $ |  \mathcal{M}(E)^c |=0$, the completeness of the Lebesgue measure yields
		\begin{equation} \label{Set_M_E_subset_N_E}
			\mathcal{N}(E)\text{ is Lebesgue measurable and } \vert \mathcal{N}(E)^c  \vert=0.
		\end{equation}
		\item The set $\mathcal{N}(E)$ can be decomposed into slices as follows. For every $x \in \pa E$, we set
		\begin{equation}\label{Set_N_E_x}
			\mathcal{N}_x(E):= [l_x^{-},l_x^{+}] \cap \R,
		\end{equation} 
		where 
		\begin{equation}
			l_x^{-}:= \inf \left\{ t \in \overline{\R} : (x,t) \in \mathcal{L}(E) \right\}, \,\, l_x^{+}:= \sup \left\{ t \in \overline{\R}  : (x,t) \in \mathcal{L}(E) \right\}
		\end{equation}
		and the set $ \mathcal{N}_x(E)$ is an interval; indeed, if $(x,t)\in\mathcal{L}(E)$, then $(x,s)\in\mathcal{L}(E)$ for every $s$ between $0$ and $t$, since $B_{|s|}(x+s\nu_E(x))\subset B_{|t|}(x+t\nu_E(x))$.
		Then
		\begin{equation}\label{Set_N_E_slice}
			\mathcal{N}(E)= \left\{ x+t \nu_E(x): x \in \pa E \text{ and } t \in \mathcal{N}_x(E)  \right\}.
		\end{equation}
	\end{itemize}
	Assume now that $ E \subset \R^3$ is a bounded $C^2$-regular set. We collect below further definitions and properties that will be used repeatedly throughout the paper. 
	\begin{itemize}
		\item We denote by $B_E:= \nabla_{\pa E} \nu_E$ the symmetric matrix associated with the second fundamental form. For every $x \in \pa E$, we have
		$$B_E(x)= \kappa_1(x) \tau_1(x) \otimes \tau_1(x) + \kappa_2(x) \tau_2(x) \otimes \tau_2(x),$$
		where $\kappa_1,\, \kappa_2$ are the principal curvatures and $\tau_1,\, \tau_2$ are the associated principal directions in the tangent plane $T_x \pa E$.
		\item We define the mean curvature and the Gaussian curvature of $\pa E$ at $x$ by
		\begin{equation}\label{Mamma_Roma}
			H_E(x):= {\rm tr} \left( B_E(x) \right), \quad K_E(x):= \det \left(  I_x^{T} B_E(x) I_x \right).
		\end{equation}
		Observe that $ H_E= \kappa_1+\kappa_2$ and $K_E= \kappa_1 \kappa_2$. 
		\item For $X \in C^1(\pa E, \R^n)$, the tangential differential of $X$ is defined by extending $X$ to a tubular neighborhood of $\partial E$ via $\widetilde{X}:= X \circ \pi_{\pa E}$ and setting $ \nabla_{\pa E} X:= \nabla_{\pa E} \widetilde{X}$.
		\item For $X \in C^1(\pa E, \R^3)$, we define the tangential divergence of $X$ by $ \div_{\pa E} X:=\div_{\pa E} \widetilde{X}$.
		\item For $f \in C^2(\pa E)$, we define the Laplace--Beltrami operator by
		\begin{equation}\label{LaplaceBeltraimiop}
			\Delta_{\pa E} f:= \div_{\pa E} \nabla_{\pa E}f = \mathrm{tr}\big( \nabla_{\pa E}^2 \widetilde{f} \,\big).
		\end{equation}
		\item If $E$ satisfies the \textsc{UBC} with radius $r_0$, then $ \vert B_E (x) \vert \leq 2/r_0$ for every $x \in \pa E$.
		\item For every vector field $ X \in C^1(\pa E,\R^3)$, the divergence theorem on $\partial E$ reads
		\begin{equation}
			\int_{\pa E}\div_{\pa E} X \, d \mathcal{H}^2= \int_{\pa E} H_E \left( X \cdot \nu_E \right) \, d \mathcal{H}^2.
		\end{equation}
		\item If $E$ satisfies the \textsc{UBC} with radius $r_0$, then for every $t \in (-r_0,r_0)$ the map $ \Phi_t: \pa E \rightarrow \{ x: \, d_E(x)=t\}$ defined by $\Phi_t(x):=x+ t \nu_E(x)$ is a bijection.
		\item  If $E$ satisfies the \textsc{UBC} with radius $r_0$, then the projection onto $\pa E$ is well defined on $\mathcal{I}_{r_0}(\pa E)$ and
		\begin{equation}
			x=\pi_{\pa E}(x)+ d_E(x)\nabla d_E(x) \text{ for every }x \in \mathcal{I}_{r_0}(\pa E).
		\end{equation}
		\item If $E$ satisfies the \textsc{UBC} with radius $r_0$, then $d_E \in C^2( \mathcal{I}_{r_0}(\pa E))$, $ | \nabla d_E (x)|=1$ for every $x \in \mathcal{I}_{r_0}(\pa E)$ and
		\begin{equation}
			\nabla^2 d_E(x)= B_E \left( \pi_{\pa E}(x)  \right) \left( I+d_E(x)B_E(\pi_{\pa E}(x) )  \right)^{-1} \text{ for every }x\in \mathcal{I}_{r_0}(\pa E),
		\end{equation}
		see~\cite[formula 2.33]{JN} for a proof.
		\item If $E$ satisfies the \textsc{UBC} with radius $r_0$, then $\pi_{\pa E} \in C^1(\mathcal{I}_{r_0}(\pa E))$ and, for every $y \in \mathcal{I}_{r_0}(\pa E)$, setting $x:= \pi_{\pa E}(y)$, we have
		\begin{equation}
			\nabla \pi_{\pa E}(y)= I-  \nu_E (x) \otimes  \nu_E (x)-d_E(y)  B_E(x)  \left( I + d_E(y) B_E (x) \right)^{-1}.
		\end{equation}
		\item Assume that $E$ satisfies the \textsc{UBC} with radius $r_0$ and let $f \in C^{1}(\pa E)$. Since $f \circ \pi_{\pa E}= f \circ \pi_{\pa E} \circ \pi_{\pa E}$, it follows that, for every $y \in \mathcal{I}_{r_0}(\pa E)$,
		\begin{equation}
			\nabla \big( f \circ \pi_{\pa E} \big)(y)=  \nabla \big( f \circ \pi_{\pa E} \big) \circ \pi_{\pa E}(y) \big( \nabla \pi_{\pa E}(y) \big)= \nabla_{\pa E} f (\pi_{\pa E}(y)) \big( \nabla \pi_{\pa E}(y) \big),
		\end{equation}
		where we have used that $\nabla (f \circ \pi_{\pa E})(z)= \nabla_{\pa E} f (z)$ for $z \in \pa E$. 
	\end{itemize}
\begin{lemma}\label{12_11_lemma1}
	Let $E \Subset \R^3$ be a $W^{2,p}$-regular set, for some $p>2$, such that $\| H_E \|_{L^\infty(\pa E)} < +\infty$, and let $g: \R^3 \to \R$ be a Borel function such that either $g \in L^1(\R^3)$, or $g \geq 0$ a.e.\ in $\R^3$, or $g \leq 0$ a.e.\ in $\R^3$. Then
	\begin{equation}\label{fedeli_alla_linea_la_linea_non_c}
		\int_{\R^3} g(x)\, dx = \int_{\pa E} \int_{\mathcal{N}_x(E)} g (x+ t \nu_E(x)) \big(  1+ t H_E(x)+ t^2 K_E(x) \big) \,dt d \mathcal{H}^2_x,
	\end{equation}
	where $ \mathcal{N}_x(E) $ is defined in \eqref{Set_N_E_x}. Moreover, the function
	\begin{equation}\label{12_11_form1}
		x \in \pa E \mapsto \int_{\mathcal{N}_x(E)} g(x+ t \nu_{E}(x)) \big(  1+ t H_E(x) + t^2 K_E(x) \big) \, dt 
	\end{equation}
	is defined for $\mathcal{H}^2$-a.e.\ $x \in \pa E$ and is $\mathcal{H}^2$-measurable. Moreover, it takes values in $[0,+\infty]$ if $g \geq 0$ a.e.\ in $\R^3$, it takes values in $[-\infty,0]$ if $g \leq 0$ a.e.\ in $\R^3$, and it belongs to $L^1(\pa E)$ if $g \in L^1(\R^3)$.
\end{lemma}
\begin{proof}
	We start by observing that, since $E$ is $W^{2,p}$-regular, for $\mathcal{H}^2$-a.e.\ $x \in \pa E$ the distributional principal curvatures $\kappa_1(x)$ and $\kappa_2(x)$ exist. We prove the statement only in the case $g\geq 0$ everywhere in $\R^3$; the remaining cases are left to the reader. Throughout the proof, we fix Borel representatives of $H_E$ and $K_E$. For $t \in \R$, we define the map $ \Phi_t : \pa E \rightarrow \R^3$ by $ \Phi_t(x):=x+ t \nu_E(x)$. The map $ \Phi_t$ is H\"older continuous and its tangential Jacobian is
	\begin{equation}\label{26082026JacoPhi_t}
		J_{\pa E} \Phi_t(x)= \vert 1+ t H_E(x)+ t^2 K_E(x) \vert  \text{ for $\mathcal{H}^2$-a.e.\ }x \in \pa E.
	\end{equation}
	Indeed, let $\tau_1, \tau_2$ be the principal directions associated with the principal curvatures $\kappa_1, \kappa_2 \in L^p(\pa E)$. Then, for $\mathcal{H}^2$-a.e.\ $x \in \pa E$, we obtain
	\begin{equation}
		\begin{split}
			\nabla_{\pa E} \Phi_t(x)&= I- \nu_E(x)\otimes \nu_E(x)+ t \nabla_{\pa E}\nu_E(x)\\
			&= I- \nu_E(x)\otimes \nu_E(x)+ t B_E(x)= \begin{pmatrix}
				1+t\kappa_1 & 0 & 0 \\
				0 & 1+t\kappa_2 & 0 \\
				0 & 0 & 0
			\end{pmatrix}.
		\end{split}
	\end{equation}
	Here, the above matrix is written with respect to the basis $\{\tau_1(x),\tau_2(x),\nu_E(x)\}$. Combining this with \eqref{26082026Jaco}, we deduce \eqref{26082026JacoPhi_t}. We point out that, in general, $\Phi_t$ is not Lipschitz continuous, and thus the area formula for Lipschitz maps (see \cite[Theorem 11.6]{Maggibook}) cannot be applied directly. However, $\pa E$ is a $C^1$-regular surface which is locally parametrized by maps of the form $\varphi(z)=(z,f(z))$ with $f \in W^{2,p}$, and $\Phi_t \circ \varphi= \varphi+ t\, \nu_E \circ \varphi \in W^{1,p}(B'_r;\R^3)$ with $p>2$. Therefore, $\Phi_t$ is differentiable at $\mathcal{H}^2$-a.e.\ point of $\pa E$, with differential given by the weak tangential differential computed above (see \cite[Section 6.2]{EvansGariepy}), and $\Phi_t$ satisfies Lusin's condition (N) with respect to $\mathcal{H}^2$, namely $\mathcal{H}^2(\Phi_t(Z))=0$ for every $Z \subset \pa E$ with $\mathcal{H}^2(Z)=0$ (see \cite{MarcusMizel1973}). Moreover, by \cite[3.1.8]{Federer}, $\pa E$ is, up to an $\mathcal{H}^2$-null set, the union of countably many Borel sets on each of which $\Phi_t$ is Lipschitz continuous. Applying the area formula for Lipschitz maps on each of these sets and using Lusin's condition (N) on the remaining $\mathcal{H}^2$-null set, we deduce that the area formula holds for $\Phi_t$ (see \cite{MarcusMizel1973}): for every Borel function $h: \R^3 \to [0,+\infty]$,
	\begin{equation}\label{area_W1p}
		\int_{\pa E} h(\Phi_t(x))\, J_{\pa E}\Phi_t(x)\, d\mathcal{H}^2_x= \int_{\R^3} h(z)\, \mathcal{H}^0\big(\{ y \in \pa E : \Phi_t(y)=z\}\big)\, d\mathcal{H}^2_z .
	\end{equation}\\
	\textit{Claim:} For $\mathcal{H}^2$-a.e.\ $x\in \pa E$ and every $t \in \mathcal{N}_x(E)$, we have
	\begin{equation}\label{12_11_claim}
		1+t\kappa_i(x)\geq 0 \text{ for }i=1,2.
	\end{equation}

	Let $G \subset \pa E$ be the set of points at which $\nu_E$, regarded as a map defined on the $C^1$-regular surface $\pa E$, is differentiable and its differential coincides with $B_E$. Since $\nu_E \circ \varphi \in W^{1,p}(B'_r;\R^3)$ with $p>2$ for every local parametrization $\varphi$ of $\pa E$ as above, we have $\mathcal{H}^2(\pa E \setminus G)=0$ (see \cite[Section 6.2]{EvansGariepy}). Let $x \in G$ and $t \in \mathcal{N}_x(E)\setminus\{0\}$, the case $t=0$ being trivial. Up to an isometry of $\R^3$, we may assume that $x=0$, $\nu_E(x)=e_3$ and that there exist $r \in (0,|t|)$ and $f \in C^1(B'_r)\cap W^{2,p}(B'_r)$ with $f(0)=0$ and $\nabla f(0)=0$ such that $\{(z,f(z)): z \in B'_r\} \subset \pa E$ and
	\[
	\nu_E(z,f(z))= \frac{(-\nabla f(z),1)}{\sqrt{1+|\nabla f(z)|^2}} \qquad \text{for every } z \in B'_r.
	\]
	Since $x \in G$, the map $\nabla f$ is differentiable at $0$ and $\nabla^2 f(0)= -A$, where $A$ is the $2 \times 2$ matrix representing $B_E(x)$ on $T_x\pa E=\R^2 \times \{0\}$; in particular, $A\tau_i \cdot \tau_i= \kappa_i(x)$ for $i=1,2$. Integrating $\nabla f$ along segments, we get
	\[
	f(z)= \int_0^1 \nabla f(sz)\cdot z \, ds= -\frac12 Az\cdot z+ o(|z|^2) \qquad \text{as } z \to 0 .
	\]
	Since $d_E(x+t\nu_E(x))=t$, we have $B_{|t|}(te_3) \cap \pa E= \emptyset$, and thus $|z|^2+ (f(z)-t)^2 \geq t^2$, that is,
	\[
	2t f(z) \leq |z|^2+ f(z)^2 \qquad \text{for every } z \in B'_r.
	\]
	Choosing $z=s\tau_i$, with $s>0$ small, and using $f(s\tau_i)= -\frac{s^2}{2}\kappa_i(x)+o(s^2)$, we obtain $-t\kappa_i(x)s^2 + o(s^2) \leq s^2+ o(s^2)$. Dividing by $s^2$ and letting $s \to 0^+$, we deduce $1+t\kappa_i(x) \geq 0$. This proves the claim, since $\mathcal{H}^2(\pa E \setminus G)=0$.
	By the claim, formula \eqref{26082026JacoPhi_t} becomes
	\begin{equation}\label{17092026JacoPhi_t}
		J_{\pa E}\Phi_t(x)= 1+ t H_E(x)+ t^2 K_E(x) \quad\text{ for $\mathcal{H}^2$-a.e.\ $x \in \pa E$ and every $t \in \mathcal{N}_x(E)$}.
	\end{equation}
We point out that the $\mathcal{H}^2$-null set of points $x \in \pa E$ for which \eqref{26082026JacoPhi_t} or \eqref{17092026JacoPhi_t} may fail does not depend on $t$, since both identities hold for every $x \in G$ and every $t \in \R$ (resp.\ every $t \in \mathcal{N}_x(E)$).
	Now, using the coarea formula (see \cite[Theorem 2.93]{AmbFuscPall}) combined with $\vert  \R^3 \setminus \mathcal{M}(E) \vert=0$, we obtain
	\begin{equation}
		\begin{split}
			0 = \int_{ \R^3 \setminus \mathcal{M}(E)} | \nabla d _E | dx = \int_{-\infty}^{+ \infty} \int_{\R^3 \setminus \mathcal{M}(E) \cap \{y: d_E(y)=t\}} d \mathcal{H}^2 dt.
		\end{split}
	\end{equation}
	This implies that $ \mathcal{H}^2(\R^3 \setminus \mathcal{M}(E) \cap \{y : d_E(y)=t\})=0$ for a.e.\ $t \in \R$. Hence, by \eqref{area_W1p}, for a.e.\ $t \in \R$ we have
	\begin{equation}\label{Remo_Remotti}
		\begin{split}
			\int_{\pa E} &\chi_{\R^3 \setminus \mathcal{M}(E)}(\Phi_t(x)) \chi_{\{y: d_E(y)=t\}}(\Phi_t(x)) J_{\pa E} \Phi_t(x)\, d \mathcal{H}^2_x \\
			&= \int_{\R^3 \setminus \mathcal{M}(E) \cap \{y: d_E(y)=t\}} \mathcal{H}^0(\{ y \in \pa E: \Phi_t(y)=x\}) \, d \mathcal{H}^2_x	=0.
		\end{split}
	\end{equation}
	Recall that $d_E$ is differentiable on $\mathcal{M}( E)$ and that $ | \nabla d_E (x)|=1$ for every $ x \in  \mathcal{M}( E)$. Therefore, using the coarea formula (see \cite[Theorem 2.93]{AmbFuscPall}), we obtain
	\begin{equation}\label{12_Cicerenella_1}
		\begin{split}
			&\int_{\R^3} g(x)\, dx= \int_{\R^3}  g(x) \chi_{\mathcal{M}(E)}(x) \, dx  = \int_{\R^3}  g(x) | \nabla d_{E}(x) | \chi_{\mathcal{M}(E)}(x) \, dx \\
			&= \int_{-\infty}^{+ \infty}\int_{ \{y: d_E(y)=t\}} g(x) \chi_{\mathcal{M}(E)}(x) \, dt\, d \mathcal{H}^2_x  = \int_{-\infty}^{+ \infty}\int_{ \Phi_t(\pa E)}  g(x) \chi_{\mathcal{M}(E)}(x) \chi_{\{y \in \R^3: d_E(y)=t\}}(x) \, dt\, d \mathcal{H}^2_x\\
			& = \int_{-\infty}^{+ \infty}\int_{ \Phi_t(\pa E)}  g(x) \chi_{\mathcal{M}(E)}(x) \chi_{\{y: d_E(y)=t\}}(x) \frac{\mathcal{H}^0(  \{ y \in \pa E: \Phi_t(y)=x\})}{\mathcal{H}^0( \{ y \in \pa E: \Phi_t(y)=x\})} \, dt\, d \mathcal{H}^2_x \\
			&= \int_{-\infty}^{+ \infty} \int_{\pa E} g(x+t \nu_E(x))\chi_{\mathcal{M}(E)}(x+t \nu_E(x)) \chi_{\{y: d_E(y)=t\}}(x+t \nu_E(x)) J_{\pa E} \Phi_t(x) \, dt d \mathcal{H}^2_x \\
			& = \int_{-\infty}^{+ \infty} \int_{\pa E} g(x+t \nu_E(x))\chi_{\mathcal{N}_x(E)}(t) \chi_{\mathcal{M}(E)}(x+t \nu_E(x)) \chi_{ \{ y: d_E(y)=t\}}(x+ t \nu_E(x)) J_{\pa E}\Phi_t(x) \, d \mathcal{H}^2_x dt \\
			& = \int_{-\infty}^{+ \infty}\int_{\pa E} g(x+ t \nu_E(x)) \chi_{\mathcal{N}_x(E)}(t) J_{\pa E} \Phi_t(x)\, d \mathcal{H}^2_x dt\\
			&=\int_{\pa E} \int_{\mathcal{N}_x(E)} g(x+ t \nu_{E}(x)) \big(  1+ t H_E(x) + t^2 K_E(x) \big) \, dt d \mathcal{H}^2_x,
		\end{split}
	\end{equation}
	where in the first equality we have used that $\vert \R^3 \setminus \mathcal{M}(E) \vert =0$; in the second equality we have used that $\vert \nabla d_E \vert =1$ on $\mathcal{M}(E)$; in the third equality we have used the coarea formula; in the fourth equality we have used that $\{y \in \R^3:d_E(y)=t\}  \cap \mathcal{M}(E) \subset \Phi_t(\pa E)$; in the fifth equality we have used that, if $z \in \mathcal{M}(E)$ and $d_E(z)=t$, then $\mathcal{H}^0( \{ y \in \pa E: \Phi_t(y)=z\})=1$; in the sixth equality we have used the area formula \eqref{area_W1p}; in the seventh equality we have used that $ \chi_{\mathcal{M}(E)}(x+t \nu_E(x)) \chi_{ \{ y: d_E(y)=t\}}(x+ t \nu_E(x)) =  \chi_{\mathcal{N}_x(E)}(t) \chi_{\mathcal{M}(E)}(x+t \nu_E(x)) \chi_{ \{ y: d_E(y)=t\}}(x+ t \nu_E(x))$ for $x \in \pa E$; in the eighth equality we have used \eqref{Remo_Remotti} and the fact that $d_E(x+t\nu_E(x))=t$ for every $(x,t) \in \mathcal{L}(E)$; and in the last equality we have used Fubini's theorem combined with \eqref{17092026JacoPhi_t}. We also observe that the function $(x,t) \mapsto g(x+ t \nu_{E}(x)) \chi_{\mathcal{N}_x(E)}(t) \big(  1+ t H_E(x) + t^2 K_E(x) \big)$ is a Borel function on $\pa E \times \R$, which is nonnegative for $\mathcal{H}^2$-a.e.\ $x \in \pa E$ and every $t \in \R$ (recall that $\chi_{\mathcal{N}_x(E)}(t)=\chi_{\mathcal{L}(E)}(x,t)$ and that $\mathcal{L}(E)$ is closed). Therefore, by the Fubini--Tonelli theorem, which we have used in the last equality above, the function
	\begin{equation}
		x \in \pa E \mapsto \int_{\mathcal{N}_x(E)} g(x+ t \nu_{E}(x)) \big(  1+ t H_E(x) + t^2 K_E(x) \big) \, dt \in [0,+\infty]
	\end{equation}
	is Borel measurable.
\end{proof}
	We now recall the definition of a normal graph.
	\begin{definition}
		Let $E \subset \R^3$ be a bounded $C^2$-regular set that satisfies the \textsc{UBC} with radius $r_0$.  Let $F \subset \R^3$ be a bounded set. We say that $\pa F$ is a normal graph over $\pa E$ if there exists a function $\psi: \pa E \rightarrow (-r,r)$ with $r < r_0$, called the height function, such that 
		\begin{equation}
			\pa F= \{ x + \psi(x)\nu_{E}(x) : x \in \pa E\} \text{ and } E \Delta F \subset {\rm cl} \big( \mathcal{I}_r(\pa E) \big).
		\end{equation}
	\end{definition}
	We can state the following lemma, which provides an expansion of the mean curvature of a set whose boundary is a normal graph over a reference manifold, with the remainder expressed in terms of the second fundamental form and of the covariant derivatives of the height function; see \cite{CFJKsd, KubKub2026} for the proof.
	\begin{lemma}
		\label{lem:expand-mean-curv}
		Assume that $E\subset\R^3$ is $C^3$-regular and satisfies the \textsc{UBC} with radius $r_0$, and that $F\subset\R^3$ is a $C^2$-regular set such that $\pa F$ is a normal graph over $\pa E$ with height function $\psi \in C^2(\pa E)$. Then, for every $x \in \pa E$, we have
		\[
		H_F(\Psi(x)) = - \Delta_{\pa E}\psi(x)  + H_E(x) + R_0(x),
		\]
		where $\Psi(x):= x+ \psi(x)\nu_E(x)$. The error term is of the form 
		\begin{equation}
			\label{eq:error-R-0}
			R_0 = \la  A_1(\psi B_E ,\nabla_{\pa E} \psi ),  \nabla_{\pa E}^2 \psi  \ra +  \la  A_2(\psi B_E,\nabla_{\pa E} \psi ) ,  \nabla_{\pa E}  (\psi B_E)\ra  + a_0(\psi,\nabla_{\pa E}  \psi , B_E)
		\end{equation}
		where $A_1,A_2$ are smooth tensor fields such that $A_i(0,0) = 0$ and $a_0$ is a smooth function with $a_0(0,0,\cdot) = 0$.
	\end{lemma}
	\subsection{Function spaces and interpolation results} Let $E \Subset \R^3$ be a $C^{m}$-regular set.
	For $l <m$, we define the Sobolev space $W^{l,p}(\pa E)$, for $p \in [1,\infty]$ and $l \in \N$, as in~\cite{AubinBook2}. Given $f \in W^{l,p}(\pa E)$, we set, for $p < \infty$,
	\begin{equation}
		\| f\|_{W^{l,p}(\pa E )}^p := \sum_{k = 0}^l \int_{\pa E} | \nabla_{\pa E}^k f|^p\, d \mathcal{H}^{2}
	\end{equation}
	and for $p = \infty$
	\[
	\| f\|_{W^{l,\infty}( \pa E )} := \sum_{k = 0}^l \text{ess}\sup_{\!\!\!\!\!\!\!\!\!\!\!x \in \pa E } | \nabla_{\pa E}^k f|.
	\]
	We set $H^l(\pa E) := W^{l,2}(\pa E)$. For every integer $m \geq 0$ we set $\| u\|_{C^{m}(\pa E )} := \| u\|_{W^{m,\infty}(\pa E )}$. Moreover, the first-order Sobolev space of real-valued functions can be equivalently defined by means of tangential derivatives, and we adopt this point of view throughout the paper. In our setting we also need the homogeneous Sobolev space $\dot{H}^1(\pa E)$, which we define as
	\begin{equation}\label{12102026Ecce_bombo}
		\dot{H}^1(\pa E ):= \left\{ u \in H^1(\pa E ): \int_{\pa E} u \, d \mathcal{H}^2=0 \right\}.
	\end{equation}
	For $\alpha \in (0,1]$, we define the H\"older norm of a continuous function $u : \pa E \to \R$ by
	\[
	\| u\|_{C^\alpha(\pa E )} =  \sup_{\substack{x \neq y \\ x,y \in \pa E}} \frac{|u(y) - u(x)|}{d(y,x)^\alpha} + \|u\|_{L^\infty(\pa E)},
	\]
	where $d(y,x)$ denotes the geodesic distance between $x$ and $y$ on $\pa E$. For $k \geq 1$ and $\alpha \in (0,1]$, we set $\|u\|_{C^{k,\alpha}(\pa E)} := \|u\|_{C^{k}(\pa E)} + \|\nabla_{\pa E}^k u\|_{C^{\alpha}(\pa E)}$.
	 If $E \subset B_{R_0} \subset  \R^3$ is uniformly $C^{m,\beta}$-regular for some $m \geq 2$, with constants $r_0,C_0$, then the classical interpolation inequality in H\"older norms also holds: for $0 < \alpha < \beta \leq1$ and $0 \leq k \leq l \leq m$,
	\begin{equation} \label{eq:Holder-interpolate}
		\|f\|_{C^{k,\alpha}(\pa E)} \leq C \|f\|_{C^{l,\beta}(\pa E)}^\theta\|f\|_{C^{0}(\pa E)}^{1-\theta}, \qquad \text{for }\, \theta = \frac{k+\alpha}{l+\beta}, 
	\end{equation}
	where the constant $C$ depends on $r_0, R_0, C_0, k,l,\alpha,\beta $; see, for instance, \cite[Example 1.9]{Lunardi2018}.
	The $H^{-1}$-norm on $\pa E$ is defined by 
	\begin{equation}\label{Norma_hakkamenouno}
		\| f \|_{H^{-1}(\pa E)}:=\sup_{ \| \nabla_{\pa E} g \|_{L^2(\pa E)} \leq 1} \int_{\pa E} f g \, d \mathcal{H}^2. 
	\end{equation}
Then the following inequalities trivially hold
\begin{equation}\label{interp_hakka}
	\begin{split}
		&\int_{\pa E }  fg \, d \mathcal{H}^2 \leq \| \nabla_{\pa E} g \|_{L^2(\pa E)} \| f \|_{H^{-1}(\pa E)},\\
		& \| f \|_{L^2(\pa E)} \leq \| \nabla_{\pa E} f \|^{1/2}_{L^2(\pa E)} \| f \|^{1/2}_{H^{-1}(\pa E)}
	\end{split}
\end{equation}
for every $f,g \in H^1(\pa E)$.
	\subsection{Sets of finite perimeter and almost minimizers of the perimeter}\label{sec:almost_min}
	Given a Borel set $E \subset \R^3$, we define its De Giorgi perimeter by
	\begin{equation}\label{Def_P(E)}
		P(E):= \sup \left\{ \int_{E} \div T \, dx : T \in C^1_c(\R^3,\R^3),\, \| T\|_{L^\infty(\R^3, \R^3)} \leq 1   \right\}.
	\end{equation}
	For every set $E  \subset \R^3$ of finite perimeter, we denote by $\partial^* E \subset \R^3$ its reduced boundary and by $\nu_{E}: \partial^* E \rightarrow \mathbb{R}^3$ the measure-theoretic outer unit normal vector field. By De Giorgi's structure theorem, $P(E)=\mathcal{H}^{2}(\partial^*E)$. For a comprehensive treatment of the subject, we refer the reader to \cite{AmbFuscPall} and \cite{Maggibook}. We recall that sets of finite perimeter are defined up to sets of measure zero. For this reason, throughout the paper, whenever we consider a set of finite perimeter $E \subset \R^3$, we always refer to its topological representative, namely
	\begin{equation}\label{021126form2}
		E = E^{(1)}= \left\{  x \in \R^3\, :\,\exists \lim_{r \rightarrow 0^+} \frac{ \vert E \cap B_r(x)\vert }{\vert B_r(x) \vert}=1 \right\}.
	\end{equation}
	For this representative, we have $ \overline{\pa^* E}= \pa E$. We denote by $E^{(0)}$ the set
	\begin{equation}\label{021126form1}
		E^{(0)}= \left\{  x \in \R^3\, :\,\exists \lim_{r \rightarrow 0^+} \frac{ \vert E \cap B_r(x)\vert }{\vert B_r(x) \vert}=0 \right\}.
	\end{equation}
Furthermore, we recall that the sets $E^{(1)}$ and $E^{(0)}$ are well defined for every Borel set, even with infinite perimeter.

 We now recall the well-known first variation formula for the perimeter.	Let $E \subset \R^3$ be a bounded $C^2$-regular set. For any vector field $X \in C^1_c(\R^3,\R^3)$, let $(\Phi (t,\cdot))_{t \in (-\varepsilon,\varepsilon)}$ be the unique solution of the Cauchy problem
	\begin{equation}
		\begin{cases}
			\frac{\pa }{\pa t} \Phi (t,x)= X\big( \Phi(t,x) \big) \quad \forall x \in \R^3, t \in (-\varepsilon,\varepsilon),\\
			\Phi(0,x)=x \quad \forall x \in \R^3. 
		\end{cases}
	\end{equation}
	Then we have
	\begin{equation}
		\frac{d}{d t} \bigg|_{t=0} P(\Phi(t,E)) = \int_{\pa E} H_E X \cdot \nu_E \, d \mathcal{H}^2= \int_{\pa E} \div_{\pa E}(X)\, d \mathcal{H}^2.
	\end{equation} 
	
	We now recall the definition of a $(\Lambda,\alpha,\rho_0)$-minimizer of the perimeter, see \cite[Definition 2.6]{CFJKsd}.
	\begin{definition}
		\label{def:lambda-mini}
		Let $\Lambda \geq 0$, $\alpha \in [0,1/3)$ and $\rho_0 \in (0,+\infty]$. We say that a set of finite perimeter $F\subset \R^3$ is a \emph{$(\Lambda,\alpha,\rho_0)$-minimizer of the perimeter} if
		\[
		P(F) \leq P(G) + \Lambda |F\Delta G|^{1-\alpha}
		\]
		for every set of finite perimeter $G \subset \R^3$ such that $F \Delta G \subset B_{r}(x)$ for some $x \in \R^3$ and some $r \leq \rho_0$.
		Moreover, we say that $F$ is a \emph{$(\Lambda,\rho_0)$-minimizer of the perimeter} if it is a $(\Lambda,0,\rho_0)$-minimizer of the perimeter.
	\end{definition}
	We point out that Definition~\ref{def:lambda-mini} is closely related to the notion of $\omega$-minimizer of the perimeter, see \cite{Tamanini1984}. We recall that, given $\omega_0>0$, $\rho_1\in (0,+\infty]$ and $\beta \in (0,1]$, a set of finite perimeter $F \subset \R^3$ is an \emph{$(\omega_0,\rho_1,\beta)$-minimizer of the perimeter} if
	\[
	P(F) \leq P(G)+ \omega_0 r^{2+\beta} \text{ for every }G \Delta F \subset B_r(x), \,r \leq \rho_1,\, x \in \R^3. 
	\]
	 Let $F$ be a $(\Lambda,\alpha,\rho_0)$-minimizer of the perimeter. Then it is easy to check that $F$ is an $(\omega_0,\rho_1,\beta)$-minimizer of the perimeter with $ \omega_0= \Lambda |B_1|^{1-\alpha}$, $\beta= 1-3\alpha $, $\rho_1=\rho_0$.

	We now recall some properties of almost minimizers of the perimeter, see \cite[Subsection 2.5]{CFJKsd}. We begin with the following lemma, whose proof can be found in \cite[Lemma 4.1]{AFM}.
	\begin{lemma}\label{lem:UBC-lambda-min}
		Let $E \subset \R^3$ be a bounded set satisfying the \textsc{UBC} with radius $r_0$. Then, for every set of finite perimeter $G \subset \R^3$, we have
		\[
		P(E) \leq P(G)+ \Lambda |E \Delta G|,
		\]
		where $\Lambda= \frac{C}{r_0}$ for a universal constant $C>0$. In particular, $P(E) \leq \Lambda |E|$.
	\end{lemma}
	Let $E \Subset \R^3 $ be a set satisfying the \textsc{UBC} with radius $r_0$. For every $s \in (-\frac{r_0}{2},\frac{r_0}{2})$ we set
	\begin{equation}\label{eq:minkowski_sum}
		E_s:= \{ x \in \R^3 : d_E(x)<s \}.
	\end{equation}
	The set $E_s$ satisfies the \textsc{UBC} with radius $r_0/2$. Therefore, by Lemma~\ref{lem:UBC-lambda-min}, for every set of finite perimeter $G \subset \R^3$ and every $s \in (-\frac{r_0}{2},\frac{r_0}{2})$ we have
	\begin{equation}\label{eq:minkowski_ineq}
		P(G \cap E_s) \leq P(G)+ \Lambda |G \setminus E_s| \qquad \text{and} \qquad P(G \cup E_s) \leq P(G)+ \Lambda |E_s \setminus G|,
	\end{equation}
	where $\Lambda=\Lambda(r_0)>0$. In the next lemma we show that the boundary of an almost minimizer of the perimeter which is close to a sufficiently regular set is a normal graph over the boundary of the latter; see \cite[Lemma 2.8]{CFJKsd} and \cite[Lemma 4.3]{Kub2026} for the proof.
	\begin{lemma}\label{lem:omega-mini}
		Let $\beta \in (0,1)$ and let $E \subset B_{R_0}$ be a uniformly $C^{2,\beta}$-regular set with constants $r_0, C_0$. Let $F \subset \R^3$ be a $(\Lambda,\alpha,+\infty)$-minimizer of the perimeter, for some $\Lambda>0$ and $\alpha \in [0,\frac13)$. Then, for every $\gamma <\min\{ \beta, \frac12- \frac{3\alpha}{2}\}$, there exists $\delta_0 \in (0, \frac{r_0}{2})$, depending on $R_0,r_0,C_0,\Lambda,\alpha$ and $\gamma$, such that, if
		\[
		F \Delta E \subset \mathcal{I}_{\delta_0}(\pa E),
		\]
		then $\pa F$ is a normal graph over $\pa E$ with height function $\psi \in C^{1,\gamma}(\pa E)$. Moreover, for every $\varepsilon>0$ there exists $\delta_0=\delta_0(\varepsilon)$ such that $\| \psi \|_{C^{1,\gamma}(\pa E)} \leq \varepsilon$.
	\end{lemma}
	We now recall the notion of \emph{constrained $(\Lambda,\alpha)$-minimizer of the perimeter}, introduced in \cite[Definition 2.9]{CFJKsd}.
	\begin{definition}\label{def:constr-lambda-mini}
		Let $E \subset \R^3$ be a bounded set and let $\delta>0$, $\Lambda > 0$ and $\alpha \in [0,1/3)$. A set of finite perimeter $F\subset \R^3$ is called a \emph{constrained $(\Lambda,\alpha)$-minimizer of the perimeter} (with respect to $E$ and $\delta$) if
		\[
		P(F) \leq P(G) + \Lambda |F\Delta G|^{1-\alpha}
		\]
		for every set of finite perimeter $G \subset \R^3$ satisfying $G \Delta F \subset {\rm cl} \big( \mathcal{I}_{\delta}(\pa E) \big) $ and $|G|=|F|$.
	\end{definition}
	The next lemma shows that, if $F$ has the same volume as a set $E$ satisfying the \textsc{UBC} and is sufficiently close to it, then the constraint in Definition~\ref{def:constr-lambda-mini} can be removed; for the proof we refer to \cite[Lemma 2.10]{CFJKsd}.
	\begin{lemma}\label{lem:constraint-omega-mini}
		Let $E \subset B_{R_0} \subset \R^3$ be a set satisfying the \textsc{UBC} with radius $r_0$, let $\delta \in (0,\frac{r_0}{4})$, and let $F \subset \R^3$ be a constrained $(\Lambda,\alpha)$-minimizer of the perimeter in the sense of Definition~\ref{def:constr-lambda-mini}, with $|F|=|E|$ and
		\[
		F \Delta E \subset {\rm cl} \big( \mathcal{I}_{\delta}(\pa E) \big).
		\]
		Then $F$ is a $(\Lambda_1,\alpha,+\infty)$-minimizer of the perimeter in the sense of Definition~\ref{def:lambda-mini}, for some constant $\Lambda_1>0$ depending only on $\Lambda$, $r_0$ and $R_0$.
	\end{lemma}
	\subsection{Distances and pseudo-pseudo-distances between sets} 
	
	Given two Borel measurable sets $E, F \subset \R^3$ with finite first moment, i.e., $\int_{E\cup F}|x|\,dx<+\infty$, we define the Monge--Kantorovich extended metric between $E $ and $F $ by
	\begin{equation}\label{distanza_MK}
		d_{MK}(E,F):= \sup_{ \mathrm{Lip}(f) \leq 1 } \int_{\R^3} f(x) \big( \chi_E(x)-\chi_F(x) \big) \, dx.
	\end{equation}
	Observe that if $ \vert E \vert \neq  \vert F \vert $, then $ d_{MK}(E,F)= + \infty$, while if $|E|=|F|$, by the Kantorovich--Rubinstein duality, $d_{MK}(E,F)$ coincides with the $1$-Wasserstein distance between the measures $\chi_E\,dx$ and $\chi_F\,dx$. In the next lemma we recall an interpolation inequality between the extended metric $d_{MK}$, the $L^1$-distance and the perimeter defined in \eqref{Def_P(E)}. Its proof can be found in \cite[Section~5, Lemma~2 and Corollary~1]{ChambolleLaux2021}.
	\begin{lemma}\label{lem:interpolation_MK}
		There exists a constant $C>0$ such that, for all sets $E, F \subset \R^3$ of finite perimeter contained in some ball $B_R$, $R>0$, and such that $ | E| = |F|< + \infty$ and $ \int_{E \cup F} \vert x \vert \, d x < + \infty$, we have
		\begin{equation}\label{25082026thesis1}
			| E \Delta F | \leq C \big({d_{MK}(E,F)}\big)^{1/2} (P(E)+P(F))^{1/2}.
		\end{equation}
	\end{lemma}
	We recall the definition of the one-half squared pseudo-pseudo-$L^{2}$ distance introduced in~\cite{AlmTayWang1993,LuckSturz1995}.
	\begin{definition}\label{def:L^2-distanza}
		Let $E, F \subset \R^3$ be Borel measurable sets. We define the one-half squared pseudo-$L^{2}$ distance between $E$ and $F$ by
		\begin{equation}
			\frac{1}{2} d_{L^2}(F,E)^2 := \int_{F \Delta E} \mathrm{dist}_{\pa E}(x)\, dx.
		\end{equation}
	\end{definition}
	Observe that $\frac{1}{2} d_{L^{2}}(F,E)^2$ is not symmetric, since it is defined through the distance function from $\pa E$; therefore, it is not induced by a metric.
	If $E$ is a $W^{2,p}$-regular set such that $\| H_E \|_{L^\infty(\pa E)} < +\infty$, then $\frac{1}{2} d_{L^{2}}(F,E)^2$ can be computed explicitly, as shown in the following lemma.
	\begin{lemma}\label{0210Lemmaccio}
		Let $E \Subset \R^3$ be a $W^{2,p}$-regular set, for some $p>2$, such that $\| H_E \|_{L^\infty(\pa E)} < +\infty$, and let $F \subset \R^3$ be a Borel set. Then
		\begin{equation}\label{26082026form1}
			\frac{1}{2}d_{L^2}(F,E)^2= \int_{\pa E} \int_{\mathcal{N}_x(E)} \vert t \vert \chi_{F \Delta E}(x+ t \nu_{E}(x)) \big(  1+ t H_E(x) + t^2 K_E(x) \big) \, dt d \mathcal{H}^2_x,
		\end{equation}
		where $ \mathcal{N}_x(E) $ is defined in \eqref{Set_N_E_x}.
		Moreover, if $E$ is a $C^2$-regular set satisfying the \textsc{UBC} with radius $r_0$ and $\pa F$ is a normal graph over $\pa E$ with height function $\psi \in C^0(\pa E)$, then
		\begin{equation}
			\frac{1}{2}d_{L^2}(F,E)^2= \int_{\pa E} \frac{1}{2}  \psi^2 + \frac{1}{3}  \psi^3 H_E + \frac{1}{4} \psi^4 K_E \, d \mathcal{H}^2.
		\end{equation}
	\end{lemma}
\begin{proof}
		We start by proving \eqref{26082026form1}. By Lemma~\ref{12_11_lemma1} (see formulas \eqref{fedeli_alla_linea_la_linea_non_c} and \eqref{12_11_form1}), the function
		\begin{equation}
			x \in \pa E \mapsto \int_{\mathcal{N}_x(E)} \vert t \vert \chi_{F \Delta E}(x+ t \nu_{E}(x)) \big(  1+ t H_E(x) + t^2 K_E(x) \big) \, dt \in [0,+\infty]
		\end{equation}
	is $\mathcal{H}^2$-measurable, and \eqref{26082026form1} follows by integrating the above function over $\pa E$.
		
		Now, if $\pa F$ is a normal graph over $\pa E$ with height function $\psi \in C^0(\pa E)$, then \eqref{26082026form1} becomes
		\begin{equation}
			\begin{split}
				\frac{1}{2}d_{L^2}(F,E)^2&=\int_{ \pa E} \int_{\mathcal{N}_x(E)} \vert t \vert \chi_{F \Delta E}(x+t \nu_E(x)) \big( 1+ t H_E(x)+t^2 K_E(x)  \big) \, dt d\mathcal{H}^2_x \\
				&=   \int_{\pa E} \int_{-r_0}^{r_0} \vert t \vert \chi_{F \Delta E}(x+t \nu_E(x)) \big( 1+ t H_E(x)+t^2 K_E(x)  \big) \, dt d\mathcal{H}^2_x \\
				&= \int_{\pa E} \int_{0}^{ \psi(x)}  t   \big(  1+ t H_E(x) + t^2 K_E(x) \big) \, dt d \mathcal{H}^2_x=\int_{\pa E} \frac{1}{2}  \psi^2 + \frac{1}{3}  \psi^3 H_E + \frac{1}{4} \psi^4 K_E \, d \mathcal{H}^2,
			\end{split}
		\end{equation}
		where in the second equality we have used that $ t \in \mathcal{N}_x(E)$ and $ x+t \nu_E(x) \in F \Delta E $ if and only if $ t \in (-r_0,r_0)$ and $ x+t \nu_E(x) \in F \Delta E $.
	\end{proof}
	We now recall the definition of the pseudo-$H^{-1}$ distance introduced in~\cite{CaTa}.
	\begin{definition}[Pseudo-pseudo-$H^{-1}$ metric]\label{def:pseudo_H-1}
		Let $ E \subset \R^3$ be a bounded set of finite perimeter and let $ F \subset \R^3$ be a bounded Borel set. We define the function $d_{H^{-1}}(F,E)$ as
		\begin{equation}\label{distaHakkamenouno}
			d_{H^{-1}}(F,E):= \sup_{ \| \nabla_{\pa E} f \|_{L^2(\pa^* E)} \leq 1} \int_{\R^3} f \circ \pi_{\pa E}(x) (\chi_F(x)-\chi_E(x))\, dx.
		\end{equation}
	Here $\pi_{\pa E}$ is the function defined in \eqref{11102026mattina1}.
	\end{definition}
We observe that, in the above definition, the supremum in \eqref{distaHakkamenouno} is taken over all functions $f \in L^1_{\mathcal{H}^2 \mrestr \pa^* E}(\R^3)$ admitting a tangential gradient $\nabla_{\pa E} f$ in the sense of distributions, namely such that, for every $X \in C^\infty_c(\R^3, \R^3)$ such that $ X(x)\cdot \nu_E(x)=0 $ for a.e. $x \in \pa^* E$,
$$   \int_{\pa^* E} X \cdot \nabla_{\pa E} f \, d \mathcal{H}^2= - \int_{\pa^* E} f \div_{\pa E} X \, d \mathcal{H}^2.$$
If $\pa E$ is connect $C^1$-regular and $|F |=|E|$, then the supremum in \eqref{distaHakkamenouno} can be equivalently taken over the homogeneous Sobolev space $\dot{H}^1(\pa E)$.

Moreover, we note that $d_{H^{-1}}$ is not symmetric, since it is constructed by means of the projection onto $\pa E$; therefore, it does not define a metric.

	In the next example we show that the assumption that $F$ is bounded cannot be removed in Definition~\ref{def:pseudo_H-1}, not even among sets of finite perimeter: if $F$ is unbounded, the integral in \eqref{distaHakkamenouno} may fail to be well defined.
	\begin{example}\label{ex:F_unbounded}
		Let $E=B_1 \subset \R^3$. There exist an unbounded set of finite perimeter $F \subset \R^3$ with $|F|=|E|$ and a function $f \in H^1(\pa B_1)$ with $\|\nabla_{\pa B_1} f\|_{L^2(\pa B_1)} = 1$ such that
		\begin{equation}\label{ex_ill_defined}
			\int_{\R^3} \Big( f \circ \pi_{\pa E}(x) \big(\chi_F(x)-\chi_E(x)\big) \Big)^+ dx = \int_{\R^3} \Big( f \circ \pi_{\pa E}(x) \big(\chi_F(x)-\chi_E(x)\big) \Big)^- dx = +\infty .
		\end{equation}
		In particular, the integral in \eqref{distaHakkamenouno} is not well defined.
	\end{example}
	\begin{proof}[Proof of Example~\ref{ex:F_unbounded}]
		We divide the proof into several steps. Recall that, since $E=B_1$, we have $\pa E= \pa B_1$, $\nu_E(x)=x$ and $\pi_{\pa E}(x)= x/|x|$ for every $x \neq 0$. We set $\zeta(3):= \sum_{k=1}^{\infty} k^{-3} \in (1,2)$.
		
		Step 1: For every $k \geq 1$, let $\theta_k \in \pa B_1$ be the point on the equator with longitude $4\cdot 2^{-k}$, let $\rho_k(\theta)$ denote the geodesic distance on $\pa B_1$ between $\theta$ and $\theta_k$, and set
		\[
		\sigma_k:=2^{-k}, \qquad D_k:= \{\theta \in \pa B_1: \rho_k(\theta) \leq \sigma_k\}.
		\]
		Moreover, we define
		\begin{equation}\label{ex_param}
			r_k:= \frac{1}{2k}, \qquad \Lambda_k:= k^8, \qquad \tau_k:= \sigma_k e^{-\Lambda_k}= 2^{-k} e^{-k^8}, \qquad X_k:= \frac{\pi}{2} \frac{r_k}{\tau_k}= \frac{\pi}{4k}\, 2^k e^{k^8},
		\end{equation}
		and $\widetilde{B}_k:= B_{r_k}(X_k \theta_k)$. We now verify the following properties.
		\begin{itemize}
			\item \textit{The caps $D_k$ are pairwise disjoint.} Since all the longitudes $4 \cdot 2^{-k}$ belong to $(0,2]$ and $2<\pi$, for $j<k$ the geodesic distance between $\theta_j$ and $\theta_k$ is
			\[
			4(2^{-j}-2^{-k}) \geq 4(2^{-j}-2^{-j-1}) = 2\cdot 2^{-j} > 2^{-j}+2^{-k} = \sigma_j + \sigma_k ,
			\]
			so that $D_j \cap D_k = \emptyset$.
			\item \textit{$\widetilde{B}_k \cap B_1 = \emptyset$.} The sequence $(X_k)_k$ is increasing, since $X_{k+1}/X_k = \frac{2k}{k+1} e^{(k+1)^8-k^8} > 1$. Hence
			\[
			X_k - r_k \geq X_1 - r_1 = \frac{\pi e}{2} - \frac{1}{2} = \frac{\pi e -1}{2} > 1 .
			\]
			\item \textit{Projection of the balls.} If $y \in \widetilde{B}_k$, the angle between $y$ and $\theta_k$ is at most $\arcsin(r_k/X_k) \leq \frac{\pi}{2}\frac{r_k}{X_k} = \tau_k$. Hence
			\begin{equation}\label{ex_proj_balls}
				\pi_{\pa E}(\widetilde{B}_k) \subset \{\rho_k < \tau_k\} \subset D_k .
			\end{equation}
			In particular, the balls $\widetilde{B}_k$ lie in pairwise disjoint cones, and therefore they are pairwise disjoint.
		\end{itemize}
		
		Step 2: \textit{Construction of $F$.} We have
		\[
		\sum_{k=1}^\infty |\widetilde{B}_k| = \frac{4\pi}{3} \sum_{k=1}^\infty \frac{1}{8k^3} = \frac{\pi}{6}\, \zeta(3).
		\]
		Let $\delta:= \frac{1}{2}\zeta(3)^{1/3} \in (0,1)$, so that $|B_\delta|= \frac{4\pi}{3}\frac{\zeta(3)}{8} = \sum_{k} |\widetilde{B}_k|$. We define
		\[
		F:= (B_1 \setminus B_\delta) \cup \bigcup_{k = 1}^\infty \widetilde{B}_k .
		\]
		Then $F$ is an unbounded Borel set, $|F|=|E|$, $|F \Delta E| = 2 \sum_k |\widetilde{B}_k| = \frac{\pi}{3}\zeta(3) < + \infty$ and
		\[
		P(F) \leq 4\pi + 4 \pi \delta^2 + 4 \pi \sum_{k = 1}^\infty \frac{1}{4k^2} = 4\pi + \pi\, \zeta(3)^{2/3} + \frac{\pi^3}{6} < +\infty .
		\]
		
		Step 3: \textit{Construction of the function $f$.} For every $k \geq 1$ we set $M_k:= k^3$, so that $M_k^2 = \Lambda_k/k^2$, and
		\[
		f_k(\theta):= M_k \min \Big\{1, \frac{\log(\sigma_k/ \rho_k(\theta))}{\Lambda_k} \Big\}^+ , \qquad \tilde f:= \sum_{k = 1}^\infty (-1)^k f_k .
		\]
		The function $f_k$ is Lipschitz, nonnegative, supported in $D_k$, and $f_k = M_k$ on $\{\rho_k \leq \tau_k\}$. Moreover, $|\nabla_{\pa B_1} f_k| = \frac{M_k}{\rho_k \Lambda_k}$ on $\{\tau_k < \rho_k < \sigma_k\}$ and $\nabla_{\pa B_1} f_k=0$ elsewhere. Now, we estimate the following quantities:
		\begin{itemize}
			\item $\|\nabla_{\pa B_1} f_k\|_{L^2(\pa B_1)}$: using geodesic polar coordinates around $\theta_k$, with area element $\sin \rho \, d\rho \, d\phi$, and $\sin \rho \leq \rho$, we get
			\[
			\int_{\pa B_1} |\nabla_{\pa B_1} f_k|^2 \, d\mathcal{H}^2 \leq 2\pi \int_{\tau_k}^{\sigma_k} \frac{M_k^2}{\rho\, \Lambda_k^2}\, d\rho = \frac{2\pi M_k^2}{\Lambda_k} = \frac{2\pi}{k^2}.
			\]
			\item $\|f_k\|_{L^2(\pa B_1)}$: since $0 \leq f_k \leq M_k$ and $\mathcal{H}^2(D_k) \leq \pi \sigma_k^2$, we get
			\[
			\int_{\pa B_1} f_k^2 \, d\mathcal{H}^2 \leq \pi M_k^2 \sigma_k^2 = \pi k^6 4^{-k}.
			\]
		\end{itemize}
		Since the functions $f_k$ have pairwise disjoint supports, the series defining $\tilde f$ converges in $H^1(\pa B_1)$, the function $\tilde f \in H^1(\pa B_1)$ is unbounded both from above and from below, and
		\[
		0 < \|\nabla_{\pa B_1} \tilde f\|^2_{L^2(\pa B_1)} \leq 2\pi \sum_{k=1}^\infty \frac{1}{k^2} = \frac{\pi^3}{3}.
		\]
		We set $\lambda:= \|\nabla_{\pa B_1} \tilde f\|_{L^2(\pa B_1)}^{-1} \geq (3/\pi^3)^{1/2}$ and $f:= \lambda \tilde f$, so that $\|\nabla_{\pa B_1} f\|_{L^2(\pa B_1)} = 1$ and $f$ is admissible in \eqref{distaHakkamenouno}.
		
		Step 4: \textit{Proof of \eqref{ex_ill_defined}.} By \eqref{ex_proj_balls} and since the caps $D_k$ are pairwise disjoint, for every $k \geq 1$ we have
		\[
		f \circ \pi_{\pa E} = (-1)^k \lambda M_k = (-1)^k \lambda k^3 \quad \text{and} \quad \chi_F - \chi_E = 1 \qquad \text{on } \widetilde{B}_k .
		\]
		Since $M_k |\widetilde{B}_k| = k^3 \cdot \frac{4\pi}{3} \frac{1}{8k^3} = \frac{\pi}{6}$, we obtain
		\[
		\int_{\R^3} \Big( f \circ \pi_{\pa E} \, (\chi_F-\chi_E) \Big)^+ dx \geq \sum_{k =1}^\infty \lambda M_{2k} |\widetilde{B}_{2k}| = \sum_{k =1}^\infty \frac{\pi}{6}\lambda = + \infty,
		\]
		and, in the same way,
		\[
		\int_{\R^3} \Big( f \circ \pi_{\pa E} \, (\chi_F-\chi_E) \Big)^- dx \geq \sum_{k=1 }^\infty \lambda M_{2k+1} |\widetilde{B}_{2k+1}| = \sum_{k =1}^\infty \frac{\pi}{6}\lambda = + \infty .
		\]
		This proves \eqref{ex_ill_defined}. Note that the same conclusion holds if $f$ is replaced by $f-c$ for any $c \in \R$, since $c\,(\chi_F-\chi_E) \in L^1(\R^3)$; in particular, it holds for the function with zero mean $f - \frac{1}{4\pi}\int_{\pa B_1} f \, d\mathcal{H}^2 \in \dot{H}^1(\pa B_1)$. Note also that the contribution of $B_\delta$ is finite, since in polar coordinates $\int_{B_\delta} |f\circ\pi_{\pa E}| \, dx = \frac{\delta^3}{3} \|f\|_{L^1(\pa B_1)} = \frac{\zeta(3)}{24} \|f\|_{L^1(\pa B_1)}$.
	\end{proof}

	In the next lemma we compute $d_{H^{-1}}(F,E)$ explicitly in the case where $E$ is a bounded $W^{2,p}$-regular set with bounded mean curvature and $F$ is a bounded Borel set.
\begin{lemma}\label{1610erto_muro}
	Let $E \Subset \R^3$ be a $W^{2,p}$-regular set, for some $p>2$, with connected boundary and such that $ \|H_E \|_{L^\infty(\pa E)}< + \infty$, and let $F \subset \R^3$ be a bounded Borel set. Then
	\begin{equation}\label{the_King_is_gone}
		d_{H^{-1}}(F,E)=  \sup_{ \| \nabla_{\pa E} f \|_{L^2(\pa E)} \leq 1}  \int_{\pa E} f(x) \int_{\mathcal{N}_x(E)} \big( \chi_F-\chi_E\big)(x+ t \nu_{E}(x)) \big(  1+ t H_E(x) + t^2 K_E(x) \big) \, dt d \mathcal{H}^2_x,
	\end{equation}
	where $ \mathcal{N}_x(E) $ is defined in \eqref{Set_N_E_x}.
	We set
	\begin{equation}\label{funz_xi_F_E}
		\xi_{F,E}(x):= \int_{\mathcal{N}_x(E)} \big(\chi_{F}-\chi_E \big)(x+ t \nu_E(x))\big(  1+ t H_E(x) + t^2 K_E(x) \big) \, dt.
	\end{equation}
	 Moreover, $ d_{H^{-1}}(F,E) < + \infty$ if and only if $ \vert F \vert= \vert E \vert$. In this case, the supremum in \eqref{the_King_is_gone} is attained by the function $f= v_{F,E}/ \|\nabla_{\pa E} v_{F,E} \|_{L^2(\pa E)}$, where $v_{F,E}$ is the unique solution of the problem
\begin{equation}\label{eqv}
	\left\{
	\begin{aligned}
		& -\Delta_{\pa E} v_{F,E}= \xi_{F,E} & \text{ on } \pa E , \\
		& \int_{\pa E} v_{F,E} \, d \mathcal{H}^2=0.
	\end{aligned}
	\right.
\end{equation} 	
\end{lemma}	
\begin{proof}
We assume that $E,F \Subset B_R$ for some $R>0$ large enough. We start by observing that, thanks to the regularity assumptions on $E$, every function $f$ admissible in \eqref{distaHakkamenouno} belongs, up to an additive constant, to the homogeneous Sobolev space $\dot{H}^1(\pa E)$ defined in \eqref{12102026Ecce_bombo}. Namely, there exist $ \tilde{f} \in \dot{H}^1(\pa E)$ and $c \in \R$ such that $f= \tilde{f}+c$. Therefore, we get
	\begin{equation}
		\int_{\R^3} f \circ \pi_{\pa E}(x) (\chi_F(x)-\chi_E(x))\, dx = \int_{\R^3} \tilde f \circ \pi_{\pa E}(x) (\chi_F(x)-\chi_E(x))\, dx+ c \big( \vert F \vert - \vert E \vert \big).
	\end{equation}
In order to give a meaning to the above formula, it suffices to prove that
\begin{equation}
	\int_{F \Delta E}\vert  \tilde f \circ \pi_{\pa E}(x)\vert  \, dx < + \infty.
\end{equation}
Indeed, using the coarea formula (see \cite[Theorem 2.93 and Remark 2.94]{AmbFuscPall}) and arguing as in \eqref{12_Cicerenella_1}, we obtain
\begin{equation}\label{20102026_Form1}
	\begin{split}
	\int_{F \Delta E}\vert  \tilde f \circ \pi_{\pa E}(x)\vert  \, dx &= \int_{\pa E} \vert \tilde{f}(x) \vert \int_{\mathcal{N}_x(E)} \chi_{F \Delta E}(x+t \nu_E(x)) \big(   1+ t H_E(x)+ t^2 K_E(x)\big) \, dt\, d \mathcal{H}^2_x\\
	& \leq C(R, \| H_E\|_{L^\infty(\pa E)})\, \| \tilde{f} \|_{H^1(\pa E)} ,
	\end{split}
\end{equation}
where we have used that $F, E \Subset B_R$ combined with the arithmetic-geometric mean inequality
\begin{equation}\label{stimazzaaaaaaa}
	0 \leq 1+ t H_E+ t^2 K_E= (1+ t \kappa_1)(1+t \kappa_2) \leq \bigg( 1+t\frac{H_E}{2} \bigg)^2  \leq C(R, \| H_E\|_{L^\infty(\pa E))}).
\end{equation}
 Therefore, the integral in \eqref{distaHakkamenouno} is well defined. Moreover, by Lemma~\ref{12_11_lemma1}, we obtain formula \eqref{the_King_is_gone}. Now, following the argument of \cite[Lemma 2.4]{CFJKsd}, we obtain that $d_{H^{-1}}(F,E) < + \infty $ if and only if $ \vert E \vert= \vert F \vert$.

Assume now that $\xi_{F,E}$ is not identically zero. Under our assumptions, it is easy to check that $\xi_{F,E} \in L^1(\pa E) \cap L^\infty(\pa E)$, where $\xi_{F,E}$ is defined in \eqref{funz_xi_F_E}. Finally, solving problem \eqref{eqv} and using formula \eqref{the_King_is_gone}, we immediately obtain that the supremum is attained by $f= v_{F,E}/ \| \nabla_{\pa E} v_{F,E} \|_{L^2(\pa E)}$.
\end{proof}
We observe that an easy consequence of the above lemma combined with \eqref{Norma_hakkamenouno} is that 
\begin{equation}\label{d_H-1_norma_duale}
	d_{H^{-1}}(F,E)= \| \xi_{F,E} \|_{H^{-1}(\pa E)}.
\end{equation}
\begin{lemma}\label{20_10_26_Lemma_rosso}
	Let $E \Subset \R^3$ be a $W^{2,p}$-regular set, for some $p>2$, with connected boundary and such that $\| H_E \|_{L^\infty(\pa E)}< +\infty$. Let $R>0$, let $F \subset \R^3$ be a Borel set and let $\{F_n\}_{n \in \N}$ be a sequence of Borel sets such that $F_n \subset B_R$ for every $n \in \N$ and $\vert F_n \Delta F \vert \to 0$ as $n \to + \infty$. Then
	\begin{equation}
		d_{H^{-1}}(F,E) \leq \liminf_{n \to +\infty} d_{H^{-1}}(F_n,E).
	\end{equation}
\end{lemma}
\begin{proof}
Without loss of generality, we may also assume that $E \subset B_R$. Since $d_{H^{-1}}(\cdot,E)$ is defined in \eqref{distaHakkamenouno} as a supremum, it is enough to prove that, for every admissible function $f$ in \eqref{distaHakkamenouno},
\begin{equation}\label{20102026_Form2}
	\lim_{n \to + \infty} \int_{\R^3} f (\pi_{\pa E}(x))\big(\chi_{F_n}(x)-\chi_E(x)   \big)\, dx = \int_{\R^3} f (\pi_{\pa E}(x))\big(\chi_{F}(x)-\chi_E(x)   \big)\, dx .
\end{equation}
 As in the proof of Lemma~\ref{1610erto_muro}, every admissible $f$ belongs to $H^1(\pa E)$. Let $q>2$. By H\"older's inequality we get
\begin{equation}
	\begin{split}
		\bigg| \int_{\R^3} & f (\pi_{\pa E}(x))\big(\chi_{F_n}(x)-\chi_E(x)   \big)\, dx - \int_{\R^3} f (\pi_{\pa E}(x))\big(\chi_{F}(x)-\chi_E(x)   \big)\, dx \bigg| \\ & \leq
		\| f\circ \pi_{\pa E} \|_{L^q(B_R)}\, \vert F_n \Delta F \vert^{1-\frac{1}{q}} \leq  C(R, \| H_E\|_{L^\infty(\pa E)},q)\, \| f \|_{L^q(\pa E)}\, | F_n \Delta F|^{1-\frac{1}{q}} \\
		&\leq C(R, \| H_E\|_{L^\infty(\pa E)},q)\, \| f \|_{H^1(\pa E)}\, | F_n \Delta F|^{1-\frac{1}{q}},
	\end{split}
\end{equation}
where in the second inequality we have argued as in \eqref{20102026_Form1}, see also \eqref{stimazzaaaaaaa}, and in the last one we have used the Sobolev embedding theorem. Letting $n \to + \infty$, we obtain \eqref{20102026_Form2}.
\end{proof}
In the next lemma we prove an interpolation-type inequality between the distance $d_{MK}$ defined in \eqref{distanza_MK} and the two pseudo-distances $d_{L^2}$ and $d_{H^{-1}}$ introduced in Definitions~\ref{def:L^2-distanza} and~\ref{def:pseudo_H-1}.
\begin{lemma} \label{lem-crucial}
	Let $K>0$ and let $E \Subset \R^3$ be a $W^{2,p}$-regular set, for some $p>2$, such that $\| H_E \|_{L^\infty(\pa E)}< + \infty$. Let $F \Subset \R^3$ be a set of finite perimeter. Assume moreover that $\vert E \vert= \vert F \vert $ and $P(E), P(F)  \leq K$. Then there exists a constant $C= C(K)$ such that
	\begin{equation}\label{interpol_d_MK_hakka_L2}
		d_{MK} (F,E) \leq \frac{1}{2}d_{L^2}^2(F,E)+ C(K) d_{H^{-1}}(F,E).
	\end{equation} 
\end{lemma}
\begin{proof}
	Let $f:\R^3 \to \R$ be such that $\mathrm{Lip}(f) \leq 1$. Then we have
	\begin{equation}\label{14_10_slablig_1}
		\begin{split}
		\int_{\R^3} f \big(   \chi_F-\chi_E \big) \, dx &= \int_{\R^3} \big( f(x) -f(\pi_{\pa E}(x)) \big)\big(   \chi_F(x)-\chi_E(x) \big) \, dx+ \int_{\R^3 } f(\pi_{\pa E}) \big(   \chi_F-\chi_E \big) \, dx \\
		& \leq \int_{F \Delta E} \vert x-\pi_{\pa E}(x)\vert \, d x+ C(K) d_{H^{-1}}(F,E)\\
		& \leq \int_{F \Delta E} d_{\pa E}(x)\, d x+ C(K) d_{H^{-1}}(F,E)
		\end{split}
	\end{equation}
where in the first inequality we have used that $\mathrm{Lip}(f)\leq 1$ and that $ \| \nabla_{\pa E} f \|_{L^2(\pa E)} \leq \sqrt{K}$, combined with \eqref{distaHakkamenouno}, and in the last inequality we have used \eqref{11102026mattina1}. Finally, \eqref{interpol_d_MK_hakka_L2} follows from Definition~\ref{def:L^2-distanza} and \eqref{14_10_slablig_1}, by taking the supremum over all $f$ with $\mathrm{Lip}(f) \leq 1$.
\end{proof}
\subsection{Minimizing movement scheme and flat solutions}
\label{subsec:flatsol}
Fix a time discretization step $h>0$ and let $E \Subset \R^3 $ be a set of finite perimeter.
For every Borel set $F \Subset \R^3$ we define the functional
\begin{equation}\label{energia}
	\mathcal{F}_h(F,E):= P(F)+ \frac{1}{2h}d_{H^{-1}}^2(F,E)+ \frac{1}{4h}d^4_{L^2}(F,E).
\end{equation}
\begin{definition}[Flat flow] \label{12092023def1}
	Let $ h>0$. Given a $W^{2,p}$-regular set $E_0 \Subset \R^3$, for some $p>2$, such that $\| H_{E_0}\|_{L^\infty(\pa E_0)}< +\infty$, we define $\{ E_{hk}^{h}\}_{k \in \mathbb{N}}$ iteratively by setting $E_0^{h}:=E_0$ and, for $k\geq 1$,
	$$   E_{ hk}^{h} \in \arg \min \left\{\mathcal{F}_{h}(F, E_{h(k-1)}^{h}) :  F \Subset \R^3 \right\} .$$
If the above minimizers exist, we set $E_{t}^{h}:= E_{hk }^{h}$ for every $t \in [k h,\, (k+1)h)$.
	The family $\{E_t^{h}\}_{t \geq 0}$ is called a \emph{discrete flat flow} with initial datum $E_0$ and time step $h$.

	We call a family of sets $\{E_t\}_{t \geq 0}$ a \emph{flat flow solution of surface diffusion} with initial datum $E_0$ if $ P(E_t) < +\infty$ for every $t \geq 0$ and, for some sequence $h_n \to 0$,
	\begin{equation}
		\lim_{n \rightarrow + \infty} \vert E^{h_n }_t \Delta E_t \vert =0 \text{ locally uniformly in $t$}.
	\end{equation}
\end{definition}
\section{Existence of flat flows}
In this section we prove the existence of a flat flow for surface diffusion, in the sense of Definition~\ref{12092023def1}. Our first result is the existence of minimizers for the problem
\begin{equation}\label{forse_la_bruma}
	\min \left\{ \mathcal{F}_h(F,E): F \Subset \R^3    \right\} ,
\end{equation}
where $E \Subset \R^3$ is a $W^{2,p}$-regular set, for some $p>2$, such that $\| H_E \|_{L^\infty(\pa E)}< + \infty$. 

We now state and prove a technical lemma, which will be used later; its proof is a variant of that of \cite[Lemma 29.12]{Maggibook}.
In the next lemma, we denote by $c_3$ the constant in the isoperimetric inequality $c_3\vert E \vert^{2/3} \leq  P(E)$ in $\R^3$. \begin{lemma}\label{lemma_troncamento}
	Let $F \subset \R^3$ be a set of finite perimeter with $|F|<+\infty$, and let $G \subset \R^3$ be a nonempty bounded set. For every $r>0$ we set $G_r:= \mathcal{I}_r(G)$, see \eqref{def_neighbourhood}. Let $R>0$ and set $\alpha:= |F \setminus G_R|$. For $r \geq R$ we consider the inequality
	\begin{equation}\label{troncamento}
		P(F \cap G_r) \leq P(F) - \frac{c_{3}}{2} |F \setminus G_r|^{2/3} .
	\end{equation}
	\begin{itemize}
		\item If $\alpha=0$, then \eqref{troncamento} holds for every $r\geq R$.
		\item If $\alpha>0$, then the set of radii $r \in [R, R+ 24 \alpha^{1/3}/c_{3}]$ for which \eqref{troncamento} holds is closed and has positive Lebesgue measure.
	\end{itemize}
\end{lemma}
\begin{proof}
	Throughout the proof we set $u:=\mathrm{dist}_G$ and, for $s>0$, $L_s:=\{y \in \R^3: u(y)=s\}$. 

	\textit{Step 1.} For $r>0$ we set $m(r):= |F \setminus G_r|$. The function $u$ is $1$-Lipschitz and $|\nabla u|=1$ a.e.\ in $\{u>0\}$. Arguing as in the proof of \cite[Lemma 29.12]{Maggibook}, by the coarea formula (see \cite[Theorem 18.1]{Maggibook}) we have, for every $0<a<b \leq +\infty$,
	\begin{equation}\label{trunc_coarea_identity}
		|F \cap \{a<u<b\}| = \int_{F \cap \{a<u<b\}} |\nabla u|\, dy = \int_a^b \mathcal{H}^2(F \cap L_s)\, ds ,
	\end{equation}
	and, applying \cite[Theorem 18.1]{Maggibook} with $E=L_s$, we get $|L_s|=\int_{L_s} |\nabla u| \, dy=0$ for every $s>0$. Therefore, by \eqref{trunc_coarea_identity}, we obtain
	\[
	m(r)= |F \cap \{u>r\}| = \int_r^{+\infty} \mathcal{H}^2(F \cap L_s)\, ds \qquad \text{for every } r>0,
	\]
	so that $m$ is nonincreasing and absolutely continuous on $[R,+\infty)$, and $m'(r)=-\mathcal{H}^2(F \cap L_r)$ for a.e.\ $r>0$.

	\textit{Step 2.} Since $u$ is Lipschitz, we can apply \cite[Exercise 18.3]{Maggibook} to the functions $-u$ and $u$, and we obtain, for a.e.\ $r>0$,
	\begin{equation}\label{trunc_slicing_identity}
		P(F \cap G_r) = P(F;G_r) + \mathcal{H}^2(F \cap L_r) \qquad \text{and} \qquad P(F \setminus G_r) = P(F;\{u>r\}) + \mathcal{H}^2(F \cap L_r).
	\end{equation}

	\textit{Step 3.} We have $P(F;L_r)=0$ for all $r>0$ up to a countable set. For every such $r$, since $\R^3$ is the disjoint union of $G_r$, $L_r$ and $\{u>r\}$, we get $P(F)=P(F;G_r)+P(F;\{u>r\})$. Combining this identity with \eqref{trunc_slicing_identity}, as in the proof of \cite[Lemma 29.12]{Maggibook}, we obtain
	\[
	P(F \cap G_r)+ P(F \setminus G_r) = P(F) + 2\mathcal{H}^2(F \cap L_r) \qquad \text{for a.e. } r>0.
	\]
	Finally, by the isoperimetric inequality \cite[Theorem 14.1]{Maggibook}, we have $P(F \setminus G_r) \geq c_3\, m(r)^{2/3}$ for every $r>0$. Therefore, recalling that $m'(r)=-\mathcal{H}^2(F \cap L_r)$ for a.e.\ $r>0$, we deduce
	\begin{equation}\label{tronc_1}
		P(F)-P(F \cap G_r) = P(F \setminus G_r) - 2 \mathcal{H}^2(F \cap L_r) \geq c_3\, m(r)^{2/3} + 2 m'(r) \qquad \text{for a.e. } r>0.
	\end{equation}

	\textit{Step 4.} If $\alpha=0$, then $m(r)=0$ for every $r \geq R$, and hence \eqref{troncamento} holds for every $r \geq R$.

	Assume now that $\alpha>0$ and set $\ell:= 12 \alpha^{1/3}/c_3$. Let $S$ be the set of $r \in [R,R+2\ell]$ for which \eqref{troncamento} holds. We first show that $S$ is closed. By the lower semicontinuity of the perimeter combined with the continuity of $m$, the function
	\[
	r \in [R,R+2\ell] \mapsto P(F \cap G_r) - P(F) + \frac{c_3}{2}\, m(r)^{2/3} \in (-\infty,+\infty]
	\]
	is lower semicontinuous, and thus its sublevel set $S$ is closed. We now argue by contradiction and assume that $|S|=0$. We distinguish two cases.

	\emph{Case 1: $m(r_0)=0$ for some $r_0 \in [R,R+\ell]$.} Then, arguing as in the case $\alpha=0$, \eqref{troncamento} holds for every $r \in [r_0,R+2\ell]$. Thus $[r_0,R+2\ell] \subset S$, and this interval has length at least $\ell>0$, a contradiction.

	\emph{Case 2: $m>0$ on $[R,R+\ell]$.} Since $|S|=0$, for a.e.\ $r \in [R,R+\ell]$ the inequality \eqref{troncamento} fails and \eqref{tronc_1} holds, so that
	\[
	c_3\, m(r)^{2/3} + 2m'(r) \leq P(F)-P(F \cap G_r) < \frac{c_3}{2}\, m(r)^{2/3}, \qquad \text{that is,} \qquad m'(r) < -\frac{c_3}{4}\, m(r)^{2/3}.
	\]
	Since $m \geq m(R+\ell)>0$ on $[R,R+\ell]$, we get
	\[
	\big(m^{1/3}\big)'(r) = \frac{m'(r)}{3\, m(r)^{2/3}} < -\frac{c_3}{12} \qquad \text{for a.e. } r \in [R,R+\ell].
	\]
	Integrating this inequality over $[R,R+\ell]$ and recalling that $m(R)=\alpha$, we obtain
	\[
	m(R+\ell)^{1/3} < \alpha^{1/3} - \frac{c_3}{12}\, \ell = 0,
	\]
	a contradiction. Therefore $|S|>0$, which concludes the proof.
\end{proof}
We now recall the volume-fixing variations theorem \cite[Theorem 29.14]{Maggibook}, stated in the particular case of a single set of finite perimeter.
\begin{theorem}\label{thm:volume_fixing}
	Let $F_0 \subset \R^3$ be a set of finite perimeter with $0<|F_0|<+\infty$. Then there exist positive constants $\eta$, $\varepsilon_1$, $\varepsilon_2$, $C_1$ and $R_*$ with the following property: for every set of finite perimeter $G \subset \R^3$ with $|G \Delta F_0|<\varepsilon_2$ there exists a function
	\[
	\Phi_G : (-\eta,\eta) \times \R^3 \to \R^3
	\]
	of class $C^1$ such that:
	\begin{itemize}
		\item[(i)] for every $s \in (-\eta,\eta)$, the map $\Phi_G(s,\cdot): \R^3 \to \R^3$ is a diffeomorphism with $\{x \in \R^3 : \Phi_G(s,x) \neq x\} \Subset B_{R_*}$;
		\item[(ii)] for every $s \in (-\eta,\eta)$,
		\begin{equation}\label{tu_eri_capace_io_no}
			\big| \Phi_G(s,G) \cap B_{R_*} \big| = |G \cap B_{R_*}| + s ;
		\end{equation}
		\item[(iii)] for every $s \in (-\eta,\eta)$ and every $\mathcal{H}^2$-rectifiable set $\Sigma \subset \R^3$,
		\begin{equation}\label{pierino_e_il_lupo}
			\big| \mathcal{H}^2(\Phi_G(s,\Sigma)) - \mathcal{H}^2(\Sigma) \big| \leq C_1\, \mathcal{H}^2(\Sigma)\, |s| ;
		\end{equation}
		\item[(iv)] there exist $M \in \{1,2\}$ and points $z_1,\dots,z_M \in \pa^* F_0$, with $|z_1-z_2|>4\varepsilon_1$ if $M=2$, such that
		\[
		\{x \in \R^3 : \Phi_G(s,x) \neq x\} \subset \bigcup_{\alpha=1}^M B(z_\alpha,\varepsilon_1) \qquad \text{for every } s \in (-\eta,\eta).
		\]
	\end{itemize}
\end{theorem}
We observe that, as a consequence of the above theorem combined with \cite[Lemma 17.9]{Maggibook}, there exists a constant $C_2=C_2(F_0)>0$ such that
\begin{equation}\label{volfix_symdiff}
	|\Phi_G(s,G) \Delta G| \leq C_2(F_0)\, |s|\, P(G) \qquad \text{for every } s \in (-\eta,\eta).
\end{equation}

Let $E \Subset \R^3$ be a $W^{2,p}$-regular set, for some $p>2$, such that $\| H_E \|_{L^\infty(\pa E)}< + \infty$. For every Borel set $A \subset \R^3$ and {$\mathcal{H}^2$-a.e.} $x \in \pa E$ we set
\begin{equation}\label{19102026form1}
\eta_A(x):= \int_{\mathcal{N}_x(E)} \chi_A(x+t\nu_E(x))\, \big(1+tH_E(x)+t^2K_E(x)\big)\, dt \in [0,+\infty].
\end{equation}
We observe that $\int_{\pa E} \eta_A \, d\mathcal{H}^2= |A|$, and that $\eta_{A \cup A'} = \eta_A + \eta_{A'}$ for every Borel set $A' \subset \R^3$ with $A \cap A' = \emptyset$. Moreover, for all Borel sets $F, F' \subset \R^3$ we have $\xi_{F,E} = \eta_{F\setminus E} - \eta_{E \setminus F}$ and $|\xi_{F,E}-\xi_{F',E}| \leq \eta_{F \Delta F'}$. Finally,
arguing as in \eqref{stimazzaaaaaaa}, we have for {$\mathcal{H}^2$-a.e.} $ x \in \pa E$ {and every} $t \in \mathcal{N}_x(E)$
\begin{equation}\label{peso_bound}
	0 \leq 1+tH_E(x)+t^2K_E(x)  \leq \Big(1+\frac{|t| \| H_E \|_{L^\infty(\pa E)}}{2}\Big)^2 .
\end{equation}
\begin{proposition}\label{prop:esistenza_minimo}
	Let $E \Subset \R^3$ be a $W^{2,p}$-regular set, for some $p>2$, such that $\| H_E \|_{L^\infty(\pa E)}< + \infty$ and $\pa E$ is connected. Then there exists a minimizer of \eqref{forse_la_bruma}.
\end{proposition}
\begin{proof}
		We divide the proof into three steps. Let $R_0>0$ be such that $E \subset B_{R_0}$. Let $\{F_n\}_{n \in \N}$ be a minimizing sequence; without loss of generality, we may assume that $\mathcal{F}_h(F_n,E) \leq P(E)+1$ for every $n$. In particular, we get
	\begin{equation}\label{esist_bounds}
		P(F_n) \leq P(E)+1, \qquad d_{H^{-1}}(F_n,E) \leq \sqrt{2}A, \qquad \int_{F_n \Delta E} \mathrm{dist}_{\pa E}(x)\, dx = \frac{1}{2}d^2_{L^2}(F_n,E) \leq A,
	\end{equation}
	where $A:= \big(h(P(E)+1)\big)^{1/2}$. Moreover, by Lemma~\ref{1610erto_muro}, we deduce that $\vert F_n \vert= \vert E \vert $ for every $n \in \N$.\\
	Step 1: \textit{Precompactness of minimizing sequences.} In this step we prove that $\{\chi_{F_n}\}_{n \in \N}$ is precompact in $L^1(\R^3)$. To this aim, we apply the Fr\'echet--Kolmogorov theorem (see \cite[Theorem 4.26 and Corollary 4.27]{Brezis}). Indeed, $ \{ \chi_{F_n}\}_{n \in \N}$ is bounded in $L^1(\R^3)$, since $ \vert F_n \vert = \vert E \vert$. Moreover, by \cite[Remark 3.25]{AmbFuscPall}, we have	\[
	\sup_{n \in \N} \int_{\R^3}|\chi_{F_n}(x+z)-\chi_{F_n}(x)|\,dx \leq (P(E)+1)\,|z| \xrightarrow[z \to 0]{} 0 .
	\]
	Finally, for every $R>R_0$ we have $F_n \setminus B_R \subset F_n \Delta E$ and $\mathrm{dist}_{\pa E} \geq R-R_0$ on $\R^3 \setminus B_R$, so that
	\begin{equation}\label{esist_tight}
			\sup_{n\in\N} |F_n \setminus B_R| \leq  \frac{1}{R-R_0} \sup_{n \in \N} \int_{F_n \Delta E} \mathrm{dist}_{\pa E}(x)\, dx \leq  \frac{A}{R-R_0} 
	\end{equation}
and, letting $R \to + \infty$ in the above formula, we obtain
\begin{equation}
	\lim_{R \to + \infty} 	\sup_{n\in\N} |F_n \setminus B_R| =0.
\end{equation}
	Thus, up to a subsequence, $\chi_{F_n} \to \chi_F$ in $L^1(\R^3)$ for some Borel set $F$ with $|F|=|E|$ and, by the lower semicontinuity of the perimeter, $P(F) \leq P(E)+1$. We cannot conclude directly that $F$ is a minimizer: indeed, $F$ may be unbounded, and in this case the quantity $d_{H^{-1}}(F,E)$ may not even be well defined (see Example~\ref{ex:F_unbounded}). For this reason, in the next step we replace $\{F_n\}_{n\in\N}$ by a minimizing sequence of uniformly bounded sets.\\
	\textit{Step 2: There exist $R_1>0$ and a minimizing sequence $\{\widehat{F}_n\}_{n \in \N}$ such that $\widehat{F}_n \subset B_{R_1}$ and $\mathcal{F}_h(\widehat F_n,E) \leq \mathcal{F}_h(F_n,E)$ for every $n$ large enough.} We apply Theorem~\ref{thm:volume_fixing} with $F_0:=F$, and we obtain constants $\eta, \varepsilon_2, C_1, C_2>0$ and $R_*>0$ depending only on $F$. We recall that \cite[Theorem 29.14]{Maggibook} provides a constant $R_*$, but the theorem remains valid if $R_*$ is replaced by any larger radius; hence we may assume $R_* \geq R_0$. Let $\alpha \in (0, \min\{\eta, \varepsilon_2/2, 1\})$ be a parameter, to be chosen later depending only on $E$, $h$ and $F$, and let $R:= R_0 + 1 + A/\alpha$. By \eqref{esist_tight}, we have $|F_n \setminus B_R| \leq \alpha$ for every $n$. For every $n$, by Lemma~\ref{lemma_troncamento} applied with $G=\{0\}$ (so that $G_r=B_r$) and since $|F_n \setminus B_R| \leq \alpha$, there exists $\rho_n \in [R, R+24\alpha^{1/3}/c_{3}]$ such that, setting $F'_n:= F_n \cap B_{\rho_n}$, $G_n:= F_n \setminus B_{\rho_n}$ and $m_n:=\vert G_n \vert \leq \alpha$, we have
	\begin{equation}\label{esist_gain}
		P(F_n') \leq P(F_n) - \frac{c_{3}}{2}\, m_n^{2/3} .
	\end{equation}
We now define $\widehat{F}_n$. If $m_n=0$, we set $\widehat{F}_n:= F_n$. Otherwise, since
$|F_n' \Delta F| \leq |F_n \Delta F| + m_n < \varepsilon_2$ for $n$ large enough and $m_n < \eta$, we can define
\[
\widehat F_n := \Phi_{F_n'}(m_n, F_n') .
\]
By Theorem~\ref{thm:volume_fixing}, in particular by (i) and \eqref{tu_eri_capace_io_no}, we obtain $|\widehat F_n|= |F_n'|+m_n=|F_n|=|E|$ and $\widehat F_n \subset B_{R_1}$, where $R_1:= \max\{ R+24\alpha^{1/3}/c_{3}, R_*\}$ does not depend on $n$.\\
\textit{Claim:} If $\alpha$ is small enough, then $\mathcal{F}_h(\widehat F_n,E) \leq \mathcal{F}_h(F_n,E)$ for every $n$ large enough.

In the following, $C$ denotes a positive constant depending only on $E$, $h$ and $F$, but not on $\alpha$ and $n$. By \eqref{pierino_e_il_lupo} (applied with $\Sigma= \pa^* F_n'$, see \cite[Proposition 17.1]{Maggibook}), \eqref{esist_gain} and \eqref{esist_bounds}, we get
\begin{equation}\label{19102026baudo}
		P(\widehat F_n) \leq (1+C_1 m_n) P(F_n') \leq P(F_n) - \frac{c_{3}}{2} m_n^{2/3} + C_1 (P(E)+1)\, m_n .
\end{equation}
We now estimate the $L^2$-term. Since $E \subset B_{R_0} \subset B_R$, we have $F_n' \Delta E \subset F_n \Delta E$; moreover, $\widehat F_n \Delta F_n' \subset B_{R_*}$ by Theorem~\ref{thm:volume_fixing}~(i). Setting $a_n:= \int_{F_n \Delta E} {\rm dist}_{\pa E}(x)\, dx \leq A$, we infer
	\[
\widehat a_n:= \int_{\widehat F_n \Delta E} \mathrm{dist}_{\pa E}\,dx \leq a_n + 2R_* |\widehat F_n \Delta F_n'| \leq a_n + b_n, \qquad b_n:= 2R_* C_2 (P(E)+1)\, m_n 
\]
where we have used that ${\rm dist}_{\pa E} (x)\leq 2 R_*$ for every $x \in B_{R_*}$, together with \eqref{volfix_symdiff} and $P(F_n') \leq P(F_n) \leq P(E)+1$. Therefore
\begin{equation}\label{19_10_2026Pippo}
\frac{1}{4h} d^4_{L^2}(\widehat F_n,E) - \frac{1}{4h} d^4_{L^2}(F_n,E) = \frac{1}{h} \big( \widehat a_n^2 - a_n^2 \big) \leq \frac{1}{h} (2A+b_n)\, b_n \leq C m_n .
\end{equation}
We now estimate the $H^{-1}$-term. Since $G_n \subset F_n \setminus E$, we have $\xi_{F_n',E} = \xi_{F_n,E} - \eta_{G_n}$, and therefore
\begin{equation}\label{12_11_prima_di_spesa}
	\xi_{\widehat F_n,E} - \xi_{F_n,E} = - \eta_{G_n} + \big( \xi_{\widehat F_n,E} - \xi_{F_n',E} \big), \qquad \big| \xi_{\widehat F_n,E} - \xi_{F_n',E} \big| \leq \eta_{\widehat F_n \Delta F_n'} ,
\end{equation}
where, for a Borel set $A$, the function $\eta_A$ is defined in \eqref{19102026form1}. Note that the left-hand side has zero average on $\pa E$, since $|\widehat F_n|=|F_n|=|E|$. We estimate the two terms on the right-hand side separately.\\
	\emph{Estimate of $\eta_{G_n}$.} For $j \geq 0$ we set $G_{n,j}:= G_n \cap \{x:2^j \leq \mathrm{dist}_{\pa E}(x) < 2^{j+1}\}$ and $m_{n,j}:= |G_{n,j}|$. {Since $\mathrm{dist}_{\pa E}(x) \geq \rho_n - R_0 \geq R-R_0 \geq 1$ for every $x \in G_n$,} we have that $G_n = \bigcup_{j \geq 0} G_{n,j}$ and $\sum_j m_{n,j}= m_n$. Moreover, by \eqref{esist_bounds}, we have
	\begin{equation}
		A \geq \int_{F_n \Delta E } {\rm dist}_{\pa E}(x)\, dx \geq 2^{j} \vert G_{n,j}\vert= 2^j m_{n,j},
	\end{equation}
where we have used that $E \subset B_{\rho_n}$. By these two facts, we obtain
	\[
	m_{n,j} \leq \min\{ m_n, A\, 2^{-j}\} .
	\]
	If $t \in \mathcal{N}_x(E)$, then $d_E(x+t\nu_E(x))=t$; hence, by \eqref{peso_bound}, for every $x \in \pa E$ we get
	\[
	\eta_{G_{n,j}}(x) \leq \int_{2^j}^{2^{j+1}} \Big(1+\frac{t\| H_E \|_{L^\infty(\pa E)}}{2}\Big)^2 dt \leq C\, 8^j .
	\]
	We now use the following elementary estimate. Let $\varphi \in L^\infty(\pa E)$ be such that $\varphi \geq 0$, $\int_{\pa E} \varphi\, d\mathcal{H}^2 \leq \mu$ and $\|\varphi\|_{L^\infty(\pa E)} \leq M$. Using the H\"older's inequality and the Sobolev embedding, we get
	\begin{equation}\label{stima_Holder_Sobolev}
		\int_{\pa E} |f| \varphi\, d\mathcal{H}^2 \leq \|f\|_{L^{64}(\pa E)}\, \|\varphi\|_{L^{64/63}(\pa E)} \leq C_S\, M^{1/64}\, \mu^{63/64}\, \|f\|_{H^1(\pa E)}. 
	\end{equation}
 Applying \eqref{stima_Holder_Sobolev} with $\varphi= \eta_{G_{n,j}}$, $\mu= m_{n,j}$ and $M= C 8^j$, we get, for every $f \in H^1(\pa E)$,
	\begin{equation}\label{allora_Il_mondo_finira'}
	\begin{split}
		\int_{\pa E} |f| \eta_{G_n}\, d\mathcal{H}^2 &= \sum_{j \geq 0} \int_{\pa E} |f| \eta_{G_{n,j}}\, d\mathcal{H}^2 \leq C \|f\|_{H^1(\pa E)} \sum_{j \geq 0} 8^{\frac{j}{64}}\, m_{n,j}^{\frac{63}{64}} \\
		& \leq C \|f\|_{H^1(\pa E)}\, m_n^{\frac78}\, A^{\frac{7}{64}} \sum_{j \geq 0} 2^{\frac{3j}{64}}\, 2^{-\frac{7j}{64}} \leq C \|f\|_{H^1(\pa E)}\, m_n^{\frac78}.
	\end{split}
	\end{equation}
	\\
	\emph{Estimate of $\eta_{\widehat F_n \Delta F_n'}$.} Since $\widehat F_n \Delta F_n' \subset B_{R_*}$, arguing as above we have $$\|\eta_{\widehat F_n \Delta F_n'}\|_{L^\infty(\pa E)} \leq M_*:= \int_{-2R_*}^{2R_*} \left(1+\frac{|t|\|H_E\|_{L^\infty(\pa E)}}{2} \right)^2\, dt,$$
	while, by \eqref{volfix_symdiff},
	$$\int_{\pa E}\eta_{\widehat F_n \Delta F_n'}\, d\mathcal{H}^2 = |\widehat F_n \Delta F_n'| \leq C_2(P(E)+1)\, m_n.$$
By these two estimates and \eqref{stima_Holder_Sobolev}, applied with $\varphi= \eta_{\widehat F_n \Delta F_n'}$, $\mu= C_2(P(E)+1)\, m_n$ and $M=M_*$, and since $m_n \leq 1$, we deduce
	\begin{equation}\label{Il_mondo_prima}
		\int_{\pa E} |f| \eta_{\widehat F_n \Delta F_n'}\, d\mathcal{H}^2 \leq C_S\, M_*^{\frac{1}{64}} \big(C_2(P(E)+1) m_n\big)^{\frac{63}{64}}\, \|f\|_{H^1(\pa E)} \leq C m_n^{\frac78} \|f\|_{H^1(\pa E)} .
	\end{equation}
Now, using \eqref{12_11_prima_di_spesa}, \eqref{allora_Il_mondo_finira'} and \eqref{Il_mondo_prima}, we obtain
\begin{equation}
	\| \xi_{\widehat F_n,E} - \xi_{F_n,E}\|_{H^{-1}(\pa E)} \leq C m_n^{3/4}.
\end{equation}
Combining this estimate with \eqref{d_H-1_norma_duale} and the triangle inequality, we obtain
\begin{equation}\label{primacorsa19102026}
\frac{1}{2h} d^2_{H^{-1}}(\widehat F_n,E) - \frac{1}{2h} d^2_{H^{-1}}(F_n,E) \leq \frac{1}{2h} \Big( 2\, d_{H^{-1}}(F_n,E)\, C m_n^{3/4} + C^2 m_n^{3/2} \Big) \leq C m_n^{3/4} ,
\end{equation}
where we have used \eqref{esist_bounds}.

Finally, combining \eqref{19102026baudo}, \eqref{19_10_2026Pippo} and \eqref{primacorsa19102026}, and using that $m_n \leq \alpha \leq 1$, we obtain
	\[
\mathcal{F}_h(\widehat F_n,E) \leq \mathcal{F}_h(F_n,E) - m_n^{2/3}\Big( \frac{c_{3}}{2} - C m_n^{1/3} - C m_n^{1/12}\Big) \leq \mathcal{F}_h(F_n,E) - m_n^{2/3}\Big( \frac{c_{3}}{2} - 2C \alpha^{1/12}\Big) .
\]
	Choosing $\alpha$ so small that $2C\alpha^{1/12} \leq c_{3}/2$, we obtain $\mathcal{F}_h(\widehat F_n,E) \leq \mathcal{F}_h(F_n,E)$ for every $n$ large enough. In particular, $\{\widehat F_n\}_{n \in \N}$ is a minimizing sequence of sets contained in $B_{R_1}$. This proves the claim and concludes Step~2.\\
	\textit{Step 3: Conclusion.} By Step~2, \eqref{19102026baudo} and \eqref{esist_bounds}, we have
	\begin{equation}
		P(\widehat{F}_n) \leq C, \qquad \widehat{F}_n \subset B_{R_1} \qquad \text{for } n \text{ large enough}.
	\end{equation}
Therefore, by \cite[Theorem 12.26]{Maggibook}, up to a subsequence there exists a set of finite perimeter $\widehat{F} \subset B_{R_1}$ such that $\vert \widehat{F}_n \Delta \widehat{F}\vert \to 0$ as $n \to + \infty$. By the lower semicontinuity of the perimeter, $P(\widehat F) \leq \liminf_n P(\widehat F_n)$, and by Lemma~\ref{20_10_26_Lemma_rosso}, $d_{H^{-1}}(\widehat F,E) \leq \liminf_n d_{H^{-1}}(\widehat F_n,E)$. {Moreover, since $\mathrm{dist}_{\pa E} \leq 2R_1$ on $B_{R_1}$, we have
\[
\Big| \int_{\widehat F_n \Delta E} \mathrm{dist}_{\pa E}(x)\, dx - \int_{\widehat F \Delta E} \mathrm{dist}_{\pa E}(x)\, dx \Big| \leq 2R_1\, |\widehat F_n \Delta \widehat F| \xrightarrow[n \to +\infty]{} 0,
\]
that is,
\[
d_{L^2}(\widehat F,E)= \lim_{n \to + \infty}d_{L^2}(\widehat F_n,E) .
\]}
 Combining these facts with Step~2, we deduce
\begin{equation}
	\mathcal{F}_h(\widehat{F},E) \leq \liminf_{n \to + \infty} \mathcal{F}_h(\widehat{F}_n, E) \leq \liminf_{n \to + \infty} \mathcal{F}_h(F_n, E)=   \inf \{ \mathcal{F}_h(F,E): F \Subset \R^3\},
\end{equation}
that is, $\widehat F$ is a minimizer of \eqref{forse_la_bruma}.
\end{proof}

\begin{remark}\label{rem:bordo_non_connesso} {\rm
	The conclusion of Proposition~\ref{prop:esistenza_minimo} remains true if we do not assume that $E$ or $\pa E$ is connected. 

	\textit{(i) Components of $E,\pa E$.} Since $\pa E$ is a compact $C^1$-regular surface, it has finitely many connected components $\Sigma_1,\dots,\Sigma_k$, which are compact and pairwise at positive distance. For $i=1,\dots,k$ we set
	\[
	\Omega_i:= \Big\{ y \in \R^3 : \mathrm{dist}(y,\Sigma_i) < \min_{j \neq i} \mathrm{dist}(y,\Sigma_j) \Big\}.
	\]
	The sets $\Omega_1,\dots,\Omega_k$ are open, pairwise disjoint, and $\Sigma_i \subset \Omega_i$. If $y \in \Omega_i \cap \mathcal{M}(E)$, then the nearest point of $\pa E$ to $y$ belongs to $\Sigma_i$, that is, $\pi_{\pa E}(y) \in \Sigma_i$. The sets $\Omega_1,\dots,\Omega_k$ are the cells of the generalized Voronoi diagram generated by the sets $\Sigma_1,\dots,\Sigma_k$; see, for instance, \cite[Chapter~3]{OBSC2000}. Moreover, $\Omega_1, \dots, \Omega_k$ cover $\R^3$ up to a Lebesgue-null set. Each $\Omega_i$ is also connected, since $\Sigma_i \subset \Omega_i$ is connected and, for every $y \in \Omega_i$, the segment joining $y$ to a nearest point of $\Sigma_i$ is contained in $\Omega_i$. Finally, since $\Omega_i$ is an open neighbourhood of $\Sigma_i \subset \pa E$, we have $|E \cap \Omega_i|>0$ and $|\Omega_i \setminus E|>0$.

	\textit{(ii) The pseudo-pseudo-distance $d_{H^{-1}}$.} By the coarea formula, arguing as in \eqref{12_Cicerenella_1}, we have $\int_{\Sigma_i} \eta_A\, d\mathcal{H}^2= |A \cap \Omega_i|$ for every Borel set $A$, and therefore $\int_{\Sigma_i} \xi_{F,E}\, d\mathcal{H}^2 = |F \cap \Omega_i|-|E \cap \Omega_i|$. The function $f=c\,\chi_{\Sigma_i}$, $c \in \R$, satisfies $\nabla_{\pa E}f=0$, so it is admissible in \eqref{distaHakkamenouno} for every $c$. Testing \eqref{distaHakkamenouno} with these functions, we deduce that Lemma~\ref{1610erto_muro} holds true with the condition $|F|=|E|$ replaced by the \emph{local volume constraints}
	\begin{equation}\label{vincoli_locali}
		|F \cap \Omega_i| = |E \cap \Omega_i| \qquad \text{for every } i=1,\dots,k,
	\end{equation}
	with the space $\dot H^1(\pa E)$ replaced by the space of functions in $H^1(\pa E)$ with zero average on each $\Sigma_i$, and with problem \eqref{eqv} solved separately on each $\Sigma_i$. Formula \eqref{d_H-1_norma_duale} still holds, since the norm \eqref{Norma_hakkamenouno} is finite if and only if \eqref{vincoli_locali} holds. Moreover, since the Dirichlet energy splits over the components, by the Cauchy--Schwarz inequality we get
	\[
	d^2_{H^{-1}}(F,E) = \sum_{i=1}^k \|\xi_{F,E}\|^2_{H^{-1}(\Sigma_i)} .
	\]
	Lemma~\ref{20_10_26_Lemma_rosso} holds without changes, since, by the Poincar\'e inequality on each $\Sigma_i$, every admissible function in \eqref{distaHakkamenouno} belongs to $H^1(\pa E)$.
	
	\textit{(iii) Proof of Proposition~\ref{prop:esistenza_minimo}.} By (ii), every set $F_n$ of the minimizing sequence satisfies \eqref{vincoli_locali}, and so does the limit $F$ of Step~1, by the $L^1$-convergence. Step~1 and Step~3 do not change. In Step~2, the volume $m_n$ removed by the truncation splits as $m_n=\sum_i m_n^i$, where $m_n^i:= |G_n \cap \Omega_i|$, and it has to be restored separately in each region $\Omega_i$. To this aim, we observe that $\Omega_i$ is connected, $|F \cap \Omega_i|=|E \cap \Omega_i|>0$ and $|\Omega_i \setminus F|>0$; indeed, either $|\Omega_i|=+\infty>|F|$, or $|\Omega_i \setminus F|= |\Omega_i|-|E \cap \Omega_i| = |\Omega_i \setminus E|>0$. Hence, by \cite[Remark 29.15]{Maggibook}, applied to the $1$-cluster $F$ with $A=\Omega_i$, Theorem~\ref{thm:volume_fixing} holds true with deformations $\Phi^i_G$ such that $\{x : \Phi^i_G(s,x) \neq x\}$ is contained in finitely many balls compactly contained in $\Omega_i$. In particular,
	\[
	|\Phi^i_G(s,G) \cap \Omega_i| = |G \cap \Omega_i|+s \quad \text{and} \quad \Phi^i_G(s,G) \cap \Omega_j = G \cap \Omega_j \quad \text{for } j \neq i .
	\]
	We then set $G_n^0:=F_n'$, $G_n^i:= \Phi^i_{G_n^{i-1}}(m_n^i,G_n^{i-1})$ for $i=1,\dots,k$, and $\widehat F_n:= G_n^k$; this is possible for $\alpha$ small and $n$ large, since $|G_n^i \Delta F| \leq |F_n' \Delta F| + C m_n$. By construction, $\widehat F_n$ satisfies \eqref{vincoli_locali}, and \eqref{19102026baudo}, \eqref{19_10_2026Pippo} and \eqref{Il_mondo_prima} hold with constants depending also on $k$, since $\sum_i m_n^i = m_n$. Finally, $\psi:= \xi_{\widehat F_n,E}-\xi_{F_n,E}$ has zero average on each $\Sigma_i$ and satisfies $|\psi| \leq \eta_{G_n} + \eta_{\widehat F_n \Delta F_n'}$, and the proofs of \eqref{allora_Il_mondo_finira'} and \eqref{Il_mondo_prima} do not use the connectedness of $\pa E$. Hence, we obtain again $\|\psi\|_{H^{-1}(\pa E)} \leq C m_n^{3/4}$, and the rest of the proof applies verbatim. \fr}
\end{remark}

In the next lemma we prove that every minimizer of problem \eqref{forse_la_bruma} is an almost minimizer of the perimeter, in the sense of Definition~\ref{def:lambda-mini}.
\begin{lemma}\label{lemma_quasi_minimo}
	Let $E \Subset \R^3$ be a $W^{2,p}$-regular set, for some $p>2$, such that $\| H_E \|_{L^\infty(\pa E)}< + \infty$ and $\pa E$ is connected. Let $F$ be a minimizer of \eqref{forse_la_bruma}. Then there exist $\Lambda>0$ and $r_1 \in (0,1]$ such that $F$ is a $(\Lambda,0,r_1)$-minimizer of the perimeter.
\end{lemma}
\begin{proof}
	Let $R>0$ be such that $E,F \subset B_R$. In the following, $C$ denotes a positive constant depending only on $R$, $\|H_E\|_{L^\infty(\pa E)}$, $h$, $P(E)$ and the constants of the Poincar\'e and Sobolev inequalities on $\pa E$, whose value may change from line to line. Throughout the proof, $G \subset \R^3$ denotes a set of finite perimeter such that $G \subset B_{R+2}$. By the minimality of $F$, we have
	\begin{equation}\label{quasi_min_bounds}
		d_{H^{-1}}(F,E) \leq C, \qquad a_F:= \int_{F \Delta E} \mathrm{dist}_{\pa E}(x)\, dx = \frac12 d^2_{L^2}(F,E) \leq C.
	\end{equation}
	We divide the proof into two steps.

	Step 1: \textit{Competitors with the same volume as $F$.} Let $G$ be such that $|G|=|F|$. We claim that
	\begin{equation}\label{quasi_min_step1}
		P(F) \leq P(G) + C\, |G \Delta F| .
	\end{equation}
	By the minimality of $F$, we have
	\begin{equation}\label{quasi_min_1}
		P(F)-P(G) \leq \frac{1}{2h}\Big( d^2_{H^{-1}}(G,E)-d^2_{H^{-1}}(F,E) \Big) + \frac{1}{4h}\Big( d^4_{L^2}(G,E)-d^4_{L^2}(F,E) \Big).
	\end{equation}
	We first estimate the $H^{-1}$-term. Let $v_F:=v_{F,E}$ be the solution of \eqref{eqv}, that is,
	\begin{equation}\label{quasi_min_7}
		-\Delta_{\pa E} v_F = \xi_{F,E} \quad \text{on } \pa E, \qquad \int_{\pa E} v_F\, d\mathcal{H}^2=0 .
	\end{equation}
	Since $F,E \subset B_R$, by \eqref{stimazzaaaaaaa} we have $\|\xi_{F,E}\|_{L^\infty(\pa E)} \leq C$. Hence, by the De Giorgi--Nash--Moser theory (see \cite[Theorem 8.17]{GilTru}), we have
	\begin{equation}\label{quasi_min_8}
		\|v_F\|_{L^\infty(\pa E)} \leq C\big( \|v_F\|_{L^2(\pa E)} + \|\xi_{F,E}\|_{L^\infty(\pa E)}\big) \leq C\big( d_{H^{-1}}(F,E) + 1\big) \leq C.
	\end{equation}
We set $\psi:= \xi_{G,E}-\xi_{F,E}$ and $m:=|G \Delta F|$. Then $\psi$ has zero average on $\pa E$ and, by \eqref{stimazzaaaaaaa},
	$$|\psi| \leq \eta_{G \Delta F} \leq M_{R+2}:= \int_{-2(R+2)}^{2(R+2)} \big(1+\frac{|t|\, \|H_E\|_{L^\infty(\pa E)}}{2}\big)^2 dt.$$ Moreover, $\int_{\pa E}|\psi|\, d\mathcal{H}^2 \leq m$. By \eqref{d_H-1_norma_duale} and \eqref{quasi_min_7}, we get
\begin{equation}\label{quasi_min_9}
	\begin{split}
		d^2_{H^{-1}}(G,E)-d^2_{H^{-1}}(F,E) &= \|\xi_{F,E}+\psi\|^2_{H^{-1}(\pa E)} - \|\xi_{F,E}\|^2_{H^{-1}(\pa E)} \\
		&= 2\int_{\pa E} \nabla_{\pa E} v_F \cdot \nabla_{\pa E} v_\psi \, d\mathcal{H}^2 + \|\psi\|^2_{H^{-1}(\pa E)} \\
		&= 2\int_{\pa E} v_F\, \psi\, d\mathcal{H}^2 + \|\psi\|^2_{H^{-1}(\pa E)},
	\end{split}
\end{equation}
where $v_\psi$ denotes the solution of $-\Delta_{\pa E} v_\psi=\psi$ with zero average. By \eqref{quasi_min_8}, the first term on the right-hand side is bounded by $2\|v_F\|_{L^\infty(\pa E)}\, m \leq Cm$. Moreover, let $f \in H^1(\pa E)$ with $\| \nabla_{\pa E} f \|_{L^2(\pa E)} \leq 1$, and let $\bar f$ be the average of $f$ on $\pa E$. Since $\int_{\pa E}\psi\, d\mathcal{H}^2=0$, $|\psi| \leq \eta_{G \Delta F}$, $\int_{\pa E} \eta_{G \Delta F}\, d\mathcal{H}^2= m$ and $\|\eta_{G \Delta F}\|_{L^\infty(\pa E)} \leq M_{R+2}$, by \eqref{stima_Holder_Sobolev}, applied with $\varphi= \eta_{G \Delta F}$, $\mu=m$ and $M=M_{R+2}$, and by the Poincar\'e inequality, we get
\[
\int_{\pa E} f \psi \, d\mathcal{H}^2 = \int_{\pa E} (f-\bar f) \psi \, d\mathcal{H}^2 \leq C_S\, M_{R+2}^{1/64}\, m^{63/64}\, \|f-\bar f\|_{H^1(\pa E)} \leq C m^{63/64} .
\]
Taking the supremum over all such $f$, and using that $m \leq |B_{R+2}|$, we obtain
\[
\|\psi\|^2_{H^{-1}(\pa E)} \leq C\, m^{63/32} \leq C\, m .
\]
Therefore, by \eqref{quasi_min_9},
\begin{equation}\label{quasi_min_4}
\frac{1}{2h}\Big( d^2_{H^{-1}}(G,E)-d^2_{H^{-1}}(F,E) \Big) \leq C\, |G \Delta F| .
\end{equation}

	We now estimate the $L^2$-term. We set $a_G:= \int_{G \Delta E} \mathrm{dist}_{\pa E}(x)\,dx$. Since $\mathrm{dist}_{\pa E} \leq 2(R+2)$ on $B_{R+2}$, a straightforward computation yields
	\[
	a_G \leq C \qquad \text{and} \qquad |a_G-a_F| \leq C|G \Delta F|.
	\]
	Hence, by \eqref{quasi_min_bounds}, we obtain
	\begin{equation}\label{quasi_min_5}
		\begin{split}
		\frac{1}{4h}\Big( d^4_{L^2}(G,E)-d^4_{L^2}(F,E) \Big) = \frac{1}{h}\big(a_G+a_F\big)\big(a_G-a_F\big)  \leq C|G\Delta F| .
		\end{split}
	\end{equation}
	Combining \eqref{quasi_min_1}, \eqref{quasi_min_4} and \eqref{quasi_min_5}, we obtain \eqref{quasi_min_step1}.

	Step 2: \textit{Competitors with a volume different from the volume of $F$.} Let $G$ be such that $|G| \neq |F|$. We argue as in \cite[Example 21.3]{Maggibook}. Let $x_1,x_2 \in \pa^* F$ with $x_1 \neq x_2$, and let $0<t_0 \leq \min\{ 1,\frac{|x_1-x_2|}{4} \}$. We set $B^k:=B_{t_0}(x_k)$, $k=1,2$, so that ${\rm cl}(B^1) \cap {\rm cl}(B^2)= \emptyset$ and $B^1 \cup B^2 \subset B_{R+1}$. Since $\mathcal{H}^2(B^k \cap \pa^* F)>0$, by \cite[Lemma 17.21]{Maggibook} there exist $\sigma_0>0$ and $C_0>0$, depending only on $F$, $x_1$, $x_2$ and $t_0$, such that, for every $\sigma \in (-\sigma_0,\sigma_0)$ and $k=1,2$, there exists a set of finite perimeter $F_k$ with
	\begin{equation}\label{quasi_min_6}
		F_k \Delta F \Subset B^k, \qquad |F_k|=|F|+\sigma, \qquad |P(F_k;B^k)-P(F;B^k)| \leq C_0 |\sigma|, \qquad |F_k \Delta F| \leq C_0 |\sigma| ,
	\end{equation}
	where the last inequality follows from the construction in the proof of \cite[Lemma 17.21]{Maggibook} combined with \cite[Lemma 17.9]{Maggibook}. We set
	\[
	 r_1:= \min\Big\{ \frac{1}{2}\Big(\frac{3\sigma_0}{4\pi}\Big)^{\frac13}, \frac{|x_1-x_2|-2t_0}{4}, 1 \Big\},
	\]
	so that the closure of every ball of radius $r \leq r_1$ intersects at most one of the sets ${\rm cl}(B^1)$ and ${\rm cl}(B^2)$, and every such ball has volume smaller than $\sigma_0$.

	Assume now that $G \Delta F \subset B_r(x)$ for some $r \leq r_1$ and some $x \in \R^3$. Without loss of generality, we may assume that ${\rm cl}(B_r(x)) \cap {\rm cl}(B^1) = \emptyset$. We set $\sigma:= |G|-|F|$, so that $|\sigma| \leq |G \Delta F| \leq |B_{r_1}| < \sigma_0$, and, with $F_1$ given by \eqref{quasi_min_6} with $-\sigma$ in place of $\sigma$, we define
	\begin{equation}\label{23102026form1}
	G':= \big(G \cap B_r(x)\big) \cup \big(F_1 \cap B^1\big) \cup \big( F \setminus (B_r(x) \cup B^1)\big).
	\end{equation}
		Then $|G'|=|G|-\sigma=|F|$, $G' \Delta F \subset B_r(x) \cup B^1 \subset B_{R+2}$ and, by \eqref{quasi_min_6},
	\begin{equation}\label{quasi_min_11}
		|G' \Delta F| \leq |G \Delta F| + |F_1 \Delta F| \leq |G \Delta F| + C_0|\sigma| \leq (1+C_0)\, |G \Delta F| .
	\end{equation} By \eqref{quasi_min_6} and \eqref{23102026form1}, we have
	\begin{equation}
		\begin{split}
		P(G') &= P(G;\R^3 \setminus {\rm cl}(B^1)) + P(F_1;B^1) \\
		&\leq P(G;\R^3 \setminus {\rm cl}(B^1)) + P(F;B^1) + C_0|\sigma| = P(G)+ C_0 |\sigma| .
		\end{split}
	\end{equation}
		Hence, applying \eqref{quasi_min_step1} to $G'$, we get
	\begin{equation}
		\begin{split}
			P(F) &\leq P(G') + C|G' \Delta F| \leq P(G) + C_0|G\Delta F| + C(1+C_0)|G \Delta F| = P(G)+ \Lambda |G \Delta F|,
		\end{split}
	\end{equation}
	where we have used \eqref{quasi_min_11} and $|\sigma| \leq |G \Delta F|$, and we have set $\Lambda:= C_0 + C(1+C_0)$. This shows that $F$ is a $(\Lambda,0,r_1)$-minimizer of the perimeter. We point out that, through the constants $C_0$, $\sigma_0$ and $r_1$ of Step~2, both $\Lambda$ and $r_1$ depend also on the minimizer $F$, and not only on $E$ and $h$.
\end{proof}
In the next proposition we prove that the discrete flat flows are uniformly H\"older continuous in time with respect to $d_{MK}$ and to the $L^1$-distance.
\begin{proposition}\label{prop:Holder}
	Let $h>0$ and let $E_0 \Subset \R^3$ be a $W^{2,p}$-regular set, for some $p>2$, such that $\| H_{E_0} \|_{L^\infty(\pa E_0)}< + \infty$. Then the discrete flat flow $\{E_t^h\}_{t \geq 0}$ of Definition~\ref{12092023def1} is well defined and, for every $k \in \N$, the set $E^h_{hk}$ is a bounded $W^{2,p}$-regular set, for some $p>2$, with $\| H_{E^h_{hk}}\|_{L^\infty(\pa E^h_{hk})} < + \infty$. Moreover, there exists a constant $C>0$, depending only on $P(E_0)$, such that
	\begin{equation}\label{Holder_MK}
		d_{MK}(E_t^h,E_s^h) \leq C\, (t-s+h)^{\frac12}
	\end{equation}
	and
	\begin{equation}\label{Holder_L1}
		|E_t^h \Delta E_s^h| \leq C\, (t-s+h)^{\frac14}
	\end{equation}
	for every $0 \leq s \leq t$.
\end{proposition}
\begin{proof}
	For every $k \in \N$ we write $E_k:= E^h_{hk}$. We divide the proof into two steps.
	
	\textit{Step 1: The scheme is well defined.} We prove by induction on $k$ that $E_k$ exists and is a bounded $W^{2,p}$-regular set, for some $p>2$, with bounded mean curvature. For $k=0$ this is our assumption. Assume that the claim holds for $E_k$. By Proposition~\ref{prop:esistenza_minimo} and Remark~\ref{rem:bordo_non_connesso}, there exists a minimizer $E_{k+1}$ of $\mathcal{F}_h(\cdot,E_k)$, and $E_{k+1}$ is bounded. By Lemma~\ref{lemma_quasi_minimo}, $E_{k+1}$ is a $(\Lambda,0,r_1)$-minimizer of the perimeter, for some $\Lambda>0$ and $r_1 \in (0,1]$. Hence, by \cite[Theorems 26.5 and 28.1]{Maggibook} (see also \cite{Tamanini1984}), $E_{k+1}$ is a $W^{2,p}$-regular set for every $p \geq 1$, and $\| H_{E_{k+1}} \|_{L^\infty(\pa E_{k+1})}< + \infty$. In particular, the discrete flat flow is well defined.
	
		\textit{Step 2: Proof of \eqref{Holder_MK} and \eqref{Holder_L1}.} We recall the following inequality, which follows by comparing $E_{k+1}$ with the competitor $E_k$:
	\begin{equation}\label{Holder_1}
		P(E_{k+1}) + \frac{1}{2h} d^2_{H^{-1}}(E_{k+1},E_k) + \frac{1}{4h} d^4_{L^2}(E_{k+1},E_k) \leq P(E_k) \leq  P(E_0) \qquad \text{for every } k \in \N .
	\end{equation}
	 Let $k \in \N$. Applying \eqref{interpol_d_MK_hakka_L2} with $E=E_k$, $F= E_{k+1}$ and $K:= P(E_0)$, we get
	\begin{equation}
		\begin{split}
			d^2_{MK}(E_{k+1},E_k) &\leq \frac{1}{2} d^4_{L^2}(E_{k+1},E_k) + 2C(K)^2 d^2_{H^{-1}}(E_{k+1},E_k)\\ &\leq C h \Big( \frac{1}{4h} d^4_{L^2}(E_{k+1},E_k) + \frac{1}{2h} d^2_{H^{-1}}(E_{k+1},E_k)\Big).
		\end{split}
	\end{equation}
 Hence, by \eqref{Holder_1},
	\begin{equation}\label{Holder_2}
		d^2_{MK}(E_{k+1},E_k) \leq C h \big( P(E_k)- P(E_{k+1})\big) \qquad \text{for every } k \in \N .
	\end{equation}
	Let now $0 \leq s \leq t$, and let $l \leq m$ be the integers such that $s \in [lh,(l+1)h)$ and $t \in [mh,(m+1)h)$, so that $E^h_s=E_l$, $E^h_t= E_m$ and $(m-l)h \leq t-s+h$. If $m=l$ there is nothing to prove. Otherwise, since $d_{MK}$ satisfies the triangle inequality, by the Cauchy--Schwarz inequality, \eqref{Holder_1} and \eqref{Holder_2}, we obtain
	\begin{equation}
	\begin{split}
		d^2_{MK}(E_m,E_l) & \leq \Big( \sum_{k=l}^{m-1} d_{MK}(E_{k+1},E_k) \Big)^2 \leq (m-l) \sum_{k=l}^{m-1} d^2_{MK}(E_{k+1},E_k) \\
		& \leq C h (m-l) \sum_{k=l}^{m-1} \big( P(E_k)- P(E_{k+1})\big) = C h (m-l) \big( P(E_l)- P(E_m)\big) \\
		&\leq C P(E_0)\, (t-s+h),
	\end{split}
	\end{equation}
	which gives \eqref{Holder_MK}. Finally, by \eqref{25082026thesis1} and \eqref{Holder_MK}, we get
	\[
	|E_t^h \Delta E_s^h| = |E_m \Delta E_l| \leq C\, d_{MK}(E_m,E_l)^{\frac12}\, \big(2P(E_0)\big)^{\frac12} \leq C\, (t-s+h)^{\frac14},
	\]
	that is, \eqref{Holder_L1}.
\end{proof}
We now pass to the limit as $h \to 0$ in the discrete flat flows. To this aim, we follow the compactness argument of \cite[Section~3.3]{AGS2008}; see also \cite[Chapter~5]{Chung1997}. We first need the following lemma.
\begin{lemma}\label{lemma:compattezza_MK}
	Let $V, \Gamma, Z>0$ and let
	\begin{equation}\label{insieme_K}
		\mathcal{K}(V,\Gamma,Z):= \Big\{ E \subset \R^3 \text{ of finite perimeter}: \ |E|=V, \ P(E) \leq \Gamma, \ \int_E |x| \, dx \leq Z \Big\}.
	\end{equation}
	Then the following hold:
	\begin{itemize}
		\item[(i)] $\mathcal{K}(V,\Gamma,Z)$ is sequentially compact with respect to the $L^1$-convergence;
		\item[(ii)] if $\{E_j\}_{j \in \N}, \{F_j\}_{j \in \N} \subset \mathcal{K}(V,\Gamma,Z)$ are such that $|E_j \Delta E| \to 0$ and $|F_j \Delta F| \to 0$ as $j \to +\infty$, then
		\begin{equation}\label{lsc_d_MK}
			d_{MK}(E,F) \leq \liminf_{j \to + \infty} d_{MK}(E_j,F_j).
		\end{equation}
	\end{itemize}
\end{lemma}
\begin{proof}
	We divide the proof into two steps.\\
	\textit{Step 1: Proof of (i).}

	Let $\{E_j\}_{j \in \N} \subset \mathcal{K}(V,\Gamma,Z)$. Since $P(E_j) \leq \Gamma$ and $|E_j|=V$, by \cite[Theorem~12.26]{Maggibook} there exist a set of finite perimeter $E$ and a subsequence (not relabeled) such that $\chi_{E_j} \to \chi_E$ in $L^1_{\mathrm{loc}}(\R^3)$. Moreover, for every $R>0$ we have
	\[
	|E_j \setminus B_R| \leq \frac{1}{R} \int_{E_j} |x| \, dx \leq \frac{Z}{R},
	\]
	and, by Fatou's lemma, the same estimate holds for $E$. Hence
	\[
	\limsup_{j \to + \infty} |E_j \Delta E| \leq \lim_{j \to + \infty} |(E_j \Delta E) \cap B_R| + \frac{2Z}{R} = \frac{2Z}{R}
	\]
	for every $R>0$, that is, $E_j \to E$ in $L^1(\R^3)$. In particular, $|E|=V$. Finally, $P(E) \leq \Gamma$ by the lower semicontinuity of the perimeter, and $\int_E |x| \, dx \leq Z$ by Fatou's lemma. Thus $E \in \mathcal{K}(V,\Gamma,Z)$.\\
	\textit{Step 2: Proof of (ii).}

	Note that $E, F \in \mathcal{K}(V,\Gamma,Z)$ by Step~1. Let $f: \R^3 \to \R$ be such that $\mathrm{Lip}(f) \leq 1$. Since $|E|=|F|$, the integral in \eqref{distanza_MK} does not change if we add a constant to $f$; hence, without loss of generality, we may assume that $f(0)=0$, so that $|f(x)| \leq |x|$. For $R>0$ we set $f_R:= \max\{ \min\{f, R\}, -R\}$. Then $\mathrm{Lip}(f_R) \leq 1$, $|f_R| \leq R$ and $|f_R(x)| \leq |x|$. By the dominated convergence theorem, we get
	\begin{equation}\label{241028_ci_credi}
		\int_{\R^3} f (\chi_E - \chi_F) \, dx = \lim_{R \to + \infty} \int_{\R^3} f_R (\chi_E - \chi_F) \, dx ,
	\end{equation}
	where we have used that $E,F \in \mathcal{K}(V,\Gamma, Z)$, and thus $\int_{E \cup F} |x| \, dx \leq 2Z$. Moreover, since $f_R$ is bounded, for every $R>0$ we have
	\begin{equation}\label{241026_e_che_alla_fine}
		\int_{\R^3} f_R (\chi_E - \chi_F) \, dx = \lim_{j \to + \infty} \int_{\R^3} f_R (\chi_{E_j} - \chi_{F_j}) \, dx \leq \liminf_{j \to + \infty} d_{MK}(E_j,F_j).
	\end{equation}
	Combining \eqref{241028_ci_credi} and \eqref{241026_e_che_alla_fine}, and taking the supremum over all $f$ with $\mathrm{Lip}(f) \leq 1$, we obtain \eqref{lsc_d_MK}.
\end{proof}
In the next theorem we prove the existence of a flat flow for surface diffusion, in the sense of Definition~\ref{12092023def1}. Let $V,\Gamma,Z>0$ and $T>0$. We recall that a curve $u:[0,T) \to \mathcal{K}(V,\Gamma,Z)$ belongs to $AC^2([0,T);(\mathcal{K}(V,\Gamma,Z),d_{MK}))$ if there exists $A \in L^2(0,T)$ such that
\begin{equation}\label{def_AC2}
	d_{MK}(u(s),u(t)) \leq \int_s^t A(r) \, dr \qquad \text{for every } 0 \leq s \leq t< T .
\end{equation}
In this case, the metric derivative
\[
|u'|(t):= \lim_{s \to t} \frac{d_{MK}(u(s),u(t))}{|t-s|}
\]
exists for $\mathcal{L}^1$-a.e. $t \in (0,T)$ and satisfies $|u'| \leq A$ $\mathcal{L}^1$-a.e. in $(0,T)$; see \cite[Theorem~1.1.2]{AGS2008}.
\begin{theorem}\label{thm:esistenza_flat_flow}
	Let $E_0 \Subset \R^3$ be a $W^{2,p}$-regular set, for some $p>2$, such that $\| H_{E_0} \|_{L^\infty(\pa E_0)}< + \infty$. Then there exist a sequence $h_n \to 0$ and a family of sets of finite perimeter $\{E_t\}_{t \geq 0}$ such that the following hold:
	\begin{itemize}
		\item[(i)] $\{E_t\}_{t \geq 0}$ is a flat flow solution of surface diffusion with initial datum $E_0$; more precisely,
		\begin{equation}\label{conv_flat_flow}
			\lim_{n \to + \infty} \sup_{t \in [0,T]} |E^{h_n}_t \Delta E_t| = 0 \qquad \text{for every } T>0;
		\end{equation}
		\item[(ii)] for every $t \geq 0$ we have $|E_t|=|E_0|$ and $P(E_t) \leq \varphi(t) = \lim_{n \to + \infty} P(E^{h_n}_t)$, where $\varphi:[0,+\infty) \to [0, P(E_0)]$ is a non-increasing function with $\varphi(0)=P(E_0)$;
		\item[(iii)] there exists a constant $C>0$, depending only on $P(E_0)$, such that
		\begin{equation}\label{Holder_limite}
			d_{MK}(E_t,E_s) \leq C |t-s|^{\frac12} \qquad \text{and} \qquad |E_t \Delta E_s| \leq C |t-s|^{\frac14} \qquad \text{for every } s,t \geq 0;
		\end{equation}
		\item[(iv)] for every $T>0$, the curve $t \mapsto E_t$ belongs to $AC^2([0,T);(\mathcal{K}(\vert E_0\vert, P(E_0),Z_T),d_{MK}))$, where $Z_T>0$ is a constant, defined in the proof, depending only on $E_0$ and $T$.
	\end{itemize}
\end{theorem}
\begin{proof}
	Throughout the proof, $C>0$ denotes a constant depending only on $P(E_0)$, which may change from line to line. We fix $T>0$. For $h \in (0,1]$ and $k \in \N$ we set $E_k:= E^h_{hk}$, where $\{E^h_t\}_{t \geq 0}$ is the discrete flat flow given by Proposition~\ref{prop:Holder}. We divide the proof into four steps.\\
	\textit{Step 1: Existence of $\{E_t\}_{t \geq 0}$ and proof of (ii).}

	By construction, we have $|E_k|=|E_0|$ for every $k \in \N$. Moreover, by \eqref{Holder_1}, we have $P(E_k) \leq P(E_0)$ for every $k \in \N$. Since the function $x \mapsto |x|$ is $1$-Lipschitz, by \eqref{distanza_MK} and \eqref{Holder_MK} we get
	\[
	\int_{E^h_t} |x| \, dx \leq \int_{E_0} |x| \, dx + d_{MK}(E^h_t,E_0) \leq \int_{E_0} |x| \, dx + C(T+1)^{\frac12} =: Z_T \qquad \text{for every } t \in [0,T].
	\]
	Hence, setting $\mathcal{K}_T:= \mathcal{K}(|E_0|,P(E_0),Z_T)$, where $\mathcal{K}$ is defined in \eqref{insieme_K}, we have
	\begin{equation}\label{flat_1}
		E^h_t \in \mathcal{K}_T \qquad \text{for every } t \in [0,T] \text{ and } h \in (0,1].
	\end{equation}
	By Lemma~\ref{lemma:compattezza_MK}(i), the space $(\mathcal{K}_T, d)$, where $d(E,F):= |E \Delta F|$, is a compact metric space. Let $\{h_n\}_{n \in \N} \subset (0,1]$ be a sequence such that $h_n \to 0$. It is easy to check that we are in a position to apply \cite[Proposition~3.3.1]{AGS2008} to the metric space $(\mathcal{K}_T,d)$, with $\sigma$ the topology induced by $d$, which is admissible by \cite[Remark~2.1.1]{AGS2008}, and to the curves $u_{n}(t):= E^{h_n}_t \in \mathcal{K}_T$, $t \in [0,T]$. Indeed, by \eqref{Holder_L1},
	\[
	\limsup_{n \to + \infty} |E^{h_n}_t \Delta E^{h_n}_s| \leq \lim_{n \to + \infty} C (|t-s|+h_n)^{\frac14} = C |t-s|^{\frac14} \qquad \text{for every } s,t \in [0,T].
	\]
	Hence, up to a subsequence, for every $t \in [0,T]$ there exists $E_t \in \mathcal{K}_T$ such that $|E^{h_n}_t \Delta E_t| \to 0$. Applying this argument with $T=1,2,\dots$ and using a Cantor diagonal argument, we find a subsequence (not relabeled) and a family $\{E_t\}_{t \geq 0}$ such that
	\begin{equation}\label{flat_2}
		\lim_{n \to + \infty} |E^{h_n}_t \Delta E_t| = 0 \qquad \text{for every } t \geq 0 .
	\end{equation}
	Moreover, since for every $n$ the function $t \mapsto P(E^{h_n}_t)$ is non-increasing and takes values in $[0,P(E_0)]$, by Helly's theorem \cite[Lemma~3.3.3]{AGS2008}, up to a further subsequence, there exists a non-increasing function $\varphi:[0,+\infty) \to [0,P(E_0)]$ such that $P(E^{h_n}_t) \to \varphi(t)$ for every $t \geq 0$, with $\varphi(0)=P(E_0)$. We also observe that $|E_t|=|E_0|$ for every $t \in [0,T]$ and, by the lower semicontinuity of the perimeter, $P(E_t) \leq \liminf_{n \to + \infty} P(E^{h_n}_t) = \varphi(t)$. This proves (ii).\\
	\textit{Step 2: Proof of (iii).}

	Let $s,t \geq 0$. By \eqref{flat_2} and \eqref{Holder_L1} we have
	\[
	|E_t \Delta E_s| = \lim_{n \to + \infty} |E^{h_n}_t \Delta E^{h_n}_s| \leq \lim_{n \to + \infty} C(|t-s|+h_n)^{\frac14} = C|t-s|^{\frac14}.
	\]
	Similarly, by \eqref{flat_1}, \eqref{flat_2}, Lemma~\ref{lemma:compattezza_MK}(ii) and \eqref{Holder_MK}, we get
	\[
	d_{MK}(E_t,E_s) \leq \liminf_{n \to + \infty} d_{MK}(E^{h_n}_t,E^{h_n}_s) \leq \lim_{n \to + \infty} C(|t-s|+h_n)^{\frac12} = C|t-s|^{\frac12} .
	\]
	This proves (iii).\\
	\textit{Step 3: Proof of (i).}

	Let $\delta \in (0,1)$ and set $t_i:= i \delta$ for $i=0,\dots,N$, where $N:= \lceil T/\delta \rceil$. For every $t \in [0,T]$ there exists $i$ such that $t \in [t_i,t_{i+1})$, and thus, by \eqref{Holder_L1} and \eqref{Holder_limite},
	\[
	|E^{h_n}_t \Delta E_t| \leq |E^{h_n}_t \Delta E^{h_n}_{t_i}| + |E^{h_n}_{t_i} \Delta E_{t_i}| + |E_{t_i} \Delta E_t| \leq C(\delta+h_n)^{\frac14} + \max_{0 \leq j \leq N} |E^{h_n}_{t_j} \Delta E_{t_j}| + C \delta^{\frac14}.
	\]
	By \eqref{flat_2}, the maximum on the right-hand side vanishes as $n \to + \infty$. Hence
	\[
	\limsup_{n \to + \infty} \sup_{t \in [0,T]} |E^{h_n}_t \Delta E_t| \leq 2C \delta^{\frac14},
	\]
	and \eqref{conv_flat_flow} follows by letting $\delta \to 0$. This proves (i).\\
	\textit{Step 4: Proof of (iv).}

	For every $h \in (0,1]$ we define the discrete speed $g_h:[0,+\infty) \to [0,+\infty)$ by
	\[
	g_h(t):= \frac{d_{MK}(E_{k+1},E_k)}{h} \qquad \text{for } t \in [kh,(k+1)h), \ k \in \N .
	\]
	By \eqref{Holder_2} we have
	\begin{equation}\label{flat_3}
		\int_{lh}^{mh} g_h^2(r) \, dr = \sum_{k=l}^{m-1} \frac{d^2_{MK}(E_{k+1},E_k)}{h} \leq C \big( P(E_l) - P(E_m) \big) \qquad \text{for every } l \leq m .
	\end{equation}
	In particular, $\|g_h\|^2_{L^2(0,+\infty)} \leq C P(E_0)$. Hence, by the Banach--Alaoglu--Bourbaki theorem, up to a further subsequence, $g_{h_n} \weakly A$ weakly in $L^2(0,+\infty)$ for some $A \in L^2(0,+\infty)$. Let $0 \leq s < t$, and let $l_n \leq m_n$ be the integers such that $s \in [l_n h_n,(l_n+1)h_n)$ and $t \in [m_n h_n,(m_n+1)h_n)$. By the triangle inequality,
	\[
	d_{MK}(E^{h_n}_s,E^{h_n}_t) \leq \sum_{k=l_n}^{m_n-1} d_{MK}(E_{k+1},E_k) = \int_{l_n h_n}^{m_n h_n} g_{h_n}(r) \, dr .
	\]
	Since $\chi_{[l_n h_n, m_n h_n]} \to \chi_{[s,t]}$ strongly in $L^2(0,+\infty)$ and $g_{h_n} \weakly A$ weakly in $L^2(0,+\infty)$, the right-hand side converges to $\int_s^t A(r) \, dr$. Therefore, by \eqref{flat_1}, \eqref{flat_2} and Lemma~\ref{lemma:compattezza_MK}(ii), we get
	\[
	d_{MK}(E_s,E_t) \leq \liminf_{n \to + \infty} d_{MK}(E^{h_n}_s,E^{h_n}_t) \leq \int_s^t A(r) \, dr,
	\]
	that is, $t \mapsto E_t$ belongs to $AC^2([0,T);(\mathcal{K}_T,d_{MK}))$. This proves (iv).
\end{proof}

\section{Consistency of the variational scheme}\label{sec:classical_consistency}
In this section we prove that the minimizing movement scheme introduced in Subsection~\ref{subsec:flatsol} is consistent, namely that, as long as the classical solution of surface diffusion starting from a sufficiently regular initial set exists, the discrete flat flows converge to it as $h \to 0$.  Our main results are the short-time regularity and the consistency of the minimizing movement scheme defined above. The following theorem establishes the short-time existence of classical solutions of the surface diffusion flow, which are obtained as limits of the discrete flat flows.
\begin{theorem}
	\label{thm:thm2}
	Assume that $E_0  \subset \R^3$ is a bounded $C^5$-regular set. There exist $T_0, C_0, h_0>0$ such that the sets $E^{h}(t)$  are uniformly bounded in $H^4$, i.e., 
	\[
	\pa E^{h}(t) = \{ x + u^{h}(x,t) \nu_{E_0}(x) : \, x \in \pa E_0\} , \quad \|  u^{h}(\cdot, t)\|_{H^4(\pa E_0)} \leq C_0
	\]  
	for all $t \in [0,T_0]$ and $h \leq h_0$. Moreover, the functions $ u^{h}$ converge in $L^\infty(0,T_0; C^{2,\alpha}(\pa E_0))$ for all $0<\alpha<1$ to a function $u$ such that the family  $(E(t))_{t \in [0,T_0]}$ with  
	\[
	\pa E(t) = \{ x + u(x,t) \nu_{E_0}(x) : \, x \in \pa E_0\}
	\]
	is the unique smooth solution of \eqref{eq:surf-diff} starting from $E_0$. 
\end{theorem}
In the next theorem we instead state the consistency of the minimizing movement scheme: as long as the classical solution exists, every flat flow coincides with it.
\begin{theorem}
	\label{thm:thm1}
	Let $E_0 \subset \R^3$ be as in Theorem~\ref{thm:thm2}, and assume that the classical solution $\{E(t)\}_{t \in [0,T^*)}$ of \eqref{eq:surf-diff} starting from $E_0$ exists in the time interval $[0,T^*)$, for some $T^*>0$. Then every flat flow solution $\{E_t\}_{t \geq 0}$ of surface diffusion with initial datum $E_0$, in the sense of Definition~\ref{12092023def1}, agrees with the classical solution in $[0,T^*)$, that is,
	\[
	|E_t \Delta E(t)| = 0 \qquad \text{for every } t \in [0,T^*) .
	\]
	Moreover, for every $T \in (0,T^*)$ and every $\alpha \in (0,1)$, the discrete flat flows $\{E^h_t\}_{t \geq 0}$ converge to $E(t)$ in $C^{2,\alpha}$ as $h \to 0$, uniformly with respect to $t \in [0,T]$.
\end{theorem}

\subsection{Geometric estimate}\label{subsec:geometric_estimate}
In this subsection we prove a higher-order version of the well-known fact that a bounded set satisfying the \textsc{UBC} is a $\Lambda$-minimizer of the perimeter. We follow the strategy of \cite[Section 3]{CFJKsd}; see also \cite[Section 4]{Kub2026}, \cite[Section 6]{KubKub2026} and \cite[Section 3]{KLMP2025}.

We now prove a modified version of \cite[Proposition 3.1]{CFJKsd}, involving the truncated pseudo-$H^{-1}$ distance and the pseudo-$L^2$ distance; see also \cite[Lemma 4.6]{Kub2026}, \cite[Proposition 6.3]{KubKub2026} and \cite[Lemma 3.2]{KLMP2025} for similar arguments.
\begin{proposition}\label{prop:geometric_troncata}
	Let $E \subset B_{R_0} \subset \R^3$ be a $C^2$-regular set satisfying the \textsc{UBC} with radius $r_0$ and such that $\| H_E \|_{H^2(\pa E)} \leq K_0$. Then there exists a constant $\Lambda \geq 1$, depending only on $r_0,R_0$ and $K_0$, such that
	\[
	P(E) \leq P(F)+  \Lambda \, d_{H^{-1}}(F,E)+ \Lambda\, d^2_{L^2}(F,E)
	\]
	for every set $F \Subset \R^3$ of finite perimeter.
\end{proposition}
\begin{proof}
Throughout the proof, $C>0$ denotes a constant depending only on $r_0,R_0$ and $K_0$, whose value may change from line to line. Since $\| H_E \|_{H^2(\pa E)} \leq K_0$ and $E$ satisfies the \textsc{UBC} with radius $r_0$, standard elliptic regularity theory implies that $E$ is uniformly $C^{2,\beta}$-regular for every $\beta \in (0,1)$, with constants depending only on $r_0,R_0,K_0$ and $\beta$, and that
\begin{equation}\label{troncata_H_infty}
	\| H_E \|_{L^\infty(\pa E)} \leq L_E, \qquad \| K_E \|_{L^\infty(\pa E)} \leq L_E^2,
\end{equation}
where $L_E:= 2/r_0$. We set
\[
\D(G):= \frac12 d^2_{L^2}(G,E)= \int_{G \Delta E} \mathrm{dist}_{\pa E}(x)\, dx
\]
for every Borel set $G \subset \R^3$. We divide the proof into several steps.

\textit{Step 0:} We first introduce the truncated pseudo-$H^{-1}$ distance $d^L_{H^{-1}}$, which will be used throughout the proof. Let $L>0$ and let $F \subset \R^3$ be a Borel set with $|F |<+\infty$. We define
\begin{multline}\label{distaHakkamenouno_troncata}
	d^L_{H^{-1}}(F,E):=\\ \sup \left\{ \int_{\R^3} f \circ \pi_{\pa E}(x) \big(\chi_F(x)-\chi_E(x)\big)\, dx : \, f \in H^1(\pa E),\ \| \nabla_{\pa E} f \|_{L^2(\pa E)} \leq 1,\ \| f \|_{L^\infty(\pa E)} \leq L \right\}.
\end{multline}
We collect some elementary properties of the truncated pseudo-$H^{-1}$ distance.
\begin{itemize}
	\item The integral in \eqref{distaHakkamenouno_troncata} is well defined. Indeed, $\chi_F-\chi_E \in L^1(\R^3)$, since $E$ is bounded and $|F |<+\infty$, and $|f \circ \pi_{\pa E}| \leq L$ a.e.\ in $\R^3$ for every function $f$ admissible in \eqref{distaHakkamenouno_troncata}.
	\item Choosing $f=0$ in \eqref{distaHakkamenouno_troncata} shows that $d^L_{H^{-1}}(F,E) \geq 0$. Moreover, the map $L \mapsto d^L_{H^{-1}}(F,E)$ is nondecreasing, since the class of admissible functions increases with $L$. Finally, if $F$ is bounded, every function admissible in \eqref{distaHakkamenouno_troncata} is also admissible in \eqref{distaHakkamenouno}, and therefore
	\begin{equation}\label{troncata_minore}
		d^L_{H^{-1}}(F,E) \leq d_{H^{-1}}(F,E).
	\end{equation}
	\item Let $F,G \subset \R^3$ be Borel sets with $|F |, |G |<+\infty$. For every function $f$ admissible in \eqref{distaHakkamenouno_troncata} we have
	\[
	\int_{\R^3} f \circ \pi_{\pa E}\, (\chi_G - \chi_E) \, dx \leq \int_{\R^3} f \circ \pi_{\pa E}\, (\chi_F - \chi_E) \, dx + L\, |G \Delta F| \leq d^L_{H^{-1}}(F,E) + L\, |G \Delta F| .
	\]
	Taking the supremum over $f$ and exchanging the roles of $F$ and $G$, we obtain
	\begin{equation}\label{troncata_Lip}
		\big| d^L_{H^{-1}}(G,E)- d^L_{H^{-1}}(F,E) \big| \leq L\, |G \Delta F| .
	\end{equation}
	\item If $F$ is a bounded Borel set and $f \in L^\infty(\pa E)$, then, arguing as in the proof of Lemma~\ref{1610erto_muro} (see \eqref{20102026_Form1}), we have
	\begin{equation}\label{troncata_xi}
		\int_{\R^3} f \circ \pi_{\pa E}(x) \big(\chi_F(x)-\chi_E(x)\big)\, dx = \int_{\pa E} f\, \xi_{F,E} \, d \mathcal{H}^2,
	\end{equation}
	where $\xi_{F,E}$ is defined in \eqref{funz_xi_F_E}. Note that the connectedness of $\pa E$, assumed in Lemma~\ref{1610erto_muro}, plays no role in the derivation of \eqref{troncata_xi}.
\end{itemize}
The next three steps are devoted to the proof of the following claim: there exist $ \delta_1 \in (0,\frac{r_0}{4})$ and $ \Lambda \geq 1$, depending only on $r_0,R_0$ and $K_0$, such that, for every $L \geq L_E$,
\begin{equation}\label{eq:geometric_troncata}
	P(E) \leq P(F)+  \Lambda \, d^L_{H^{-1}}(F,E)+ \frac{ \Lambda}{2}\, d^2_{L^2}(F,E)
\end{equation}
for every set of finite perimeter $F \subset \R^3$ with $|F |<+\infty$. Moreover, if $F$ is $C^1$-regular and $\pa F$ is a normal graph over $\pa E$ with height function $\psi \in C^1(\pa E)$ such that $\| \psi \|_{C^1(\pa E)} <  \delta_1$, then
\begin{equation}\label{eq:geometric_troncata_grafico}
	\frac13 \| \nabla_{\pa E} \psi \|^2_{L^2(\pa E)} + P(E) \leq P(F)+  \Lambda \, d^L_{H^{-1}}(F,E)+ \frac{ \Lambda}{2}\, d^2_{L^2}(F,E).
\end{equation}
We observe that it is enough to prove the claim for $L= L_E$: indeed, since the map $L \mapsto d^L_{H^{-1}}(F,E)$ is nondecreasing, \eqref{eq:geometric_troncata} and \eqref{eq:geometric_troncata_grafico} then hold for every $L \geq L_E$.

\textit{Step 1:} Let $F$ be a $C^1$-regular set such that $F \Delta E \subset \mathcal{I}_{\bar \delta}(\pa E)$ and $\pa F$ is a normal graph over $\pa E$ with height function $\psi \in C^1(\pa E)$, $\| \psi \|_{C^1(\pa E)} \leq  \bar \delta$, where $\bar \delta \in (0,\frac{r_0}{4})$ will be chosen depending only on $r_0,R_0$ and $K_0$. Arguing as in \cite[Proposition 3.1]{CFJKsd}, we get, provided that $\bar \delta$ is small enough depending only on $r_0$ and $K_0$,
\begin{equation}\label{troncata_area}
	P(F)= \int_{\pa E} J_{\pa E} \Psi \, d \mathcal{H}^2 \geq P(E)+ \int_{\pa E} H_E\, \psi \, d \mathcal{H}^2+ \frac13 \| \nabla_{\pa E} \psi \|^2_{L^2(\pa E)} - C \| \psi \|^2_{L^2(\pa E)} ,
\end{equation}
where $ \Psi: \pa E \to \R^3$ is given by $\Psi(x)=x+ \psi(x)\nu_E(x)$. Moreover, as in \cite[Proposition 3.1]{CFJKsd}, we have
\[
\xi_{F,E}= \psi+ \frac{H_E}{2} \psi^2 + \frac{K_E}{3} \psi^3 \qquad \text{on } \pa E,
\] 
where $\xi_{F,E}$ is the function defined in  \eqref{funz_xi_F_E}. We now set
\[
f_0:= - \frac{H_E}{\max\{1, \| \nabla_{\pa E} H_E \|_{L^2(\pa E)}\}} .
\]
Then $f_0 \in H^1(\pa E)$, $\| \nabla_{\pa E} f_0 \|_{L^2(\pa E)} \leq 1$ and, by \eqref{troncata_H_infty}, $\| f_0 \|_{L^\infty(\pa E)} \leq L_E$, so that $f_0$ is admissible in \eqref{distaHakkamenouno_troncata}. Using \eqref{troncata_xi} we get \[
- \int_{\pa E} H_E\, \xi_{F,E} \, d \mathcal{H}^2 = \max\{1, \| \nabla_{\pa E} H_E \|_{L^2(\pa E)}\} \int_{\pa E} f_0\, \xi_{F,E} \, d \mathcal{H}^2 \leq C\, d^L_{H^{-1}}(F,E),
\]
where we have used that $ \| \nabla_{\pa E} H_E \|_{L^2(\pa E)} \leq K_0$. Combining this with the pointwise estimate $ | \xi_{F,E}- \psi | \leq C \psi^2 $ on $\pa E$, we deduce
\begin{equation}\label{troncata_test_H}
	\int_{\pa E} H_E\, \psi \, d \mathcal{H}^2 \geq \int_{\pa E} H_E\, \xi_{F,E} \, d \mathcal{H}^2 - C \| \psi \|^2_{L^2(\pa E)} \geq - C\, d^L_{H^{-1}}(F,E) - C \| \psi \|^2_{L^2(\pa E)} .
\end{equation}
Since $ | \psi | \leq r_0/4$, by Lemma~\ref{0210Lemmaccio} we have
\begin{equation}\label{troncata_L2}
	\D(F)= \int_{\pa E} \frac12 \psi^2+ \frac13 \psi^3 H_E+ \frac14 \psi^4 K_E \, d \mathcal{H}^2 \geq \int_{\pa E} \psi^2 \Big( \frac12 - \frac{2|\psi|}{3 r_0} - \frac{\psi^2}{4 r_0^2}\Big) \, d \mathcal{H}^2 \geq \frac14 \| \psi \|^2_{L^2(\pa E)} .
\end{equation}
Combining \eqref{troncata_area}, \eqref{troncata_test_H} and \eqref{troncata_L2}, we obtain
\begin{equation}\label{troncata_step1}
	\frac13 \| \nabla_{\pa E} \psi \|^2_{L^2(\pa E)} + P(E) \leq P(F)+ \Lambda_2 \big( d^L_{H^{-1}}(F,E)+ \D(F) \big), 
\end{equation}
where $\Lambda_2= \Lambda_2(r_0,R_0,K_0)$.

\textit{Step 2:} We denote by $\Lambda_0=\Lambda_0(r_0)$ the constant in \eqref{eq:minkowski_ineq} and we fix $\delta \in (0, \min\{1, \frac{r_0}{4}, \bar \delta\})$, which will be chosen later depending only on $r_0,R_0$ and $K_0$. We set
\[
\mathcal{A}_\delta:= \left\{ G \subset \R^3 : G \text{ is Borel and }\, G \Delta E \subset {\rm cl} \big( \mathcal{I}_\delta(\pa E) \big) \right\},
\]
and we define the functional
\[
\mathcal{J}(G):= P(G)+ \Lambda_2 \big( d^L_{H^{-1}}(G,E)+ \D(G) \big), \qquad G \in \mathcal{A}_\delta .
\]
By the direct method of the calculus of variations, it is easy to see that $\mathcal{J}$ attains its minimum on $\mathcal{A}_\delta$; we denote by $\hat{F}$ any such minimizer.\\
\textit{Claim:} $\hat{F}$ is an almost minimizer of the perimeter.

For all $G, G' \in \mathcal{A}_\delta$ we have
\begin{equation}\label{troncata_L2_Lip}
	| \D(G)- \D(G')| \leq \int_{G \Delta G'} \mathrm{dist}_{\pa E}(x) \, dx \leq \delta\, |G \Delta G'| .
\end{equation} 
By the minimality of $\hat F$ combined with \eqref{troncata_Lip} and \eqref{troncata_L2_Lip}, we have
\begin{equation}\label{troncata_min_vinc}
	P(\hat F) \leq P(G)+ \Lambda_2 (L_E+\delta)\, |G \Delta \hat F| \qquad \text{for every } G \in \mathcal{A}_\delta.
\end{equation}
Now let $G \subset \R^3$ be an arbitrary set of finite perimeter and let $E_{\pm \delta}$ be the sets defined in \eqref{eq:minkowski_sum}. We set $\tilde G:= (G \cap E_\delta) \cup E_{-\delta}$. Then $\tilde G \in \mathcal{A}_\delta$ and, applying \eqref{eq:minkowski_ineq} twice, we get
\begin{equation}\label{09_il_paradosso_rosso}
	P(\tilde G) \leq P(G)+ \Lambda_0 \big( |G \setminus E_\delta| + |E_{-\delta} \setminus G| \big) = P(G)+ \Lambda_0 |G \Delta \tilde G| .
\end{equation}
Moreover, since $E_{-\delta} \subset \hat F \subset E_\delta$, we obtain
\begin{equation}\label{09_ci_chiamano}
	 |G \Delta \tilde G| \leq |G \Delta \hat F|,\qquad |\tilde G \Delta \hat F| \leq  |G \Delta \hat F|.
\end{equation}
Therefore, combining \eqref{troncata_min_vinc} (with $G$ replaced by $\tilde G$), \eqref{09_il_paradosso_rosso} and \eqref{09_ci_chiamano}, we deduce
\[
P(\hat F) \leq P(G)+ \Lambda_3 |G \Delta \hat F|, \qquad \Lambda_3:= \Lambda_0+  \Lambda_2 (L_E+1),
\]
for every set of finite perimeter $G \subset \R^3$. Note that $\Lambda_3$ does not depend on $\delta$.

We now apply Lemma~\ref{lem:omega-mini} with $\Lambda= \Lambda_3$, $\alpha=0$, $\varepsilon= \bar{\delta}/2$ and a fixed $\gamma \in (0,\frac12)$, and we obtain a constant $\delta_0>0$ depending only on $r_0,R_0$ and $K_0$. We now fix $\delta< \min\{ \delta_0,1,\frac{r_0}{4}, \bar \delta\}$. Then $\hat F \Delta E \subset {\rm cl}(\mathcal{I}_\delta(\pa E)) \subset \mathcal{I}_{\delta_0}(\pa E)$, and thus, by Lemma~\ref{lem:omega-mini}, $\pa \hat F$ is a normal graph over $\pa E$ with height function $\psi \in C^{1,\gamma}(\pa E)$ satisfying $\| \psi \|_{C^{1}(\pa E)} \leq \bar \delta/2$. Hence, by \eqref{troncata_step1} applied to $\hat F$ and by the minimality of $\hat F$, we get
\begin{equation}\label{troncata_vincolata}
	P(E) \leq P(\hat F)+ \Lambda_2 \big( d^L_{H^{-1}}(\hat F,E)+ \D(\hat F) \big)= \mathcal{J}(\hat F) \leq \mathcal{J}(G),
\end{equation}
for every $G\in\mathcal A_\delta$. In other words, $E$ is a minimizer of $\mathcal{J}$ in $\mathcal{A}_\delta$.

 \textit{Step 3:} Let $F \subset \R^3$ be a set of finite perimeter with $|F |<+\infty$. We may assume that $\D(F)<+\infty$, since otherwise \eqref{eq:geometric_troncata} is trivial. We set $\tilde F:= (F \cap E_\delta) \cup E_{-\delta} \in \mathcal{A}_\delta$. Since $|\{d_E=\pm\delta\}|=0$, up to sets of measure zero we have the disjoint decomposition
\[
F \Delta E = \big( \tilde F \Delta E \big) \cup \big( F \Delta \tilde F \big), \qquad \tilde F \Delta E= (F \Delta E) \cap \mathcal{I}_\delta(\pa E), \qquad F \Delta \tilde F= (F \Delta E) \setminus \mathcal{I}_\delta(\pa E) .
\]
Combining this with the fact that $\mathrm{dist}_{\pa E}(x) \geq \delta$ for every $x \in F \Delta \tilde F$, we deduce
\begin{equation}\label{troncata_taglio}
	\D(F)= \D(\tilde F)+ \int_{F \Delta \tilde F} \mathrm{dist}_{\pa E}(x)\, dx \geq \D(\tilde F)+ \delta\, |F \Delta \tilde F| .
\end{equation}
Using \eqref{troncata_vincolata} with $G= \tilde{F}$, together with \eqref{eq:minkowski_ineq} (applied twice as in Step 2), \eqref{troncata_Lip} and \eqref{troncata_taglio}, we get
\[
\begin{split}
	P(E) & \leq P(\tilde F)+ \Lambda_2 \big( d^L_{H^{-1}}(\tilde F,E)+ \D(\tilde F) \big)\\
	& \leq P(F)+ \Lambda_2\, d^L_{H^{-1}}(F,E)+ (\Lambda_0+ \Lambda_2 L_E)\, |F \Delta \tilde F| + \Lambda_2\, \D(\tilde F) \\
	& \leq P(F)+ \Lambda_2\, d^L_{H^{-1}}(F,E)+ \Lambda_2\, \D(\tilde F) + \frac{\Lambda_0+ \Lambda_2 L_E}{\delta} \big( \D(F)- \D(\tilde F) \big) \\
	& \leq P(F)+ \bar \Lambda \big( d^L_{H^{-1}}(F,E)+ \D(F) \big),
\end{split}
\]
where $\bar \Lambda:= \max\{1, \Lambda_2, (\Lambda_0+\Lambda_2 L_E)/\delta \}$ depends only on $r_0,R_0$ and $K_0$. Recalling that $\D(F)= \frac12 d^2_{L^2}(F,E)$, this proves \eqref{eq:geometric_troncata} with $\Lambda:= \bar \Lambda$. Finally, setting $\delta_1:= \bar \delta$, if $F$ is as in the second part of the claim, then $F$ satisfies the assumptions of Step 1, and thus, since $\bar \Lambda \geq \Lambda_2$, \eqref{eq:geometric_troncata_grafico} follows from \eqref{troncata_step1}.

\textit{Step 4:} We now conclude the proof of the proposition. Let $\Lambda$ be the constant given by the claim, and let $F \Subset \R^3$ be a set of finite perimeter. Since $F$ is bounded, by \eqref{eq:geometric_troncata} with $L=L_E$ and by \eqref{troncata_minore} we get
	\[
	P(E) \leq P(F)+  \Lambda \, d^{L_E}_{H^{-1}}(F,E)+ \frac{ \Lambda}{2}\, d^2_{L^2}(F,E) \leq P(F)+ \Lambda \, d_{H^{-1}}(F,E)+  \Lambda\, d^2_{L^2}(F,E) ,
	\]
	which is the desired inequality.
\end{proof}
\subsection{First regularity estimate}
 In this subsection we prove the first regularity estimates for the minimizers of problem \eqref{forse_la_bruma}, under suitable regularity assumptions on the set $E$. We begin with an important consequence of Proposition~\ref{prop:geometric_troncata}.

\begin{lemma}\label{lemma:stima_minimi_h}
	Let $E \subset B_{R_0} \subset \R^3$ be a $C^2$-regular set satisfying the \textsc{UBC} with radius $r_0$ and such that $\| H_E \|_{H^2(\pa E)} \leq K_0$. Let $h>0$ and let $F$ be a minimizer of \eqref{forse_la_bruma}. Then
	\begin{equation}\label{stima_minimi_h}
		d_{H^{-1}}(F,E) \leq C h \qquad \text{and} \qquad d^2_{L^2}(F,E) \leq C h,
	\end{equation}
	where $C>0$ is a constant depending only on $r_0$, $R_0$ and $K_0$.
\end{lemma}
\begin{proof}
	Let $\Lambda=\Lambda(r_0,R_0,K_0)$ be the constant given by Proposition~\ref{prop:geometric_troncata}. Since $F \Subset \R^3$, combining the minimality of $F$ with Proposition~\ref{prop:geometric_troncata}, we obtain
	\begin{equation}
		\begin{split}
			P(F)+ \frac{1}{2h}d_{H^{-1}}^2(F,E)+ \frac{1}{4h}d^4_{L^2}(F,E) &= \mathcal{F}_h(F,E) \leq \mathcal{F}_h(E,E) = P(E) \\
			& \leq P(F)+\Lambda \, d_{H^{-1}}(F,E)+ \Lambda\, d^2_{L^2}(F,E).
		\end{split}
	\end{equation}
Hence, using Young's inequality in the form $\Lambda a \leq \frac{a^2}{4h}+ \Lambda^2 h$ and $\Lambda b \leq \frac{b^2}{8h}+ 2\Lambda^2 h$ with $a= d_{H^{-1}}(F,E)$ and $b= d^2_{L^2}(F,E)$, we get
\[
\frac{1}{4h}d_{H^{-1}}^2(F,E)+ \frac{1}{8h}d^4_{L^2}(F,E) \leq 3 \Lambda^2 h,
\]
which immediately yields \eqref{stima_minimi_h} with $C:= 2\sqrt{6}\, \Lambda$.
\end{proof}
The next result is a weak form of \cite[Proposition 3.1]{JN} in our setting.
\begin{proposition}\label{prop:vicinanza_Linfty}
	Let $E \subset B_{R_0} \subset \R^3$ be a $C^2$-regular set satisfying the \textsc{UBC} with radius $r_0$ and such that $\| H_E \|_{H^2(\pa E)} \leq K_0$. Then for every $\varepsilon>0$ there exists $h_0=h_0(r_0,R_0,K_0,\varepsilon)>0$ such that, for every $h \in (0,h_0]$ and every minimizer $F$ of \eqref{forse_la_bruma}, we have
	\begin{equation}\label{vicinanza_Linfty}
		\sup_{F \Delta E} |d_E| \leq \varepsilon .
	\end{equation}
\end{proposition}
\begin{proof}
	Throughout the proof, $C>0$ denotes a constant depending only on $r_0,R_0$ and $K_0$ (and not on $\varepsilon$ and $h$), whose value may change from line to line. Without loss of generality, we may assume that $\pa E$ is connected, the general case being analogous.  We denote by $c_3>0$ the constant in the isoperimetric inequality. We set
	\begin{equation}\label{vic_def_delta}
		\delta:= \frac{r_0}{24}.
	\end{equation}Without loss of generality we may assume that $\varepsilon \leq \min \{  \delta, 1\}$. We begin with two simple observations. Since $E$ satisfies the \textsc{UBC} with radius $r_0$, it contains a ball of radius $r_0$. Hence, by the isoperimetric inequality, we have $\mathcal{H}^2(\pa E) \geq c_3 (4 \pi r_0^3/3)^{2/3}$. Therefore, we set
	\begin{equation}\label{vic_c0}
		c_0:= \frac{c_3}{4} \Big( \frac{4 \pi r_0^3}{3} \Big)^{2/3}, \qquad \text{so that} \qquad \frac14 \mathcal{H}^2(\pa E) \geq c_0 .
\end{equation} For $t \in (-r_0,r_0)$ we set $\Phi_t(y):= y+ t \nu_E(y)$ for $y \in \pa E$, and we recall that $J_{\pa E} \Phi_t=(1+t\kappa_1)(1+t\kappa_2)$, where $\kappa_1,\kappa_2$ are the principal curvatures of $\pa E$, which satisfy $|\kappa_j| \leq 1/r_0$ by the \textsc{UBC}. Since $3\delta = r_0/8$, for every $y \in \pa E$ and $t \in (-3\delta,3\delta)$ we have
\begin{equation}\label{vic_jac}
\frac12 \leq \frac{49}{64} \leq J_{\pa E}\Phi_t(y) \leq \frac{81}{64} \leq 2, \quad
|\pa_t J_{\pa E}\Phi_t(y)| = \big|\kappa_1(1+t\kappa_2)+\kappa_2(1+t\kappa_1)\big| \leq \frac{2}{r_0}\Big(1+\frac{3\delta}{r_0}\Big) \leq \frac{9}{4r_0}.
\end{equation}	Let $h>0$ and let $F$ be a minimizer of \eqref{forse_la_bruma}. We recall that $F=F^{(1)}$ by our convention \eqref{021126form2}. As in the proof of Lemma~\ref{lemma:stima_minimi_h}, we have $P(F) \leq P(E)$ and $d_{H^{-1}}(F,E)<+\infty$, and thus $|F|=|E|$ by Lemma~\ref{1610erto_muro}. Moreover, by Lemma~\ref{lemma:stima_minimi_h}, there exists $C_1=C_1(r_0,R_0,K_0) \geq 1$ such that
	\begin{equation}\label{vic_lemma44}
		d_{H^{-1}}(F,E) \leq C_1 h, \qquad D_F:= \frac12 d^2_{L^2}(F,E)= \int_{F \Delta E} \mathrm{dist}_{\pa E}(x)\, dx \leq C_1 h .
	\end{equation}
	We set $\alpha_1:= |F \setminus E_{\varepsilon/2}|$ and $\alpha_2:= |E_{-\varepsilon/2} \setminus F|$. Since these two sets are disjoint, contained in $F \Delta E$, and $\mathrm{dist}_{\pa E} \geq \varepsilon/2$ on both of them, by the very definition of $D_F$ and by \eqref{vic_lemma44} we get
	\begin{equation}\label{vic_alpha}
		\alpha_1+\alpha_2 \leq \frac{2D_F}{\varepsilon} \leq \frac{2C_1 h}{\varepsilon} .
	\end{equation}
	In the following, we assume that $h \leq h_0$, where $h_0=h_0(r_0,R_0,K_0,\varepsilon)>0$ will be chosen at the end of the proof and satisfies
\begin{equation}\label{vic_h0_1}
		h_0 \leq \min \left\{\frac{1}{C_1},  \frac{\varepsilon^4}{2C_1} \Big( \frac{c_3}{48}\Big)^3, \frac{\varepsilon c_0 \delta}{8 C_1} \right\} .
	\end{equation}
	In particular, by \eqref{vic_lemma44} and \eqref{vic_alpha}, we have $D_F \leq 1$ and $\alpha_1 + \alpha_2 \leq (c_3\varepsilon/48)^3 \leq 1$.  We now divide the proof into several steps.

	\textit{Step 1: Choice of the cutting levels.} Applying Lemma \ref{lemma_troncamento} we get $\sigma \in [\varepsilon/2, \varepsilon]$ such that
	\begin{equation}\label{vic_taglio_esterno}
		P(F \cap E_\sigma) \leq P(F)- \frac{c_3}{2}\, m_1^{2/3}
	\end{equation}
	and $P(F; \pa E_\sigma)=0$, where $m_1:=| F \setminus E_\sigma |$. Again using Lemma \ref{lemma_troncamento} we find $\sigma' \in [\varepsilon/2, \varepsilon]$ such that $P(F\cap E_\sigma; \pa E_{-\sigma'})=P(F; \pa E_{-\sigma'})=0$ and, setting $m_2:= \vert E_{-\sigma'} \setminus F \vert \leq \alpha_2$,
	\begin{equation}\label{041126_fffffsssss}
		P\big( ( F \cap E_\sigma ) \cup E_{-\sigma'} \big) \leq P( F \cap E_\sigma )- \frac{c_3}{2}\, m_2^{2/3}.
	\end{equation}
	We set
	\begin{equation}\label{CCCP_fedeli_alla_linea}
		G:= (F \cap E_\sigma) \cup E_{-\sigma'}, \qquad m:= m_1+m_2 .
	\end{equation}
	Combining \eqref{vic_taglio_esterno}, \eqref{041126_fffffsssss} and $m^{2/3} \leq m_1^{2/3}+m_2^{2/3}$ with \eqref{vic_alpha} and \eqref{vic_h0_1}, we obtain
	\begin{equation}\label{vic_G}
		P(G) \leq P(F)- \frac{c_3}{2}\, m^{2/3}, \qquad m \leq \alpha_1+\alpha_2 \leq \frac{2C_1 h}{\varepsilon} \leq \min\Big\{1, \frac{c_0 \delta}{4}\Big\} .
	\end{equation}
	Moreover, since $\varepsilon \leq 2 \delta$, by construction we have
	\begin{equation}\label{vic_G_tubo}
		E_{-2\delta} \subset E_{-\sigma'} \subset G \subset E_\sigma \subset E_{2\delta}, \qquad G \Delta F = (F \setminus E_\sigma) \cup (E_{-\sigma'} \setminus F), \qquad G \Delta E= (F \Delta E) \setminus (G \Delta F).
	\end{equation}
	In particular, $\frac12 d^2_{L^2}(G,E) \leq D_F$ and, since $|F|=|E|$, we have $|G|-|E|= m_2-m_1$.

	We now observe that, in order to prove \eqref{vicinanza_Linfty}, it is enough to show that $m=0$. Indeed, by Lemma~\ref{lemma_quasi_minimo}, $F=F^{(1)}$ is an open $C^{1,\alpha}$-regular set. If $m=0$, then $|F \setminus E_\sigma|=0$ and $|E_{-\sigma'} \setminus F|=0$. Since $F$ is open, the first condition gives $F \subset \overline{E_\sigma} = \{ d_E \leq \sigma\}$. The second condition implies that $E_{-\sigma'} \subset F$.  Hence $F \Delta E \subset \{ -\sigma' \leq d_E \leq \sigma\}$ and, since $\sigma,\sigma' \leq \varepsilon$, \eqref{vicinanza_Linfty} follows. Therefore, from now on we argue by contradiction and assume that $m>0$.\\
	\textit{Step 2: Volume fixing and energy estimates.}\\
	\textit{Volume fixing.}
	
	Thanks to the regularity assumptions on $E$, and following the strategy of the proof of \cite[Proposition 3.1]{JN}, we have the following:
	\begin{itemize}
		\item if $m_1 \geq m_2$, there exists $t \in [-\sigma',0]$ such that $|E_t \setminus F|=m_1$;
		\item if $m_1 < m_2$, there exists $t \in [0,\sigma]$ such that $|F \setminus E_t|=m_2$.
	\end{itemize}
	We then define
	\[
	G':=  \begin{cases} G \cup E_t & \text{if } m_1 \geq m_2, \\ G \cap E_t & \text{if } m_1<m_2. \end{cases}
	\]
	It is easy to check that $|G'|=|F|=|E|$, $G' \Delta E \subset F \Delta E$, $G' \Delta G \subset \{-\sigma' \leq d_E < \sigma\}$ and $|G' \Delta G|= \big||G|-|E|\big|=|m_1-m_2| \leq m$.\\
	\textit{Estimate of the perimeter.}

	Since $|t| \leq \varepsilon < r_0/2$, by \eqref{eq:minkowski_ineq} with $s=t$ (compare with \cite[Equation (3.8)]{JN}) we get $P(G') \leq P(G)+ \Lambda_0\, |G' \Delta G| \leq P(G)+ \Lambda_0\, m$.\\
	\textit{Variation of the function $\xi_{\cdot,E}$.}

	We set $\nu:= \xi_{G',E}- \xi_{G,E}$. Recall that $\xi_{R,E}= \eta_{R \setminus E}- \eta_{E \setminus R}$ for every Borel set $R \subset \R^3$, and that $\eta$ is additive on disjoint sets (see \eqref{19102026form1} and the subsequent remarks). Since $G' \Delta G \subset E \setminus G$ if $m_1 \geq m_2$, and $G' \Delta G \subset G \setminus E$ if $m_1<m_2$, we deduce that $\nu= \pm\, \eta_{G' \Delta G}$. Hence, by \eqref{vic_jac}, we get $|\nu| \leq \int_{-\sigma'}^{\sigma} J_{\pa E}\Phi_s\, ds \leq 4\varepsilon \leq 4$ on $\pa E$. Moreover, $\int_{\pa E}|\nu|\, d\mathcal{H}^2=|G' \Delta G| \leq m$.

	Summarizing, we have
	\begin{equation}\label{vic_G'}
		\begin{gathered}
			|G'|=|E|, \qquad E_{-\sigma'} \subset G' \subset E_{\sigma}, \qquad P(G') \leq P(G)+ \Lambda_0\, m, \qquad G' \Delta E \subset F \Delta E, \\
			\xi_{G',E}- \xi_{G,E}= \nu, \qquad |\nu| = \eta_{G' \Delta G} \leq 4 \ \text{ on } \pa E, \qquad \| \nu \|_{L^1(\pa E)} \leq m .
		\end{gathered}
	\end{equation}
\textit{Estimate of the $H^{-1}$-term.}

	We set $\psi:= \xi_{G',E}- \xi_{F,E}$. We recall that $\xi_{R,E}= \eta_{R \setminus E}- \eta_{E \setminus R}$ for every Borel set $R \subset \R^3$, where $\eta_A$ is defined in \eqref{19102026form1}. It is easy to check that $\xi_{G,E}= \xi_{F,E} - \eta_{F \setminus E_\sigma}+ \eta_{E_{-\sigma'} \setminus F}$. By this combined with \eqref{vic_G'}, we have
	\begin{equation}\label{quella_Roma_del_COMI}
		\psi = \nu - \eta_{F \setminus E_\sigma}+ \eta_{E_{-\sigma'} \setminus F} \qquad \text{on } \pa E,
	\end{equation}
	and $\int_{\pa E} \psi \, d\mathcal{H}^2=0$, since $|G'|=|F|=|E|$.  We start with the following observation. Let $\varphi \in L^\infty(\pa E)$ be such that $\varphi \geq 0$, $\int_{\pa E} \varphi\, d\mathcal{H}^2 \leq \mu$ and $\|\varphi\|_{L^\infty(\pa E)} \leq M$. Using $\int_{\pa E} \varphi^{64/63}\, d\mathcal{H}^2 \leq M^{1/63} \mu$, combined with H\"older's inequality and the Sobolev embedding theorem, we get
	\begin{equation}\label{vic_theta}
		\int_{\pa E} |f| \varphi\, d\mathcal{H}^2 \leq \|f\|_{L^{64}(\pa E)}\, \|\varphi\|_{L^{64/63}(\pa E)} \leq C M^{1/64}\, \mu^{63/64}\, \|f\|_{H^1(\pa E)} \qquad \text{for every } f \in H^1(\pa E).
	\end{equation}
	We now estimate separately the three terms on the right-hand side of \eqref{quella_Roma_del_COMI}. Let $f \in H^1(\pa E)$.\\
	\textit{Estimate of $\eta_{E_{-\sigma'}\setminus F}$.}

	If $y \in \pa E$, $t \in \mathcal{N}_y(E)$ and $y+t\nu_E(y) \in E_{-\sigma'} \setminus F \subset E \subset B_{R_0}$, then $|t| \leq 2R_0$. Hence, by \eqref{peso_bound}, $\| \eta_{E_{-\sigma'}\setminus F} \|_{L^\infty(\pa E)} \leq C$. Since moreover $\int_{\pa E} \eta_{E_{-\sigma'}\setminus F}\, d\mathcal{H}^2 = m_2$, and $m_2 \leq m \leq 1$, by \eqref{vic_theta} we get
	\begin{equation}\label{me_ne_andavo_da_quella}
		\int_{\pa E} |f|\, \eta_{E_{-\sigma'} \setminus F}\, d\mathcal{H}^2 \leq C m_2^{63/64} \|f\|_{H^1(\pa E)} \leq C m^{7/8} \|f\|_{H^1(\pa E)} .
	\end{equation}
	\textit{Estimate of $\eta_{F \setminus E_\sigma}$.}

	We set $G_{-1}:= (F \setminus E_\sigma) \cap \{ \mathrm{dist}_{\pa E}<1\}$ and, for $j \geq 0$, $G_j:= (F \setminus E_\sigma) \cap \{ 2^j \leq \mathrm{dist}_{\pa E}< 2^{j+1}\}$, and $\mu_j:= |G_j|$ for $j \geq -1$. Since $F$ is bounded, only finitely many $G_j$ are nonempty. Since $G_j \subset F \Delta E$ and $\mathrm{dist}_{\pa E} \geq 2^j$ on $G_j$, we have $2^j \mu_j \leq D_F \leq 1$ for every $j \geq 0$. Moreover, since $\mathrm{dist}_{\pa E}(y+t\nu_E(y))=|t|$ for every $y \in \pa E$ and $t \in \mathcal{N}_y(E)$, by \eqref{peso_bound} we get $\| \eta_{G_{-1}} \|_{L^\infty(\pa E)} \leq (1+1/r_0)^2 \leq C$ and $\| \eta_{G_j} \|_{L^\infty(\pa E)} \leq 2^j ( 1+ 2^{j+1}/r_0)^2 \leq C 8^j$ for every $j \geq 0$. Summarizing, we have for every $j \geq 0$
	\begin{equation}
		\sum_{j=-1}^\infty \mu_j = m_1 \leq 1, \qquad \| \eta_{G_{-1}} \|_{L^\infty(\pa E)} \leq C, \qquad \mu_j \leq D_F\, 2^{-j} \leq 2^{-j} \ \text{ and } \ \| \eta_{G_j} \|_{L^\infty(\pa E)} \leq C 8^j .
	\end{equation}
	Therefore, applying \eqref{vic_theta} with $\varphi= \eta_{G_j}$, $\mu=\mu_j$ and $M= C 8^{\max\{j,0\}}$, and writing $\mu_j^{63/64}= \mu_j^{7/8}\, \mu_j^{7/64}$ with $\mu_j \leq m_1$ for every $j \geq -1$ and $\mu_j^{7/64} \leq 2^{-7j/64}$ for every $j \geq 0$, we deduce
	\begin{equation}\label{Il_core_de_Roma}
		\begin{split}
			\int_{\pa E} |f|\, \eta_{F \setminus E_\sigma}\, d\mathcal{H}^2 & \leq \sum_{j \geq -1} \int_{\pa E} |f|\, \eta_{G_j}\, d\mathcal{H}^2 \leq C \|f\|_{H^1(\pa E)} \Big( \mu_{-1}^{63/64} + \sum_{j \geq 0} 8^{j/64}\, \mu_j^{63/64} \Big) \\
			& \leq C \|f\|_{H^1(\pa E)}\, m_1^{7/8} \Big( 1+ \sum_{j \geq 0} 2^{\frac{3j}{64}}\, 2^{-\frac{7j}{64}} \Big) \leq C m^{7/8} \|f\|_{H^1(\pa E)} .
		\end{split}
	\end{equation}
	\textit{Estimate of $\nu$.}

	By \eqref{vic_G'} we have $|\nu| \leq 4$ on $\pa E$ and $\int_{\pa E} |\nu|\, d\mathcal{H}^2 \leq m$. Therefore, applying \eqref{vic_theta} with $\varphi= |\nu|$, $\mu=m$ and $M=4$, and using $m \leq 1$, we get
	\begin{equation}\label{Mamma_Roma_Addio}
		\int_{\pa E} |f|\, |\nu|\, d\mathcal{H}^2 \leq C m^{63/64} \|f\|_{H^1(\pa E)} \leq C m^{7/8}\|f\|_{H^1(\pa E)}.
	\end{equation}
	\textit{Conclusion of the estimate of the $H^{-1}$-term.}

	Let $f \in H^1(\pa E)$ with $\| \nabla_{\pa E} f \|_{L^2(\pa E)} \leq 1$, and with zero average. Since $\int_{\pa E} \psi \, d\mathcal{H}^2 =0$, by \eqref{quella_Roma_del_COMI}, \eqref{me_ne_andavo_da_quella}, \eqref{Il_core_de_Roma} and \eqref{Mamma_Roma_Addio}, we get
	\begin{equation}\label{Mozzarelle_Maritozzi}
		\| \psi \|_{H^{-1}(\pa E)} \leq C m^{7/8}.
	\end{equation}
	As a consequence,
	\begin{equation}\label{vic_H-1}
		\begin{split}
			\frac{1}{2h}\big( d^2_{H^{-1}}(G',E)- d^2_{H^{-1}}(F,E) \big)& \leq \frac{1}{2h} \big( \| \psi \|_{H^{-1}(\pa E)}^2 + 2 C_1 h\, \| \psi \|_{H^{-1}(\pa E)} \big) \\
			& \leq \frac{C}{h} \big( m^{\frac{7}{4}}+ h\, m^{\frac{7}{8}} \big) = C \Big( m^{\frac{3}{4}}\, \frac{m}{h} + m^{\frac{7}{8}} \Big) \leq \frac{C}{\varepsilon}\, m^{\frac{3}{4}},
		\end{split}
	\end{equation}
	where in the first inequality we used \eqref{d_H-1_norma_duale}, the triangle inequality and \eqref{vic_lemma44}, in the second one we used \eqref{Mozzarelle_Maritozzi}, and in the last one we used that $m/h \leq 2C_1/\varepsilon$ by \eqref{vic_G}, together with $m \leq 1$ and $\varepsilon \leq 1$.\\
	\textit{Estimate of the $L^2$-term.}

	We set $D_{G'}:= \frac{1}{2}d_{L^2}^2(G',E)$. By \eqref{vic_G'} we have $G' \Delta E \subset F \Delta E$, and thus, by the very definition of $D_F$ (see \eqref{vic_lemma44}),
	\[
	D_{G'}= \int_{G' \Delta E} \mathrm{dist}_{\pa E}(x)\, dx \leq \int_{F \Delta E} \mathrm{dist}_{\pa E}(x)\, dx = D_F .
	\]
	Since $\frac{1}{4h} d^4_{L^2}(\cdot,E)= \frac{1}{h} \big(\frac12 d^2_{L^2}(\cdot,E)\big)^2$, we deduce that the $L^2$-term does not increase, namely
	\begin{equation}\label{vic_L2}
		\frac{1}{4h} \big( d^4_{L^2}(G',E)- d^4_{L^2}(F,E) \big) = \frac{(D_{G'}-D_F)(D_{G'}+D_F)}{h} \leq 0 .
	\end{equation}

	\textit{Step 3: Conclusion.} Since $G'$ is a bounded set of finite perimeter, it is an admissible competitor in \eqref{forse_la_bruma}, and thus, by the minimality of $F$, we have $\mathcal{F}_h(F,E) \leq \mathcal{F}_h(G',E)$. Hence, by \eqref{vic_G}, \eqref{vic_G'}, \eqref{vic_H-1} and \eqref{vic_L2}, and using that $m \leq m^{7/8} \leq m^{3/4}$ (since $m \leq 1$) and $\varepsilon \leq 1$, we get
	\[
	P(F) \leq P(G')+ \frac{C}{\varepsilon}\, m^{3/4} \leq P(F)- \frac{c_3}{2}\, m^{2/3}+ \frac{C_2}{\varepsilon}\, m^{3/4},
	\]
	for a constant $C_2=C_2(r_0,R_0,K_0)$. Since $m>0$, this implies that $c_3 \varepsilon \leq 2 C_2\, m^{1/12}$, and thus, by \eqref{vic_G},
	\begin{equation}\label{siamo_solo_noi_0511}
		\Big( \frac{c_3 \varepsilon}{2C_2} \Big)^{12} \leq m \leq \frac{2C_1 h}{\varepsilon} .
	\end{equation}
	We now choose $h_0=h_0(r_0,R_0,K_0,\varepsilon) \in (0,1]$ such that \eqref{vic_h0_1} holds and
	\[
	\frac{2C_1 h_0}{\varepsilon} < \Big( \frac{c_3 \varepsilon}{2C_2} \Big)^{12} .
	\]
	Then \eqref{siamo_solo_noi_0511} cannot hold for $h \leq h_0$, a contradiction. Hence $m=0$, and \eqref{vicinanza_Linfty} follows from the reduction made at the end of Step 1.
\end{proof}
In the next proposition we show that, for $h$ small enough, every minimizer of \eqref{forse_la_bruma} is an almost minimizer of the perimeter, with constants independent of $h$.
\begin{proposition}\label{prop:lambda_min_uniforme}
	Let $E \subset B_{R_0} \subset \R^3$ be a $C^2$-regular set satisfying the \textsc{UBC} with radius $r_0$ and such that $\| H_E \|_{H^2(\pa E)} \leq K_0$. Let $\alpha \in (0,\frac13)$. Then there exist $h_0>0,\, \delta>0$ and $\Lambda>0$, depending only on $r_0$, $R_0$, $K_0$ and $\alpha$, such that, for every $h \in (0,h_0]$, every minimizer $F$ of \eqref{forse_la_bruma} is a $(\Lambda,\alpha,+\infty)$-minimizer of the perimeter.
	Moreover, $\pa F$ is a normal graph over $\pa E$ with height function $\psi \in C^{1,\gamma}(\pa E)$ satisfying $ \| \psi \|_{C^{1,\gamma}(\pa E)} \leq \delta$, where $\gamma:= \frac{99}{100} \min\{ \frac12, \frac12-\frac{3\alpha}{2} \}$.
\end{proposition}
\begin{proof}
Throughout the proof, $C>0$ denotes a constant depending only on $r_0$, $R_0$, $K_0$ and $\alpha$ (and not on $h$ and $\delta$), whose value may change from line to line. Without loss of generality, we may assume that $\pa E$ is connected, the proof in the general case being very similar. Let $\alpha \in (0,\frac{1}{3})$ be as in the statement, and set $p:= 1/\alpha \in (3,+\infty)$.
Let $h>0$ and let $F$ be a minimizer of \eqref{forse_la_bruma}. We divide the proof into three steps.\\
\textit{Step 1:} Let $\delta \in (0,\frac{r_0}{8}]$. In this step we assume that
\begin{equation}\label{lmu_vincolo}
	F \Delta E \subset {\rm cl} \big( \mathcal{I}_{\delta}(\pa E) \big).
\end{equation}
\textit{Claim:} There exists $\Lambda_2=\Lambda_2(r_0,R_0,K_0,\alpha)>0$, independent of $h$ and $\delta$, such that $F$ is a constrained $(\Lambda_2,\alpha)$-minimizer of the perimeter, in the sense of Definition~\ref{def:constr-lambda-mini}, with respect to $E$ and $\delta$.

Let $G \subset \R^3$ be a set of finite perimeter such that $G \Delta F \subset {\rm cl} ( \mathcal{I}_{\delta}(\pa E) )$ and $|G|=|F|$, and set $m:= |G \Delta F|$. We may assume that $m>0$.  By Lemma~\ref{1610erto_muro}, we have $d_{H^{-1}}(G,E) < + \infty$ and, if $\xi_{G,E} \not \equiv 0$, the supremum in \eqref{the_King_is_gone} is attained by $f_G:= v_{G,E}/\| \nabla_{\pa E} v_{G,E}\|_{L^2(\pa E)}$, where $v_{G,E}$ is the solution of \eqref{eqv} (with $F$ replaced by $G$); the function $f_G$ has zero average on $\pa E$ and satisfies $\| \nabla_{\pa E} f_G \|_{L^2(\pa E)}=1$. If instead $\xi_{G,E} \equiv 0$, then $d_{H^{-1}}(G,E)=0$ and we set $f_G:=0$. We observe that, by the Sobolev embedding theorem combined with the Poincar\'e inequality, we have
\begin{equation}\label{10_11_2026_emilia_paranoica}
	\| f_G \|_{L^p(\pa E)} \leq C. 
\end{equation}
Moreover, by the coarea formula, arguing as in \eqref{20102026_Form1} and using \eqref{peso_bound},  \eqref{10_11_2026_emilia_paranoica}, we obtain
\[
\int_{\mathcal{I}_\delta(\pa E)} |f_G \circ \pi_{\pa E}|^p \, dx = \int_{\pa E} |f_G(y)|^p \int_{-\delta}^{\delta} \big(1+tH_E(y)+t^2K_E(y)\big)\, dt\, d\mathcal{H}^2_y \leq 8 r_0 \| f_G \|^p_{L^p(\pa E)} \leq C .
\]
Combining this with the very definition of $d_{H^{-1}}(F,E)$ and $d_{H^{-1}}(G,E)$ (see \eqref{distaHakkamenouno}), we obtain
\begin{equation}\label{lmu_H-1}
	\begin{split}
		d_{H^{-1}}(G,E) -d_{H^{-1}}&(F,E) \\
		&\leq \int_{\R^3} f_G(\pi_{\pa E}(x)) \big( \chi_G(x)-\chi_E(x) \big)\, dx - \int_{\R^3} f_G(\pi_{\pa E}(x)) \big( \chi_F(x)-\chi_E(x) \big)\, dx \\
		&= \int_{\R^3} f_G(\pi_{\pa E}(x)) \big( \chi_G(x)-\chi_F(x) \big)\, dx \leq \| f_G \circ \pi_{\pa E} \|_{L^p(\mathcal{I}_\delta(\pa E))}\, m^{1-\frac1p} \leq C m^{1-\alpha} .
	\end{split}
\end{equation}
Furthermore, since $ \mathrm{dist}_{\pa E}(x) \leq \delta \leq r_0$ for every $ x\in G \Delta F$ and $m \leq C$, we have
\begin{equation}\label{lmu_L2}
	\frac{1}{2}d_{L^2}^2(G,E) - \frac{1}{2}d_{L^2}^2(F,E) \leq \int_{G \Delta F} \mathrm{dist}_{\pa E}(x)\, dx \leq \delta\, m \leq C m^{1-\alpha} .
\end{equation}
We now distinguish two cases. \\
\textit{Case 1: $m^{1-\alpha} \leq h$.} By the minimality of $F$ and by \eqref{stima_minimi_h}, we obtain
\begin{equation}
	\begin{split}
		P(F)-P(G) \leq\, & \frac{\big(d_{H^{-1}}(G,E) +d_{H^{-1}}(F,E) \big)\big(d_{H^{-1}}(G,E) -d_{H^{-1}}(F,E) \big)}{2 h}\\
		& \qquad +\frac{\big(d_{L^{2}}^2(G,E) +d_{L^{2}}^2(F,E) \big)\big(d_{L^{2}}^2(G,E) -d_{L^{2}}^2(F,E) \big)}{4 h}\\
		\leq\, & C \big(d_{H^{-1}}(G,E) -d_{H^{-1}}(F,E) \big)^+ + C \Big(\frac{1}{2}d_{L^{2}}^2(G,E) -\frac{1}{2}d_{L^{2}}^2(F,E) \Big)^+\\
		\leq\, & C| G \Delta F|^{1-\alpha},
	\end{split}
\end{equation}
where the first inequality follows from the minimality of $F$; in the second one we used the bounds $ d_{H^{-1}}(F,E) \leq Ch $ and $ d_{L^{2}}^2(F,E) \leq Ch $ given by \eqref{stima_minimi_h}, together with $ d_{H^{-1}}(G,E) \leq Ch $ and $ d_{L^{2}}^2(G,E) \leq Ch $, which are a consequence of \eqref{stima_minimi_h}, \eqref{lmu_H-1}, \eqref{lmu_L2} and the assumption $m^{1-\alpha} \leq h$; in the last one we used \eqref{lmu_H-1} and \eqref{lmu_L2}.\\
\textit{Case 2: $m^{1-\alpha} > h$.} Let $\Lambda_3=\Lambda_3(r_0,R_0,K_0)$ be the constant given by Proposition~\ref{prop:geometric_troncata}. Using first the minimality of $F$ against $E$ and then Proposition~\ref{prop:geometric_troncata} with $F$ replaced by $G$ (note that $G$ is bounded, since $G \Delta E \subset {\rm cl} ( \mathcal{I}_{\delta}(\pa E) )$ by \eqref{lmu_vincolo}), we obtain
\begin{equation}
	\begin{split}
		P(F) &\leq \mathcal{F}_h(F,E) \leq \mathcal{F}_h(E,E)= P(E) \leq P(G)+ \Lambda_3\, d_{H^{-1}}(G,E) + \Lambda_3\, d^2_{L^2}(G,E) \\
		& \leq P(G) + C | G \Delta F |^{1-\alpha},
	\end{split}
\end{equation}
where in the last inequality we have used the estimates
\[
d_{H^{-1}}(G,E) \leq C h + C m^{1-\alpha} \leq C m^{1-\alpha} \qquad \text{and} \qquad d^2_{L^2}(G,E) \leq C h + C m^{1-\alpha} \leq C m^{1-\alpha},
\]
which follow from \eqref{stima_minimi_h}, \eqref{lmu_H-1}, \eqref{lmu_L2} and the assumption $h < m^{1-\alpha}$. The claim follows by combining the two cases.\\
\textit{Step 2:} As in Step 1, we assume that \eqref{lmu_vincolo} holds for some $\delta \in (0,\frac{r_0}{8}]$. Since $| F |= |E |$, combining Step 1 with Lemma~\ref{lem:constraint-omega-mini} we deduce that $F$ is a $(\Lambda,\alpha,+\infty)$-minimizer of the perimeter, where $\Lambda:= \Lambda_1(\Lambda_2,r_0,R_0)$ and $\Lambda_1$ is the constant given by Lemma~\ref{lem:constraint-omega-mini}. We stress that $\Lambda$ depends only on $r_0$, $R_0$, $K_0$ and $\alpha$, and not on $h$ and $\delta$. \\
\textit{Step 3: Choice of $\delta$ and $h_0$.} We observe that, by the assumption $\| H_E\|_{H^2(\pa E)} \leq K_0$ and by standard elliptic regularity theory, $E$ is uniformly $C^{2,\frac12}$-regular with constants $r_0$ and $C_0=C_0(r_0,R_0,K_0)$. Let $\delta_0 \in (0,\frac{r_0}{2})$ be the constant given by Lemma~\ref{lem:omega-mini}, applied with $\beta=\frac12$, with $\Lambda$ and $\alpha$ as in Step 2, and with $\gamma= \frac{99}{100} \min\{ \frac12, \frac12-\frac{3\alpha}{2} \}$; note that $\delta_0$ depends only on $r_0$, $R_0$, $K_0$ and $\alpha$. We set
\begin{equation}\label{Bartali_11_11_26}
	\delta:= \min \Big\{ \frac{r_0}{8}, \delta_0 \Big\}.
\end{equation}
Let $h_0=h_0(r_0,R_0,K_0,\frac{\delta}{2})>0$ be given by Proposition~\ref{prop:vicinanza_Linfty} with $\varepsilon= \frac{\delta}{2}$. Then, by \eqref{vicinanza_Linfty}, for every $h \in (0,h_0]$ and every minimizer $F$ of \eqref{forse_la_bruma}, we have
\[
F \Delta E \subset \Big\{ x : \mathrm{dist}_{\pa E}(x) \leq \frac{\delta}{2} \Big\} \subset \mathcal{I}_\delta(\pa E) \subset \mathcal{I}_{\delta_0}(\pa E) .
\]
In particular, \eqref{lmu_vincolo} holds, and by Step 2 the set $F$ is a $(\Lambda,\alpha,+\infty)$-minimizer of the perimeter. Finally, since $F \Delta E \subset \mathcal{I}_{\delta_0}(\pa E)$, Lemma~\ref{lem:omega-mini} implies that $\pa F$ is a normal graph over $\pa E$ with height function $\psi \in C^{1,\gamma}(\pa E)$. Moreover, up to decreasing $\delta$ and applying Lemma~\ref{lem:omega-mini} again, we have $\| \psi \|_{C^{1,\gamma}(\pa E)} \leq \delta$. Since $\delta$, and hence $h_0$, depends only on $r_0$, $R_0$, $K_0$ and $\alpha$, the proof is complete.
\end{proof}
In the next lemma we prove a first regularity estimate for the minimizers of problem \eqref{forse_la_bruma}.
\begin{lemma}\label{lemma:prima_regolarita}
	Let $E \subset B_{R_0} \subset \R^3$ be a $C^5$-regular set satisfying the \textsc{UBC} with radius $r_0$ and such that $\| H_E \|_{H^2(\pa E)} \leq K_0$. Then there exist constants $h_0 \in (0,1]$ and $C_0>0$, depending only on $r_0$, $R_0$ and $K_0$, such that, for every $h \in (0,h_0]$, every minimizer $F$ of \eqref{forse_la_bruma} is $C^5$-regular, $\pa F$ is a normal graph over $\pa E$ with height function $\psi \in C^{1,\frac13}(\pa E)$, and the following estimates hold:
	\begin{equation}
		\label{eq:apriori-regular}
		\|\nabla_{\partial F} H_F\|_{L^2(\pa F)} \leq C_0, \qquad \|\psi\|_{H^1(\pa E)} \leq C_0 \sqrt{h} \qquad \text{and} \qquad \|\psi\|_{C^1(\pa E)} \leq C_0 h^{\frac{1}{9}}.
	\end{equation}
	Moreover, for every $\eps \in (0,\frac12)$ there exists a constant $C_\eps>0$, depending only on $\eps$, $r_0$, $R_0$ and $K_0$, such that $\|\psi\|_{L^\infty(\pa E)} \leq C_\eps h^{\frac{1}{2} -\eps}$.
\end{lemma}
\begin{proof}
	Throughout the proof, $C>0$ denotes a constant depending only on $r_0$, $R_0$ and $K_0$, whose value may change from line to line. As in the proof of Proposition~\ref{prop:lambda_min_uniforme}, we may assume that $\pa E$ is connected. We fix $\alpha= \frac{1}{100}$. By Proposition~\ref{prop:lambda_min_uniforme}, there exist $h_0>0$, $\delta>0$ (see formula \eqref{Bartali_11_11_26} and without loss of generality we can choose $ \delta < \delta_1$, where $\delta_1$ is the constant provided by the claim in the proof of Proposition~\ref{prop:geometric_troncata}, see \eqref{eq:geometric_troncata_grafico}) and $\Lambda>0$, depending only on $r_0$, $R_0$ and $K_0$, such that, for every $h \in (0,h_0]$, every minimizer $F$ of \eqref{forse_la_bruma} is a $(\Lambda,\frac{1}{100},+\infty)$-minimizer of the perimeter. Moreover, for every $h \in (0,h_0]$ and every minimizer $F$ of \eqref{forse_la_bruma}, $\pa F$ is a normal graph over $\pa E$ with height function $\psi \in C^{1,\frac13}(\pa E)$, that is,
	\begin{equation}\label{prima_reg_grafico}
		\pa F = \{ x + \psi(x)\nu_E(x) : x \in \pa E \}, \qquad \text{with} \qquad \|\psi\|_{C^{1,\frac13}(\pa E)} \leq \delta .
	\end{equation}
Now, combining \eqref{troncata_minore} and \eqref{stima_minimi_h}, we obtain
	\[
	\begin{split}
		\frac13\| \nabla_{\pa E} \psi \|_{L^2(\pa E)}^2 +P(E) & \leq P(F)+  \Lambda\, d^{L_E}_{H^{-1}}(F,E)+ \frac{\Lambda}{2}\, d^2_{L^2}(F,E) \\
		& \leq P(E) +  \Lambda\, d_{H^{-1}}(F,E)+ \frac{\Lambda}{2}\, d^2_{L^2}(F,E) \leq P(E)+ Ch.
	\end{split}
	\]
	This yields
	\[
	\|\nabla_{\pa E} \psi \|_{L^2(\pa E)} \leq C \sqrt{h}.
	\]
	Moreover, since $|\psi| \leq \delta$ on $\pa E$, arguing as in \eqref{troncata_L2} and using again \eqref{stima_minimi_h}, we get
	\[
	\frac14 \| \psi \|^2_{L^2(\pa E)} \leq \frac12 d^2_{L^2}(F,E) \leq Ch .
	\]
	Combining the last two estimates, we conclude that $\|\psi\|_{H^1(\pa E)} \leq C \sqrt{h}$.

	Now let $\eps \in (0,\frac12)$ and set $p:= \frac{2}{1-2\eps}>2$, so that $\frac1p= \frac12-\eps$. By the Sobolev embedding, by the bound $\|\psi\|_{C^1(\pa E)} \leq \delta$ given by \eqref{prima_reg_grafico} and by the $H^1$-estimate above, we get
	\[
	\|\psi\|_{L^\infty(\pa E)} \leq C_p \|\psi\|_{W^{1,p}(\pa E)}\leq C_p\|\psi\|_{C^1(\pa E)}^{\frac{p-2}{p}}\|\psi\|_{H^1(\pa E)}^{\frac{2}{p}}\leq C_\eps h^{\frac{1}{p}} = C_\eps h^{\frac12-\eps},
	\]
	where $C_\eps$ depends only on $\eps$, $r_0$, $R_0$ and $K_0$. Here, in the first inequality we have used the Sobolev embedding of $W^{1,p}(\pa E)$ into $L^\infty(\pa E)$, while the second inequality follows from
\[
\int_{\pa E} |\psi|^p+ |\nabla_{\pa E} \psi|^p \, d \mathcal{H}^2 \leq \|\psi\|_{C^1(\pa E)}^{p-2} \int_{\pa E} \psi^2+ |\nabla_{\pa E} \psi|^2 \, d \mathcal{H}^2 .
\]
	Next, by the interpolation inequality \eqref{eq:Holder-interpolate}, applied with $k=l=1$, $\alpha= \frac{1}{50}$ and $\beta= \frac13$, so that $\theta= \frac{153}{200}$, by \eqref{prima_reg_grafico} and by the previous estimate with $\eps= \frac{1}{50}$, we get
	\[
	\|\psi\|_{C^1(\pa E)} \leq \|\psi\|_{C^{1,\frac{1}{50}}(\pa E)} \leq C \|\psi\|_{C^{1,\frac13}(\pa E)}^{\frac{153}{200}}\, \|\psi\|_{L^\infty(\pa E)}^{\frac{47}{200}} \leq C h^{\frac{12}{25} \cdot \frac{47}{200}} = C h^{\frac{141}{1250}} \leq C h^{\frac{1}{9}} ,
	\]
	where in the last inequality we have used that $\frac{141}{1250}> \frac19$ and $h \leq 1$. Note that the bound $\|\psi\|_{C^{1,\frac13}(\pa E)} \leq C$ follows from \eqref{prima_reg_grafico}.

	We now turn to the regularity of $F$. Let $v_{F,E}$ be the solution of \eqref{eqv}. By Lemma~\ref{1610erto_muro}, we have
	\begin{equation}\label{prima_reg_norma_v}
		\| \nabla_{\pa E} v_{F,E} \|_{L^2(\pa E)} = d_{H^{-1}}(F,E).
	\end{equation}
	Since $F$ is $C^1$-regular and $\pa F \subset \mathcal{I}_{\delta}(\pa E)$, computing the first variation of $\mathcal{F}_h(\cdot,E)$ at $F$ along volume-preserving perturbations (see \cite{CFJKsd,Kub2026,KLMP2025}), we deduce that there exists a Lagrange multiplier $\lambda \in \R$ such that
	\begin{equation}
		\label{eq:Euler-Lagrange-1}
		H_F + \frac{1}{h}\, v_{F,E}\circ \pi_{\pa E} + \frac{d^2_{L^2}(F,E)}{h}\, d_E = \lambda \qquad \text{on } \pa F.
	\end{equation}
    Since $\pa F$ is a normal graph over $\pa E$, we have $\xi_{F,E}= \psi+ \frac{H_E}{2}\psi^2+ \frac{K_E}{3}\psi^3 \in C^{1,\frac13}(\pa E)$, and thus, since $E$ is $C^5$-regular, $v_{F,E} \in C^{3,\frac13}(\pa E)$ by the Schauder estimates applied to \eqref{eqv}. Hence, by elliptic regularity theory applied to equation \eqref{eq:Euler-Lagrange-1}, the set $F$ is $C^{3,\frac13}$-regular. Iterating this argument, we conclude that $F$ is $C^{5,\gamma}$-regular for every $\gamma \in (0,1)$; in particular, \eqref{eq:Euler-Lagrange-1} holds pointwise on $\pa F$. We stress that the bounds on the $C^5$-norms obtained in this way depend on $h$.
    
    Finally, differentiating \eqref{eq:Euler-Lagrange-1} along $\pa F$, we get
	\begin{equation}\label{prima_reg_grad_H}
		\nabla_{\pa F} H_F = - \frac{1}{h}\, \nabla_{\pa F} \big( v_{F,E}\circ \pi_{\pa E} \big) - \frac{d^2_{L^2}(F,E)}{h}\, \nabla_{\pa F} d_E \qquad \text{on } \pa F .
	\end{equation}
	We estimate the two terms on the right-hand side separately. Since $|\nabla d_E|=1$ in $\mathcal{I}_{r_0}(\pa E)$, by \eqref{stima_minimi_h} and $P(F) \leq P(E) \leq C$, we have
	\[
	\frac{d^2_{L^2}(F,E)}{h}\, \| \nabla_{\pa F} d_E \|_{L^2(\pa F)} \leq C\, P(F)^{\frac12} \leq C .
	\]
	For the first term, we recall that $\pa F \subset \mathcal{I}_{\frac{r_0}{4}}(\pa E)$, that $\nabla (v_{F,E} \circ \pi_{\pa E})(y)= \nabla_{\pa E} v_{F,E}(\pi_{\pa E}(y))\, \nabla \pi_{\pa E}(y)$ and that $|\nabla \pi_{\pa E}| \leq C$ in $\mathcal{I}_{\frac{r_0}{4}}(\pa E)$. This gives
	\[
	\big| \nabla_{\pa F} \big( v_{F,E}\circ \pi_{\pa E} \big)(y) \big| \leq \big| \nabla \big( v_{F,E}\circ \pi_{\pa E} \big)(y) \big| \leq C\, \big| \nabla_{\pa E} v_{F,E}(\pi_{\pa E}(y)) \big| \qquad \text{for every } y \in \pa F .
	\]
	Moreover, the map $\Psi(x):= x+\psi(x)\nu_E(x)$ is a bijection from $\pa E$ onto $\pa F$ such that $\pi_{\pa E} \circ \Psi$ is the identity on $\pa E$ and, by \eqref{prima_reg_grafico}, $J_{\pa E}\Psi \leq C$ on $\pa E$. Therefore, by the area formula and by \eqref{prima_reg_norma_v}, we obtain
	\[
	\begin{split}
		\int_{\pa F} \big| \nabla_{\pa F} \big( v_{F,E}\circ \pi_{\pa E} \big) \big|^2 d \mathcal{H}^2 & \leq C \int_{\pa F} \big| \nabla_{\pa E} v_{F,E} \big|^2 \circ \pi_{\pa E} \, d \mathcal{H}^2 \\
		& = C \int_{\pa E} \big| \nabla_{\pa E} v_{F,E} \big|^2 J_{\pa E} \Psi \, d \mathcal{H}^2 \leq C\, d^2_{H^{-1}}(F,E) .
	\end{split}
	\]
	Combining the last two estimates with \eqref{prima_reg_grad_H} and with $d_{H^{-1}}(F,E) \leq Ch$ (see \eqref{stima_minimi_h}), we obtain $\|\nabla_{\partial F} H_F\|_{L^2(\pa F)} \leq C$. This concludes the proof.
\end{proof}
\subsection{Second regularity estimate and iteration lemmas}
Throughout this subsection, we assume that the set $E \Subset \R^3$ is $C^5$-regular and satisfies the following assumptions:
\begin{equation}
	\label{eq:assumptions-E}
	E \, \text{ satisfies the \textsc{UBC} with radius } \, r_0, \quad E \subset B_{R_0} \quad \text{and} \quad \|H_E\|_{H^2(\pa E)} \leq K_0 .
\end{equation}
An important consequence of Proposition~\ref{prop:lambda_min_uniforme} and Lemma~\ref{lemma:prima_regolarita} is that every minimizer $F$ of the incremental problem \eqref{forse_la_bruma} satisfies $ F \Delta E \subset \mathcal{I}_{\delta}(\pa E)$ for every $h \leq h_0$, where $\delta$ and $h_0$ are the constants given by Proposition~\ref{prop:lambda_min_uniforme}. The Euler--Lagrange equation of the minimizer $F$ (see \eqref{eqv} and \eqref{eq:Euler-Lagrange-1}) is given by
\begin{equation}\label{eq:Euler-Lagrange-3}
	\begin{cases}
		H_F + \dfrac{d_{H^{-1}}(F,E)}{h}\, f\circ \pi_{\pa E}+ \dfrac{d^2_{L^2}(F,E)}{h}\, d_E = \lambda & \text{on } \pa F, \\[8pt]
		-\Delta_{\pa E} f = \dfrac{\xi_{F,E}}{d_{H^{-1}}(F,E)} & \text{on } \pa E,
	\end{cases}
\end{equation}
where $f$ is the function attaining the supremum in \eqref{the_King_is_gone}, $\psi$ is the height function of $\pa F$ over $\pa E$, and $\xi_{F,E}= \psi+ \frac{H_E}{2}\psi^2+ \frac{K_E}{3}\psi^3$ (see \eqref{funz_xi_F_E}). We remark that, if $E$ is $C^{5,\gamma}$-regular for some $\gamma \in (0,1)$, then, by elliptic regularity theory, $F$ is $C^{6,\gamma}$-regular. In other words, the minimizing movement scheme has a regularizing effect.

By Lemma~\ref{lem:expand-mean-curv}, the two equations in \eqref{eq:Euler-Lagrange-3} can be combined into the single fourth-order equation
\begin{equation}
	\label{eq:Euler-Lagrange-2}
	\frac{1}{h}\left( \psi + \frac{H_E}{2} \psi^2  + \frac{K_E}{3}\psi^3\right) = \Delta_{\pa E} \left( - \Delta_{\pa E}\psi  + H_E  \right) +  \Delta_{\pa E} R_0 + \frac{d^2_{L^2}(F,E)}{h}\, \Delta_{\pa E} \psi \qquad \text{on } \, \pa E,
\end{equation}
where the error term $R_0$ is of the form \eqref{eq:error-R-0}. We point out that the estimates provided by Proposition~\ref{prop:lambda_min_uniforme} and Lemma~\ref{lemma:prima_regolarita} are not sufficient to ensure that the uniform ball condition is preserved by the scheme, since the bound $\|\nabla_{\partial F} H_F\|_{L^2(\pa F)} \leq C$ does not imply any bound on $\|B_F\|_{L^\infty(\pa F)}$. For this reason, we need to improve the regularity estimates obtained so far, and we do so by exploiting equation \eqref{eq:Euler-Lagrange-2}. The proof of the next lemma is very similar to those of \cite[Lemma 4.2]{CFJKsd}, \cite[Theorem 4.1]{Kub2026}, \cite[Theorem 7.15]{KubKub2026} and \cite[Theorem 4.2]{KLMP2025}; therefore, we only sketch it.
\begin{lemma}\label{lem:upgrade-regularity}
	Let $E \subset \R^3$ be a $C^5$-regular set satisfying \eqref{eq:assumptions-E} and such that $\|\Delta_{\pa E} H_E\|_{H^1(\pa E)} \leq K_0 h^{-\frac14}$ for some $K_0 \geq 1$, and let $h_0$ be the constant given by Proposition~\ref{prop:lambda_min_uniforme}. Then there exists $h_1 \in (0,h_0]$, depending only on $r_0$, $R_0$ and $K_0$, such that, for every $h \in (0,h_1]$ and every minimizer $F \subset \R^3$ of \eqref{forse_la_bruma}, the height function $\psi$ of $\pa F$ over $\pa E$ given by Lemma~\ref{lemma:prima_regolarita} satisfies
	\begin{equation}
		\label{eq:upgrade-regularity}
		\|\psi \|_{L^2(\pa E)} \leq C_1 h \qquad \text{and} \qquad \|\psi \|_{H^4(\pa E)} \leq C_1 ,
	\end{equation}
	where the constant $C_1>0$ depends only on $r_0$, $R_0$ and $K_0$.
\end{lemma}
\begin{proof}
	Throughout the proof, $C>0$ denotes a constant depending only on $r_0$, $R_0$ and $K_0$. Let $h_0>0$ be the constant provided by Proposition \ref{prop:lambda_min_uniforme}. We first observe that we are in the same setting as in \cite[Lemma 4.2]{CFJKsd}. Indeed, $E$ satisfies \eqref{eq:assumptions-E} together with the bound $\|\Delta_{\pa E} H_E\|_{H^1(\pa E)} \leq K_0 h^{-\frac14}$ and, by Proposition~\ref{prop:lambda_min_uniforme} and Lemma~\ref{lemma:prima_regolarita}, for every $h \in (0,h_0]$ the minimizer $F$ is $C^5$-regular, $\pa F$ is a normal graph over $\pa E$ with height function $\psi$, and $\psi$ satisfies the a priori estimates \eqref{eq:apriori-regular}, with constants depending only on $r_0$, $R_0$ and $K_0$. These are exactly the regularity properties of the minimizers of the incremental problem on which the proof of \cite[Lemma 4.2]{CFJKsd} relies.

	We recall that the proof of \cite[Lemma 4.2]{CFJKsd} (see also \cite[Theorem 4.1]{Kub2026}, \cite[Theorem 7.15]{KubKub2026} and \cite[Theorem 4.2]{KLMP2025} for analogous arguments for the incremental problems considered there) is based on the Euler--Lagrange equation satisfied by the height function and on regularity estimates in the Sobolev spaces $H^k(\pa E)$. We stress that these estimates depend only on the structure of the Euler--Lagrange equation, namely on its principal part and on the generic form \eqref{eq:error-R-0} of the remainder $R_0$, and not on the specific expressions of $A_1$, $A_2$ and $a_0$.

	Our Euler--Lagrange equation \eqref{eq:Euler-Lagrange-2} differs from the one in \cite[Equation (4.11)]{CFJKsd} only by the additional term
	\begin{equation}\label{eq:extra_term_EL}
		\frac{d^2_{L^2}(F,E)}{h}\, \Delta_{\pa E} \psi .
	\end{equation}
	We now show that this term can be absorbed into the remainder. 
	We recall that $\frac{d^2_{L^2}(F,E)}{h} \leq C$; see \eqref{stima_minimi_h}. Moreover, \eqref{eq:Euler-Lagrange-2} can be rewritten as
	\begin{equation}\label{boris_boris_boris}
		\begin{split}
				\frac{1}{h}\left( \psi + \frac{H_E}{2} \psi^2  + \frac{K_E}{3}\psi^3\right) = \Delta_{\pa E} \left( - \Delta_{\pa E}\psi  + H_E  \right) +  \Delta_{\pa E} \widetilde{R}_0 \quad \text{on } \, \pa E,
		\end{split}
	\end{equation}
where $\widetilde{R}_0:= R_0 + \frac{d^2_{L^2}(F,E)}{h}\, \psi $. The new remainder $\widetilde{R}_0$ is of the form \eqref{eq:error-R-0}, with the same tensor fields $A_1$, $A_2$ and with $a_0$ replaced by
	\[
	\widetilde{a}_0(\psi, \overline{\nabla}\psi, B_\Sigma):= a_0(\psi, \overline{\nabla}\psi, B_\Sigma) + \frac{d^2_{L^2}(F,E)}{h}\, \psi .
	\]
	The function $\widetilde{a}_0$ is smooth and satisfies $\widetilde{a}_0(0,0,\cdot)=0$; moreover, since $0 \leq \frac{d^2_{L^2}(F,E)}{h} \leq C$, the bounds on $\widetilde{a}_0$ and on its derivatives are uniform with respect to $h$. Hence, \eqref{eq:Euler-Lagrange-2} has exactly the same structure as \cite[Equation (4.11)]{CFJKsd}, with a remainder satisfying the same structural assumptions, uniformly in $h$. Therefore, the argument of \cite[Lemma 4.2]{CFJKsd} applies verbatim and yields \eqref{eq:upgrade-regularity}, with constants $h_1$ and $C_1$ depending only on $r_0$, $R_0$ and $K_0$.
\end{proof}
In the next lemma we show how the regularity of the height function $\psi$ obtained in Lemma~\ref{lem:upgrade-regularity} translates into regularity estimates for the set $F$ itself. Its proof is very similar to those of \cite[Lemma 4.2]{CFJKsd}, \cite[Lemma 4.13]{Kub2026}, \cite[Lemma 7.9]{KubKub2026} and \cite[Theorem 4.2]{KLMP2025}; therefore, we only sketch it.
\begin{lemma}
	\label{lem:geometric-regularity}
	Let $E \subset \R^3$ be a $C^5$-regular set satisfying \eqref{eq:assumptions-E} and such that $\|\Delta_{\pa E} H_E\|_{H^1(\pa E)} \leq K_0 h^{-\frac14}$ for some $K_0 \geq 1$, and let $h_1$ be the constant given by Lemma~\ref{lem:upgrade-regularity}. Then there exist $h_2 \in (0,h_1]$ and $C_2>0$, depending only on $r_0$, $R_0$ and $K_0$, such that, for every $h \in (0,h_2]$, every minimizer $F \subset \R^3$ of \eqref{forse_la_bruma} satisfies
	\begin{equation}\label{siamo_solo_noi_11-11-26}
		\| H_F \|_{H^2(\pa F)} \leq C_2   \qquad \text{and} \qquad  \|\nabla_{\pa F} \Delta_{\pa F} H_F \|_{L^2(\pa F)}  \leq C_2 h^{-\frac14} .
	\end{equation}
	Moreover, $F$ satisfies the \textsc{UBC} with radius $r_0/2$.
\end{lemma}
\begin{proof}
	Throughout the proof, $C>0$ denotes a constant depending only on $r_0$, $R_0$ and $K_0$, whose value may change from line to line. Without loss of generality, we assume that $h_2 \leq \min\{h_1,1\}$ and we fix $h \in (0,h_2]$ and a minimizer $F$ of \eqref{forse_la_bruma}.

	We first observe that we are in the same setting as in \cite[Lemma 4.2]{CFJKsd}. Hence, provided that $h_2$ is small enough, the fact that $F$ satisfies the \textsc{UBC} with radius $r_0/2$ follows verbatim from the first part of the proof of \cite[Lemma 4.2]{CFJKsd}. In particular, we have
	\begin{equation}\label{eq:geom-reg-B_F}
		\|B_F\|_{L^\infty(\pa F)} \leq \frac{4}{r_0}, \qquad \|H_F\|_{L^\infty(\pa F)} \leq \frac{8}{r_0} .
	\end{equation}

	In order to prove \eqref{siamo_solo_noi_11-11-26}, we follow again the strategy of \cite[Lemma 4.2]{CFJKsd} (see also \cite[Lemma 4.13]{Kub2026}, \cite[Lemma 7.9]{KubKub2026} and \cite[Theorem 4.2]{KLMP2025}), which is based on the Euler--Lagrange equation \cite[Equation (4.29)]{CFJKsd}. In our setting, we set $\tilde f:= \frac{d_{H^{-1}}(F,E)}{h}\, f$, where $f$ is as in \eqref{eq:Euler-Lagrange-3}, so that \eqref{eq:Euler-Lagrange-3} can be rewritten as
	\begin{equation}\label{eq:Euler-Lagrange-4}
		\begin{cases}
			H_F + \tilde f\circ \pi_{\pa E} + \dfrac{d^2_{L^2}(F,E)}{h}\, d_E = \lambda & \text{on } \pa F, \\[8pt]
			-\Delta_{\pa E} \tilde f = \dfrac{\xi_{F,E}}{h} & \text{on } \pa E,
		\end{cases}
	\end{equation}
	where $\xi_{F,E}$ is defined in \eqref{funz_xi_F_E}. The only difference between \eqref{eq:Euler-Lagrange-4} and \cite[Equation (4.29)]{CFJKsd} is the term
	\[
	\frac{d^2_{L^2}(F,E)}{h}\, d_E .
	\]
	Since $F$ is $C^5$-regular, we may apply $\Delta_{\pa F}$ and $\nabla_{\pa F}\Delta_{\pa F}$ to the first equation in \eqref{eq:Euler-Lagrange-4}, and we get
	\begin{equation}\label{eq:geom-reg-EL-derivatives}
		\begin{split}
			\Delta_{\pa F} H_F &= - \Delta_{\pa F} \big( \tilde f\circ \pi_{\pa E} \big) - \frac{d^2_{L^2}(F,E)}{h}\, \Delta_{\pa F} d_E , \\
			\nabla_{\pa F} \Delta_{\pa F} H_F &= - \nabla_{\pa F} \Delta_{\pa F} \big( \tilde f\circ \pi_{\pa E} \big) - \frac{d^2_{L^2}(F,E)}{h}\, \nabla_{\pa F} \Delta_{\pa F} d_E \qquad \text{on } \pa F .
		\end{split}
	\end{equation}
	The terms involving $\tilde f \circ \pi_{\pa E}$ can be estimated exactly as in the proof of \cite[Lemma 4.2]{CFJKsd}, and we obtain
	\begin{equation}\label{eq:geom-reg-f}
		\big\| \Delta_{\pa F} \big( \tilde f\circ \pi_{\pa E} \big) \big\|_{L^2(\pa F)} \leq C \qquad \text{and} \qquad \big\| \nabla_{\pa F} \Delta_{\pa F} \big( \tilde f\circ \pi_{\pa E} \big) \big\|_{L^2(\pa F)} \leq C h^{-\frac14} .
	\end{equation}
	It remains to estimate the additional term. We begin with its coefficient. Since $|\psi| \leq \delta \leq \frac{r_0}{8}$, by Lemma~\ref{0210Lemmaccio} and \eqref{eq:upgrade-regularity} we get
	\[
	\frac12 d^2_{L^2}(F,E) = \int_{\pa E} \frac12 \psi^2 + \frac13 \psi^3 H_E + \frac14 \psi^4 K_E \, d\mathcal{H}^2  \leq \|\psi\|^2_{L^2(\pa E)} \leq C h^2,
	\]
	and thus
	\begin{equation}\label{11_11_2026-statale_17}
		\frac{d^2_{L^2}(F,E)}{h} \leq C h .
	\end{equation}
	We now estimate the derivatives of $d_E$ on $\pa F$. We recall that $\pa F \subset \mathcal{I}_{\delta}(\pa E)$ with $\delta \leq \frac{r_0}{8}$ and that, since $E$ is $C^5$-regular, $d_E \in C^4(\mathcal{I}_{r_0}(\pa E))$. Therefore, a straightforward computation gives
	\begin{equation}\label{eq:geom-reg-dE}
		|\nabla^2 d_E| \leq C \qquad \text{and} \qquad |\nabla^3 d_E| \leq C \big( 1+ |\nabla_{\pa E} B_E| \circ \pi_{\pa E} \big) \qquad \text{in } \mathcal{I}_{\delta}(\pa E) .
	\end{equation}
	For every $u \in C^3(\mathcal{I}_{r_0}(\pa E))$ we have, on $\pa F$,
	\[
	\Delta_{\pa F} u = \Delta u - (\nabla^2 u\nu_F) \cdot \nu_F - H_F\, \nabla u \cdot \nu_F .
	\]
Applying this identity with $u=d_E$, differentiating it along $\pa F$ and using \eqref{eq:geom-reg-B_F} and \eqref{eq:geom-reg-dE}, we get, on $\pa F$,
	\[
	\begin{split}
		|\Delta_{\pa F} d_E| &\leq C |\nabla^2 d_E| + |H_F| \leq C, \\
		|\nabla_{\pa F} \Delta_{\pa F} d_E| &\leq C \big( |\nabla^3 d_E| + |\nabla^2 d_E|\, |B_F| + |\nabla_{\pa F} H_F| + |H_F| \big( |\nabla^2 d_E| + |B_F| \big) \big) \\
		&\leq C \big( 1 + |\nabla_{\pa E} B_E|\circ \pi_{\pa E} + |\nabla_{\pa F} H_F| \big) .
	\end{split}
	\]
Moreover by \cite[Proposition 2.6]{JN} (see also \cite[Lemma 2.3]{CFJKsd}) we have
	\begin{equation}\label{eq:geom-reg-BE}
		\|B_E\|_{H^1(\pa E)} \leq C \big( 1+ \|\nabla_{\pa E} H_E\|_{L^2(\pa E)} \big) \leq C .
	\end{equation}
	Hence, arguing as in the proof of Lemma~\ref{lemma:prima_regolarita}, we get $\big\| |\nabla_{\pa E} B_E| \circ \pi_{\pa E} \big\|_{L^2(\pa F)} \leq C \|\nabla_{\pa E} B_E\|_{L^2(\pa E)} \leq C$.
	Integrating the previous pointwise estimates over $\pa F$, arguing as in the proof of Lemma~\ref{lemma:prima_regolarita} (that is, using the area formula) and using \eqref{eq:apriori-regular}, \eqref{11_11_2026-statale_17} and \eqref{eq:geom-reg-BE}, we deduce
	\begin{equation}\label{eq:geom-reg-extra}
		\frac{d^2_{L^2}(F,E)}{h}\, \| \Delta_{\pa F} d_E \|_{L^2(\pa F)} \leq C h \leq C \qquad \text{and} \qquad \frac{d^2_{L^2}(F,E)}{h}\, \|\nabla_{\pa F} \Delta_{\pa F} d_E \|_{L^2(\pa F)} \leq C h \leq C h^{-\frac14} .
	\end{equation}
	Finally, combining \eqref{eq:geom-reg-EL-derivatives}, \eqref{eq:geom-reg-f} and \eqref{eq:geom-reg-extra} with \cite[Lemma 2.3]{CFJKsd}, we obtain
	\[
	\|  H_F \|_{H^2(\pa F)} \leq C \qquad \text{and} \qquad \|\nabla_{\pa F} \Delta_{\pa F} H_F \|_{L^2(\pa F)} \leq C h^{-\frac14} ,
	\]
	that is, \eqref{siamo_solo_noi_11-11-26}. This concludes the proof.
\end{proof}
We now derive a crucial iteration property of the scheme, which follows by combining Lemmas~\ref{lem:upgrade-regularity} and~\ref{lem:geometric-regularity}. Let $E \subset \R^3$ be a $C^5$-regular set satisfying \eqref{eq:assumptions-E} and such that $\|\Delta_{\pa E} H_E\|_{H^1(\pa E)} \leq K_0 h^{-\frac14}$ for some $K_0 \geq 1$. Let $C_0$, $C_1$, $C_2$ and $h_2$ be the constants given by Lemmas~\ref{lemma:prima_regolarita}, \ref{lem:upgrade-regularity} and~\ref{lem:geometric-regularity}, which depend only on $r_0$, $R_0$ and $K_0$, and let $\delta \leq \frac{r_0}{8}$ be the constant given by Proposition~\ref{prop:lambda_min_uniforme}. Let $0<h \leq h_2$ and let
\[
F \in {\rm argmin} \left\{ \mathcal{F}_h(A,E) : A \Subset \R^3 \right\}.
\]
Then, by Proposition~\ref{prop:lambda_min_uniforme} and Lemmas~\ref{lemma:prima_regolarita}, \ref{lem:upgrade-regularity} and~\ref{lem:geometric-regularity}, the set $F$ is $C^5$-regular and satisfies the \textsc{UBC} with radius $r_0/2$. Furthermore, we have $F \Delta E \subset \mathcal{I}_{\delta}(\pa E)$, $\pa F= \{ x+ \psi_{F,E}(x)\nu_E(x): x \in \pa E\}$, and
\begin{equation}\label{LESTIMEpsiFE}
	\begin{split}
		& \| \psi_{F,E} \|_{L^2(\pa E)} \leq C_1 h,  \quad \| \psi_{F,E} \|_{C^1(\pa E)} \leq C_0 h^{\frac19}, \quad \| \psi_{F,E} \|_{H^4(\pa E)} \leq C_1, \\
		& \| H_F \|_{H^2(\pa F)} \leq C_2, \quad \|  \Delta_{\pa F} H_F \|_{H^1(\pa F)} \leq C_2 h^{-\frac14}.
	\end{split}
\end{equation}
Therefore, $F$ satisfies the assumptions of Lemmas~\ref{lem:upgrade-regularity} and~\ref{lem:geometric-regularity}, with $r_0$, $R_0$ and $K_0$ replaced by
\[
r_0' := \frac{r_0}{2}, \qquad R_0' := R_0 + r_0 \qquad \text{and} \qquad K_0' := \max\{ C_2, 1\}.
\]
 Applying Proposition~\ref{prop:lambda_min_uniforme} and Lemmas~\ref{lemma:prima_regolarita}, \ref{lem:upgrade-regularity} and~\ref{lem:geometric-regularity} with $F$ in place of $E$, we obtain new constants $\delta'$, $C_0'$, $C_1'$, $C_2'$ and $h_2'$, depending only on $r_0'$, $R_0'$ and $K_0'$, and thus only on $r_0$, $R_0$ and $K_0$. If $0 < h \leq h_3:= \min \{ h_2, h_2'\}$ and
\[
G \in {\rm argmin} \left\{ \mathcal{F}_h(A,F) : A \Subset \R^3 \right\},
\]
then the set $G$ is $C^5$-regular and satisfies the \textsc{UBC} with radius $r_0/4$. Moreover, $G \Delta F \subset \mathcal{I}_{\delta'}(\pa F)$, $\pa G = \{ y+ \psi_{G,F}(y)\nu_F(y): y \in \pa F \}$, and the following estimates hold:
\begin{equation}\label{LESTIMEpsiGF}
	\begin{split}
		& \| \psi_{G,F} \|_{L^2(\pa F)} \leq C_1' h,  \quad \| \psi_{G,F} \|_{C^1(\pa F)} \leq C_0' h^{\frac19}, \quad \| \psi_{G,F} \|_{H^4(\pa F)} \leq C_1', \\
		& \| H_G \|_{H^2(\pa G)} \leq C_2', \quad \|  \Delta_{\pa G} H_G \|_{H^1(\pa G)} \leq C_2' h^{-\frac14}.
	\end{split}
\end{equation}
The proof of the following lemma follows the strategy of \cite[Lemma 5.1]{CFJKsd} (see also \cite[Lemma 5.1]{Kub2026}, \cite[Lemma 8.3]{KubKub2026} and \cite[Lemma 5.1]{KLMP2025} for similar arguments); therefore, we only sketch it.
\begin{lemma}\label{lem:iteration}
		Let $E \subset \R^3$ be a $C^5$-regular set satisfying \eqref{eq:assumptions-E} and such that $\|\Delta_{\pa E} H_E\|_{H^1(\pa E)} \leq K_0 h^{-\frac14}$ for some $K_0 \geq 1$, and let $h_3$ be the constant introduced above. For $h \in (0,h_3]$, let $F$ be a minimizer of \eqref{forse_la_bruma} and let $G$ be a minimizer of $\mathcal{F}_h(\cdot,F)$ among all sets $A \Subset \R^3$. Let $\psi_{F,E}$ and $\psi_{G,F}$ be the height functions of $\pa F$ over $\pa E$ and of $\pa G$ over $\pa F$, respectively, given by \eqref{LESTIMEpsiFE} and \eqref{LESTIMEpsiGF}, and let $\xi_{F,E}$ and $\xi_{G,F}$ be the functions defined in \eqref{funz_xi_F_E}, namely
		\[
		\xi_{F,E}= \psi_{F,E}+ \frac{H_E}{2}\psi_{F,E}^2+ \frac{K_E}{3}\psi_{F,E}^3 \quad \text{on } \pa E, \qquad \xi_{G,F}= \psi_{G,F}+ \frac{H_F}{2}\psi_{G,F}^2+ \frac{K_F}{3}\psi_{G,F}^3 \quad \text{on } \pa F.
		\]
		Then there exist $h_4 \in (0,h_3]$ and $C_4>0$, depending only on $r_0$, $R_0$ and $K_0$, such that, for every $h \in (0,h_4]$,
		\begin{equation}\label{eq:iteration-estimate}
			\int_{\pa F}\Big(\xi_{G,F}^2+\frac{h}{2}|\Delta_{\pa F}\psi_{G,F}|^2\Big)\,d\mathcal{H}^2\leq(1+C_4h)\int_{\pa E}\Big( \xi_{F,E}^2 +\frac{h}{8}|\Delta_{\pa E}\psi_{F,E}|^2 \Big)\,d\mathcal{H}^2 .
		\end{equation}
\end{lemma}  
\begin{proof}
	As in the proofs of Lemmas~\ref{lem:upgrade-regularity} and~\ref{lem:geometric-regularity}, we follow the strategy of \cite{CFJKsd}, and more precisely the proof of \cite[Lemma 5.1]{CFJKsd} (see also \cite[Lemma 5.1]{Kub2026}, \cite[Lemma 8.3]{KubKub2026} and \cite[Lemma 5.1]{KLMP2025} for similar arguments), whose main steps we now recall. Throughout the proof, $C>0$ denotes a constant depending only on $r_0$, $R_0$ and $K_0$.

	\emph{Step 1.} We write the Euler--Lagrange equation satisfied by $G$. Since $F$ satisfies the assumptions of Lemma~\ref{lem:upgrade-regularity} with $r_0'$, $R_0'$ and $K_0'$ in place of $r_0$, $R_0$ and $K_0$, arguing as for \eqref{boris_boris_boris}, with $E$ and $F$ replaced by $F$ and $G$, we get
	\begin{equation}\label{eq:iteration-EL}
		\frac{1}{h}\, \xi_{G,F} = \Delta_{\pa F} \left( - \Delta_{\pa F}\psi_{G,F}  + H_F  \right) +  \Delta_{\pa F} \widetilde{R}_0^{G,F} \qquad \text{on } \pa F,
	\end{equation}
	where $\widetilde{R}_0^{G,F}:= R_0^{G,F} + \frac{d^2_{L^2}(G,F)}{h}\, \psi_{G,F}$ and $R_0^{G,F}$ is the remainder given by Lemma~\ref{lem:expand-mean-curv}, with $E$, $F$ and $\psi$ replaced by $F$, $G$ and $\psi_{G,F}$.

	\emph{Step 2.} We multiply \eqref{eq:iteration-EL} by $\xi_{G,F}$ and integrate by parts over $\pa F$ (see \cite[Equation (5.3)]{CFJKsd}), obtaining
	\[
	\frac{1}{h}\int_{\pa F} \xi_{G,F}^2 \, d\mathcal{H}^2 = - \int_{\pa F} \Delta_{\pa F}\psi_{G,F}\, \Delta_{\pa F}\xi_{G,F} \, d\mathcal{H}^2 + \int_{\pa F} H_F\, \Delta_{\pa F}\xi_{G,F} \, d\mathcal{H}^2 + \int_{\pa F} \widetilde{R}_0^{G,F}\, \Delta_{\pa F}\xi_{G,F} \, d\mathcal{H}^2 .
	\]
	Following \cite{CFJKsd}, we obtain the analogue of \cite[Equation (5.6)]{CFJKsd}, namely
	\begin{equation}\label{eq:iteration-energy}
		\Big( \frac{1}{h} - C \Big) \int_{\pa F} \xi_{G,F}^2 \, d\mathcal{H}^2 + \frac12 \int_{\pa F} |\Delta_{\pa F}\psi_{G,F}|^2 \, d\mathcal{H}^2 \leq \int_{\pa F} H_F\, \Delta_{\pa F}\xi_{G,F} \, d\mathcal{H}^2 .
	\end{equation}
	This is possible because $\widetilde{R}_0^{G,F}$ differs from $R_0^{G,F}$ only by the term $\frac{d^2_{L^2}(G,F)}{h}\, \psi_{G,F}$, whose coefficient is bounded. Indeed, arguing as for \eqref{11_11_2026-statale_17}, we have $\frac{d^2_{L^2}(G,F)}{h} \leq C h$, and thus
	\[
	\| \widetilde{R}_0^{G,F} - R_0^{G,F} \|_{L^2(\pa F)} \leq C h\, \| \psi_{G,F} \|_{L^2(\pa F)} .
	\]
	Hence, $\widetilde{R}_0^{G,F}$ satisfies the same $L^2$-estimate as the remainder in \cite{CFJKsd}, namely $$\| \widetilde{R}_0^{G,F} \|_{L^2(\pa F)} \leq \eps \| \Delta_{\pa F}\psi_{G,F} \|_{L^2(\pa F)} + C_\eps \| \psi_{G,F} \|_{L^2(\pa F)} \quad\text{ for every $\eps \in (0,1)$,}$$ which is the only property of the remainder used to derive \eqref{eq:iteration-energy}.

	\emph{Step 3.} The right-hand side of \eqref{eq:iteration-energy} is estimated verbatim as in the proof of \cite[Lemma 5.1]{CFJKsd}. Indeed, all the computations are unchanged, since the additional term in the remainder does not affect them.

	Combining Steps 1--3 as in the proof of \cite[Lemma 5.1]{CFJKsd}, we obtain \eqref{eq:iteration-estimate} for every $h \in (0,h_4]$, provided that $h_4 \in (0,h_3]$ is small enough.
\end{proof}
\subsection{Proof of Theorem \ref{thm:thm2} and proof of Theorem \ref{thm:thm1}}
In this subsection we exploit the iteration estimates established in the previous subsection to show that the discrete flat flows of Definition~\ref{12092023def1} can be used to construct classical solutions of~\eqref{eq:surf-diff}, and to prove the consistency of the minimizing movement scheme. We begin with the proof of the short-time existence result, Theorem~\ref{thm:thm2}. Its proof follows the strategy of \cite[Theorem 1.1]{CFJKsd} (see also \cite[Theorems 6.2 and 6.4]{Kub2026}, \cite[Theorem 9.3]{KubKub2026} and \cite[Theorem 6.1]{KLMP2025} for similar arguments); therefore, we only sketch it.
\begin{proof}[\textbf{Proof of Theorem \ref{thm:thm2}}]
As in the proofs of Lemmas~\ref{lem:upgrade-regularity}, \ref{lem:geometric-regularity} and~\ref{lem:iteration}, we follow the strategy of \cite{CFJKsd}, and more precisely the proof of \cite[Theorem 1.1]{CFJKsd}, whose main steps we now recall. Since $E_0$ is bounded and $C^5$-regular, there exist $r_0, R_0, K>0$ such that $E_0 \subset B_{R_0/2}$, $E_0$ satisfies the \textsc{UBC} with radius $2r_0$ and $\|H_{E_0}\|_{H^3(\pa E_0)} \leq K$. We fix a large constant $K_0 \geq \max\{K,1\}$, depending only on $r_0$, $R_0$ and $K$, and a small constant $\delta>0$, depending only on $r_0$, $R_0$ and $K_0$, which will be chosen below. For $h>0$ small, let $\{E^h_t\}_{t \geq 0}$ be a discrete flat flow with initial datum $E_0$ (see Definition~\ref{12092023def1}). We set $E_k:= E^h_{kh}$ and we denote by $\xi_k:= \xi_{E_{k+1},E_k}$ the function defined in \eqref{funz_xi_F_E}. Throughout the proof, $C>0$ denotes a constant depending only on $r_0$, $R_0$ and $K_0$, whose value may change from line to line.

	\emph{Step 1.} We introduce the class of all the sets $E_k$ of the discrete scheme such that $E_k \subset B_{R_0}$, $E_k$ satisfies the \textsc{UBC} with radius $r_0$ and
	\begin{equation}\label{eq:induction-reg}
		\|H_{E_k}\|_{H^2(\pa E_k)} \leq K_0 \qquad \text{and} \qquad \|\Delta_{\pa E_k} H_{E_k}\|_{H^1(\pa E_k)} \leq K_0 h^{-\frac14},
	\end{equation}
	that is, $E_k$ satisfies \eqref{eq:assumptions-E} and the assumptions of Lemmas~\ref{lem:upgrade-regularity}, \ref{lem:geometric-regularity} and~\ref{lem:iteration} (see \cite[Equation (5.12)]{CFJKsd}). This class is nonempty. Indeed, $E_0$ belongs to it by the choice of $K_0$. Moreover, by Proposition~\ref{prop:lambda_min_uniforme} and Lemmas~\ref{lemma:prima_regolarita} and~\ref{lem:upgrade-regularity}, applied with $E=E_0$, the boundary $\pa E_1$ is a normal graph over $\pa E_0$ with height function $\psi_0$ such that $\|\psi_0\|_{L^2(\pa E_0)} \leq L_0 h$ and $\|\psi_0\|_{H^4(\pa E_0)} \leq L_0$, and thus, by the interpolation inequality \cite[Proposition 6.5]{Mantegazza2002}, applied on $\pa E_0$ with $k=2$, $l=4$, $p=q=r=2$ and $\theta=\frac12$, we get $\|\Delta_{\pa E_0}\psi_0\|_{L^2(\pa E_0)} \leq \sqrt{2}\, \|\nabla^2_{\pa E_0}\psi_0\|_{L^2(\pa E_0)} \leq C \|\psi_0\|^{\frac12}_{H^4(\pa E_0)} \|\psi_0\|^{\frac12}_{L^2(\pa E_0)} \leq L_0 \sqrt{h}$, up to increasing $L_0$, where $L_0$ depends only on $r_0$, $R_0$ and $K$ (see \cite[Equation (5.11)]{CFJKsd}). Then, as in \cite[Lemma 4.3]{CFJKsd}, the proof of Lemma~\ref{lem:geometric-regularity} yields $\|H_{E_1}\|_{H^2(\pa E_1)} \leq C'$ and $\|\Delta_{\pa E_1} H_{E_1}\|_{H^1(\pa E_1)} \leq C' h^{-\frac14}$, with $C'$ depending only on $r_0$, $R_0$ and $L_0$, and shows that $E_1$ satisfies the \textsc{UBC} with radius $r_0$. Hence, $E_1$ belongs to the class, provided that $K_0$ is large enough.

	\emph{Step 2.} Let $C_4$ and $h_4$ be the constants given by Lemma~\ref{lem:iteration} and let $h \in (0,h_4]$. We denote by $k_0$ the largest index such that $\sigma_0:= k_0 h \leq \frac{1}{C_4}$ and
	\[
	\pa E_k \subset \mathcal{I}_{\delta}(\pa E_0) \qquad \text{for every } k \leq k_0 .
	\]
	We claim that $E_k$ belongs to the class of Step 1 for every $k \leq k_0$. We argue by induction, as in \cite[proof of Theorem 1.1]{CFJKsd}. Assume that $E_0,\dots,E_{k-1}$ belong to the class. Applying Lemma~\ref{lem:iteration} with $E$, $F$ and $G$ replaced by $E_{j-1}$, $E_j$ and $E_{j+1}$, we obtain the analogue of \cite[Equation (5.13)]{CFJKsd} for every $j \leq k$. Iterating it as in \cite[Equation (5.14)]{CFJKsd}, we get the analogue of \cite[Equation (5.15)]{CFJKsd}, namely
	\[
	\|\psi_l\|^2_{L^2(\pa E_l)} + h \sum_{j=0}^{l} \|\Delta_{\pa E_j}\psi_j\|^2_{L^2(\pa E_j)} \leq 60\, L_0^2 h^2 \qquad \text{for every } l \leq k .
	\]
	In particular, $\|\psi_{k-1}\|_{L^2(\pa E_{k-1})} \leq 8L_0 h$ and $\|\Delta_{\pa E_{k-1}}\psi_{k-1}\|_{L^2(\pa E_{k-1})} \leq 8L_0 \sqrt{h}$. Hence, arguing as in Step 1 with $E_{k-1}$ and $E_k$ in place of $E_0$ and $E_1$, we obtain the two estimates in \eqref{eq:induction-reg} for $E_k$, provided that $K_0$ is large enough. Moreover, by Proposition~\ref{prop:lambda_min_uniforme}, the set $E_k$ is a $(\Lambda,\alpha,+\infty)$-minimizer of the perimeter, with $\Lambda$ independent of $h$. Since $\pa E_k \subset \mathcal{I}_\delta(\pa E_0)$, by \cite[Lemma 5.2]{CFJKsd} the set $E_k$ satisfies the \textsc{UBC} with radius $r_0$ and $E_k \subset B_{R_0}$, provided that $\delta$ is small enough. This proves the claim.

	\emph{Step 3.} We prove a lower bound on $\sigma_0= k_0h$. We may assume that $\sigma_0 < \frac{1}{C_4}-h$, since otherwise there is nothing to prove. Then, by the definition of $k_0$, the inclusion $\pa E_{k_0+1} \subset \mathcal{I}_\delta(\pa E_0)$ fails and, by Proposition~\ref{prop:vicinanza_Linfty} applied with $\varepsilon= \frac{\delta}{2}$, there exists $x \in \pa E_{k_0}$ such that $|d_{E_0}(x)| \geq \frac{\delta}{2}$. Since, by Proposition~\ref{prop:lambda_min_uniforme}, the sets of the discrete scheme are uniformly $(\Lambda,\alpha,+\infty)$-minimizers of the perimeter, the density estimates for almost minimizers of the perimeter (see \cite{Tamanini1984}) yield the analogue of \cite[Equation (5.16)]{CFJKsd}, namely
	\begin{equation}\label{eq:thm-2-2}
		|E_{k_0} \Delta E_0| \geq c\, \delta^3 ,
	\end{equation}
	for some $c>0$ depending only on $r_0$, $R_0$ and $K_0$. On the other hand, by \eqref{troncata_xi}, applied with $f= {\rm sgn}(\xi_{k-1})$ and with $E$ and $F$ replaced by $E_{k-1}$ and $E_k$, by $|\xi_{k-1}| \leq 2|\psi_{k-1}|$ and by Step 2, we get
	\[
	|E_{k_0} \Delta E_0| \leq \sum_{k=1}^{k_0} |E_k \Delta E_{k-1}| = \sum_{k=1}^{k_0} \int_{\pa E_{k-1}} |\xi_{k-1}| \, d\mathcal{H}^2 \leq C \sum_{k=1}^{k_0} \|\psi_{k-1}\|_{L^2(\pa E_{k-1})} \leq C k_0 h = C \sigma_0 .
	\]
	Combining this with \eqref{eq:thm-2-2}, we deduce that $\sigma_0 \geq T_0$ for some $T_0>0$ depending only on $r_0$, $R_0$ and $K$. Finally, since $\pa E_k \subset \mathcal{I}_\delta(\pa E_0)$ for every $k \leq k_0$, by Proposition~\ref{prop:lambda_min_uniforme} and Lemma~\ref{lem:omega-mini} the boundary of every set $E_k$, with $kh \leq T_0$, is a normal graph over $\pa E_0$, that is, $\pa E_k = \{ x+ u_k(x)\nu_{E_0}(x) : x \in \pa E_0\}$, and, by \eqref{eq:induction-reg}, $\|u_k\|_{H^4(\pa E_0)} \leq C_0$, with $C_0$ independent of $h$. Setting $u^h(\cdot,t):= u_k$ for $t \in [kh,(k+1)h)$, this proves the first part of Theorem~\ref{thm:thm2} and, at the same time, provides a lower bound $T_0$ on the existence time of the limit flow.

	\emph{Step 4.} We pass to the limit as $h \to 0$ and we show that the limit flow solves \eqref{eq:surf-diff}. As in \cite[proof of Theorem 1.1]{CFJKsd}, the discrete normal velocity $\psi_k/h$ satisfies the analogue of \cite[Equation (5.17)]{CFJKsd}, and the uniform bounds of Steps 2 and 3 imply that, up to a subsequence, $u^h$ converges, weakly in $H^4(\pa E_0)$ and strongly in $H^3(\pa E_0)$ for every $t \in [0,T_0]$, to a function $u$, and in particular in $L^\infty(0,T_0;C^{2,\alpha}(\pa E_0))$ for every $\alpha \in (0,1)$. In order to identify the limit, we write the Euler--Lagrange equation \eqref{boris_boris_boris}, with $E$ and $F$ replaced by $E_k$ and $E_{k+1}$, in the sense of distributions: for every $\varphi \in C^2(\R^3)$ we have
	\[
	\int_{\pa E_k} \frac{\xi_k}{h}\, \varphi \, d\mathcal{H}^2 = \int_{\pa E_k} \Delta_{\pa E_k}\varphi \, \big( H_{E_k} - \Delta_{\pa E_k}\psi_k + \widetilde{R}_0^{(k)} \big) \, d\mathcal{H}^2 ,
	\]
	where $\widetilde{R}_0^{(k)}:= R_0^{(k)} + \frac{d^2_{L^2}(E_{k+1},E_k)}{h}\, \psi_k$ and $R_0^{(k)}$ is the remainder given by Lemma~\ref{lem:expand-mean-curv}, with $E$, $F$ and $\psi$ replaced by $E_k$, $E_{k+1}$ and $\psi_k$. This is exactly the equation used in \cite[proof of Theorem 1.1]{CFJKsd}, with $R_0^{(k)}$ replaced by $\widetilde{R}_0^{(k)}$. Since, by \eqref{11_11_2026-statale_17} and Step 2,
	\[
	\big\| \widetilde{R}_0^{(k)} - R_0^{(k)} \big\|_{L^2(\pa E_k)} \leq C h \, \|\psi_k\|_{L^2(\pa E_k)} \leq C h^2 ,
	\]
	the additional term vanishes as $h \to 0$ and does not change the argument. Therefore, arguing as in \cite[proof of Theorem 1.1]{CFJKsd}, we deduce that $u$ is a strong solution of \cite[Equation (5.18)]{CFJKsd} with $u(\cdot,0)=0$, and, by the uniqueness argument based on \cite[Equations (5.19) and (5.20)]{CFJKsd}, that $(E(t))_{t \in [0,T_0]}$ is the unique smooth solution of \eqref{eq:surf-diff} starting from $E_0$. In particular, the limit does not depend on the subsequence, and the whole family $u^h$ converges to $u$. This concludes the proof.
\end{proof}

We are now in a position to prove Theorem~\ref{thm:thm1}, namely that the flat flow solutions of Definition~\ref{12092023def1} coincide with the classical solution of \eqref{eq:surf-diff} as long as the latter exists. The proof is similar to those of \cite[Theorem 1.2]{CFJKsd}, \cite[Theorem 7.1]{Kub2026}, \cite[Theorem 10.1]{KubKub2026} and \cite[Theorem 7.4]{KLMP2025}; therefore, we only report the main ideas.
\begin{proof}[\textbf{Proof of Theorem \ref{thm:thm1}}]
	Let $T < T^*$. Since the classical solution $\{E(t)\}_{t \in [0,T^*)}$ is regular in $[0,T]$, there exist $r_0, R_0, K>0$ and $L_0>1$, depending on $E_0$ and $T$, such that, for every $t \in [0,T]$,
	\begin{equation}\label{eq:thm1-classical}
		\begin{split}
		&E(t) \subset B_{R_0/2}, \quad E(t) \text{ satisfies the \textsc{UBC} with radius } 4r_0,\\
		& \|H_{E(t)}\|_{H^3(\pa E(t))} \leq K \quad \text{and} \quad \|\Delta_{\pa E(t)} H_{E(t)}\|_{L^2(\pa E(t))} \leq \frac{L_0}{2} ,
		\end{split}
	\end{equation}
	where we choose $L_0$ larger than the constant given by Step 1 of the proof of Theorem~\ref{thm:thm2}. Let $K_0$, $\delta$ and $T_0$ be the constants given by the proof of Theorem~\ref{thm:thm2} (see also \cite[Remark 5.3]{CFJKsd}), which depend only on $r_0$, $R_0$, $K$ and $L_0$, and thus on $T$. Let $\{E_t\}_{t \geq 0}$ be a flat flow solution with initial datum $E_0$, let $\{E^{h_n}_t\}_{t \geq 0}$ be the corresponding discrete flat flows given by Definition~\ref{12092023def1}, and set $E_k:= E^{h_n}_{kh_n}$. By Step 1 of the proof of Theorem~\ref{thm:thm2}, for $n$ large we have
	\[
	\begin{split}
		& \pa E_1= \{ x + \psi_0(x)\nu_{E_0}(x) : x \in \pa E_0 \}, \qquad \|\psi_0\|_{L^2(\pa E_0)} \leq L_0 h_n, \qquad \|\Delta_{\pa E_0}\psi_0\|_{L^2(\pa E_0)} \leq L_0 \sqrt{h_n}, \\
		& \|H_{E_1}\|_{H^2(\pa E_1)} \leq K_0, \qquad \|\Delta_{\pa E_1} H_{E_1}\|_{H^1(\pa E_1)} \leq K_0 h_n^{-\frac14} .
	\end{split}
	\]
	The conclusion of the theorem follows from the argument of Step 4 of the proof of Theorem~\ref{thm:thm2} (see also \cite[Remark 5.4]{CFJKsd}), together with the estimates
	\begin{equation}\label{eq:thm1-uniform}
		\begin{split}
			& E^{h_n}_t \text{ satisfies the \textsc{UBC} with radius } r_0, \qquad E^{h_n}_t \subset B_{R_0}, \\
			& \|H_{E^{h_n}_t}\|_{H^2(\pa E^{h_n}_t)} \leq K_0 \qquad \text{and} \qquad \|\Delta_{\pa E^{h_n}_t} H_{E^{h_n}_t}\|_{H^1(\pa E^{h_n}_t)} \leq K_0 h_n^{-\frac14} ,
		\end{split}
	\end{equation}
	for every $t \in [0,T]$ and for $n$ large, up to a subsequence. In particular, since the limit is unique, the whole family $\{E^{h_n}_t\}$ converges to $E(t)$, and the convergence in $C^{2,\alpha}$, uniformly in $[0,T]$, follows as in Step 4 of the proof of Theorem~\ref{thm:thm2}. The proof of \eqref{eq:thm1-uniform} proceeds analogously to those of \cite[Theorem 1.2]{CFJKsd} (see \cite[Equation (5.22)]{CFJKsd}), \cite[Theorem 7.1]{Kub2026}, \cite[Theorem 10.1]{KubKub2026} and \cite[Theorem 7.4]{KLMP2025}, since the additional term in our Euler--Lagrange equation does not affect the argument (see Step 4 of the proof of Theorem~\ref{thm:thm2}). Therefore, we omit it here.
\end{proof}

	\section*{Acknowledgments}
V. Julin and  A.\ Kubin were supported by the Academy of Finland grant 347550.   A.\ Kubin  was also supported  by the FNRS through the MIS-Ulysse project F.6002.25.
	
\end{document}